\documentclass{article}
\usepackage{graphicx} % Required for inserting images
\usepackage{amsfonts, amsmath, amssymb, color, a4wide, algorithm2e,amsthm}
\usepackage[toc,page]{appendix} % Gère l'affichage propre des annexes dans la TOC
\usepackage{tikz}
\usepackage{pgfplots}
\pgfplotsset{compat=1.18}
\usetikzlibrary{patterns, arrows.meta, positioning, calc}
\usepackage{hyperref}
\usepackage{mathtools}
\usepackage{caption}

\usepackage[sorting=none,doi=false,isbn=false,giveninits=true,style=nature,url=false]{biblatex}
\usepackage{authblk}
\newtheorem{definition}{Definition}
\newtheorem{thm}{Theorem}
\newtheorem{prop}{Proposition}
\newtheorem{lem}{Lemma}

\newtheorem{ass}{Assumption}

\newtheorem{conj}{Conjecture}

\newcommand{\argmax}{\mathop{\mathrm{argmax}}}
\newcommand{\E}{\operatorname{\mathbb{E}}}

\renewcommand{\P}{\operatorname{\mathbb{P}}}

\newcommand{\pa}[1]{\left(#1\right)}
\newcommand{\ac}[1]{\left\{#1\right\}}
\newcommand{\cro}[1]{\left[#1\right]}

\renewcommand{\>}{\rangle}
\newcommand{\eps}{\varepsilon}

\newcommand{\R}{\mathbb{R}}
\newcommand{\1}{\mathbf{1}}
\newcommand{\N}{\mathbb{N}}
\newcommand{\cum}{\mathrm{cumul}}
\usepackage[textwidth=2.0cm, textsize=tiny]{todonotes} % for writting

\bibliography{biblio}
\title{Clustering Gaussian Mixtures With Missing Data: Computational and Statistical Thresholds}
\author{Bertrand Even \\
  \small Université Paris-Sacaly \\
  \texttt{\small bertrand.even@universite-paris-saclay.fr}}

\begin{document}

\maketitle

\begin{abstract}
    We exhibit low-degree polynomials barriers for clustering a Gaussian mixture model where only a fraction $\rho$ of the entries are observed. A main focus is to investigate the minimal fraction of observed data $\rho$ that is necessary for clustering with low-degree polynomials. In particular, we show that there is a computational gap, even when there is an infinite separation between the mean of the clusters. For instance, in the canonical regime $n\geq K^2$ where $n$ is the number of datapoints and $K$ the number of clusters, and in high dimension $p\geq \frac{n}{K}$, low-degree polynomials need to observe $\sqrt{K}$ more entries than the statistically optimal estimator. In addition, we investigate the minimal conditions on the separation of the centers for clustering when the number of observed entries is sufficient.
\end{abstract}

\addtocontents{toc}{\protect\setcounter{tocdepth}{-10}}

\section{Introduction}

A recent line of work is devoted to identifying the minimal separation of the centers needed for clustering a Gaussian mixture \cite{giraud2019partial,chen2021cutoff,ndaoud2022sharp,Even24,Even25a,carpentier2026lowdegreelowerboundsclustering}. The computational threshold (i.e the condition on the separation of the centers necessary and sufficient for clustering in polynomial time) is almost completly characterized within the low-degree framework, and the statistical threshold (i.e the separation needed for clustering without computational constraints) is fully understood as soon as $p\gtrsim \log(K)$ (where $\gtrsim$ hides constant multiplicative factors). These results suggests the existence of a so-called computational gap: in the high dimensional regime $p\geq_{\log}\frac{n}{K^2}\vee 1$ the computational threshold is much larger than the statistical threshold (where $\geq_{\log}$ hides poly-logarithmic multiplicative factors). 

However, real data are often incomplete, especially in biological studies \cite{ bleakley2007supervised,kshirsagar2012techniques}. A challenge in statistics is to take account of those missing data \cite{gaucher2021missingdata,Bookmissingdata}. Algorithms have been developped for dealing with them in clustering tasks \cite{boluki19,faucheux2021clustering, dinh2021clustering,duroydechaumaray2023clustering, Sportisse2024}. This work is devoted to proposing a theoretical understanding of the influence of missing data to the problem of clustering. We consider the missing completely at random (MCAR) model where each entry is masked independently with probability $1-\rho$, for  some parameter $\rho$. The MCAR model is a canonical benchmark for understanding the influence of missing data \cite{rubin1976inference}, despite not being very realistic for describing real world data.

\paragraph{Setup}

We observe a matrix $Y=\pa{Y_1,\ldots, Y_n}^T\in \R^{n\times p}$ which has been generated as follows. For some unknown vectors $\mu_1,\ldots, \mu_K\in \R^p$, and an unknown partition $G^*=\ac{G^*_1,\ldots, G^*_K}$ of $[n]$, the $Y_{ij}$'s are independent and

$$Y_{ij}=M_{ij}\times \pa{\mu_{kj}+E_{ij}},\quad i\in G^*_k\enspace,$$

where:

\begin{itemize}
    \item $M\in \ac{0,1}^{n\times p}$ has i.i.d Bernoulli entries with $\P\cro{M_{ij}=1}=\rho$. 
    \item $E\in\R^{n\times p}$ is a noise matrix  with i.i.d gaussian entries $E_{ij}\sim \mathcal{N}(0,1)$.
\end{itemize}

We denote by $X$ the signal matrix, with $X_{ij}=\mu_{kj}$ when $i\in G^*_k$. We call $M$ the mask; the entries $M_{ij}=0$ correspond to the entries that are missing. The particular case $\rho=1$ corresponds to the classical problem of clustering and has been studied deeply in the litterature \cite{lesieur2016phase,giraud2019partial,ndaoud2022sharp,LiuLi2022,Even24,Even25a,carpentier2026lowdegreelowerboundsclustering}.

\paragraph{Our goal} 
The clustering task is harder when the observation rate $\rho$ and the mean separation
\begin{equation}\label{eq:separation}
    \Delta^2=:\min_{k\neq l}\frac{\|\mu_k-\mu_l\|^2}{2}
\end{equation}
are smaller. Our goal is:
\begin{itemize}
\item[Q1] To identify the minimal fraction $\rho_c^{comp}$ (respectively $\rho_c^{stat}$) of observations below which clustering is impossible in polynomial-time (resp. without computational constraints), regardless how large the separation $\Delta^2$ is;
\item[Q2] To characterize the $\rho$-dependence of the minimum separation $\Delta_c^{comp}$ (respectively, $\Delta_c^{stat}$) required for clustering better than random guessing in polynomial time (resp., without computational constraints).
\end{itemize}
Our main contribution
is to exhibit computational thresholds, i.e conditions on $\rho$ or on $\Delta$ that are necessary for clustering in polynomial time. Analyzing all polynomial-time estimators is generally intractable. Following a common approach in the literature \cite{hopkins2018statistical,KuniskyWeinBandeira,SchrammWein22,luo2023computational}, we restrict our attention to the class of low-degree polynomials in the entries of the model, as a tractable surrogate. Throughout the paper, we say that the problem of clustering is low-degree hard when no polynomial of degree $D\leq \log(n)^{1+\eta}$ performs significantly better than random guessing, where $\eta$ is some small numerical constant.

Therefore, we will characterize low-degree thresholds $\rho_c^{LD}$ and $\Delta_c^{LD}$ below which clustering is impossible with $\log(n)^{1+\eta}$-degree polynomials. These thresholds $\rho_c^{LD}$ and $\Delta_c^{LD}$ are taken as surrogate for the computational thresholds $\rho_c^{comp}$ and $\Delta_c^{comp}$.

\paragraph{Guessing the thresholds} Our model with missing data can be written as

$$Y_{ij}=\rho\mu_{k^*_{i}j}+\bar{E}_{ij}$$
where $\pa{\bar{E}_{ij}=\pa{M_{ij}-\rho}\mu_{k^*_i j}+M_{ij}E_{ij}}_{ij\in[n]\times [p]}$ are independent and centered variables with variance upper-bounded by $\rho\pa{\max_{kj}\mu_{kj}^2+1}$. Suppose that the signal is homogeneous in the sense that $\mu_{kj}^2\asymp \Delta^2/p$. Then, the variance of the entries of $\bar{E}$ scales as $\rho\pa{\Delta^2/p+1}$. Dividing the matrix $Y$ by $\sqrt{\rho\pa{\Delta^2/p+1}}$, we obtain an effective separation which scales as $$\frac{1}{\rho\pa{\Delta^2/p+1}}\min_{k\neq l}\frac{1}{2}\|\rho \mu_k-\rho \mu_l\|^2\asymp \frac{\rho^2\Delta^2}{\rho\pa{\Delta^2/p+1}}\asymp \rho\pa{\Delta^2\wedge p}\enspace.$$

Applying wildly the results of \cite{Even24,Even25a} suggests the conjectures
\begin{conj}[Minimal observation rate]\label{conj:rho} In the dimensional regime covered by \cite{Even24,Even25a}, the critical observation rates for possible clustering with low-degree polynomials and without computational constraints are, up to some possible logarithmic multiplicative factors,
 \begin{equation}\label{eq:rho-guess}
        \rho_c^{LD}:=\min\pa{\frac{1}{\sqrt{p}}, \sqrt{\frac{K^2}{pn}}}   \qquad\text{and}\qquad     \rho_c^{stat}:= \max\pa{\frac{\log(K)}{p}, \sqrt{\frac{K\log(K)}{pn}}}.
    \end{equation}
\end{conj}
\begin{conj}[Minimal separation]
    In the dimensional regime covered by \cite{Even24,Even25a}, the critical separation for possible clustering with low-degree polynomials and without computational constraints are, up to some possible logarithmic factors,\label{conj:Delta}
 \begin{equation}\label{eq:Delta-guess}
 \pa{\Delta_c^{LD}}^2:=\frac{1}{\rho}\min\pa{\sqrt{p}, \sqrt{\frac{pK^2}{n}}} \qquad \text{and}\qquad        \pa{\Delta_c^{stat}}^2:=\frac{1}{\rho}\max\pa{\log(K),\sqrt{\frac{pK\log(K)}{n}}}.
    \end{equation}
\end{conj}

The heuristic leading to these conjectures is very far from being rigorous. Indeed, the noise $\bar{E}$ is not Gaussian nor has a small subGaussian norm, which is a standard assumption when analysing the performance of algorithms for clustering. Moreover, the variance of the entries depends on the corresponding labels. 

%{\color{red} enlever ce paragraphe ?} In Conjectures \ref{conj:rho} and \ref{conj:Delta}, ``sufficiently high'' dimension means $p\gtrsim \log(K)$ for the statistical thresholds. For the low-degree thresholds of clustering without missing data, the lower bound of \cite{Even25a} holds in dimension $p\geq \text{polylog}(n)$. However, for having a matching upper-bound, one needs at least $p\geq n/K^2$ (otherwise $\rho_c^{stat}\geq \rho_c^{LD}$ and $\Delta_c^{stat}\geq \Delta_c^{LD}$). Moreover, without missing data, \cite{Even25a} only finds matching low-degree upper bound either when $n\leq K^2$ or $p\geq n/K$. We refer to the discussion section for more details on the moderately low dimensions $p\leq n/K$.

Throughout this paper, the quantities $\rho_c^{LD}$, $\rho_c^{stat}$, $\Delta_c^{LD}$ and $\Delta_c^{stat}$ refer to the thresholds defined by \eqref{eq:rho-guess} and \eqref{eq:Delta-guess}.

\paragraph{Our contribution} We characterize in a large range of regimes the low-degree threshold of the problem and, in dimension $p\gtrsim \log(K)$, the statistical threshold of the problem, proving Conjectures \ref{conj:rho} and \ref{conj:Delta}. This answers the Questions (Q1) and (Q2).

\begin{enumerate}
    \item We establish in the low degree framework in high dimension $p\geq K^2$ that clustering is hard when $$\rho\leq_{\log} \rho_c^{LD}$$ even with an infinite separation $\Delta^2=+\infty$. We also prove that the fraction of observed data necessary for clustering without computational constraint is $\rho\gtrsim \rho^{stat}_c$. Comparing these two thresholds, we exhibit a computational gap in high dimension $p\geq \frac{n}{K^2}$ when the number of groups $K$ is large ($K\geq_{\log} 1$).

    \item When the fraction of observed data is low-degree sufficient ($\rho\geq_{\log}\rho_c^{LD}$) we prove that clustering is low-degree hard when $$\Delta^2\leq_{\log}\pa{\Delta^{LD}_c}^2\enspace.$$ We also establish with a random prior on the centers that this is sharp in high dimension $p\geq_{\log} \frac{n}{K}$: when $\Delta^2\geq_{\log}\pa{\Delta^{LD}_c}^2$ and $\rho\geq_{\log}\rho_c^{LD}$ a low-degree polynomial based on counting self-avoiding paths performs significantly better than random guessing. 
    
    When $\rho\geq_{\log}\rho_c^{stat}$, we establish the separation needed for clustering without computational constraints, namely $\Delta^2\gtrsim \pa{\Delta^{stat}_c}^2$.  
\end{enumerate}

These results exhibit a computational gap in (moderately) high dimension $p\geq \frac{n}{K^2}\vee K^2$ of amplitude at least $$\frac{\rho^{LD}_c}{\rho^{stat}_c}\geq_{\log} \sqrt{K}\wedge \sqrt{\frac{n}{K}}\quad \text{and} \quad \frac{\pa{\Delta^{LD}_c}^2}{\pa{\Delta^{stat}_c}^2}\geq_{\log} \sqrt{K}\wedge \sqrt{\frac{n}{K}}\enspace.$$
The computational gap with respect to the separation $\Delta^2$ is not surprising and also occures without missing data \cite{lesieur2016phase,Even24,Even25a}. The novelty of this work is a computational gap on the fraction of observed data needed for clustering.

Having missing data introduces new technical challenges in the analysis. For characterizing the low-degree threshold $\rho_c^{LD}$, our proof highly differs from the proof of the computational threshold for classical clustering \cite{Even25a}. We build upon the technics from \cite{SohnWein25} and we choose an adequate orthonormal basis to work with. This is combined with some technical combinatorial arguments. For the statistical threshold, the main difficulty is the upper-bound. As for classical clustering \cite{Even24}, we analyse a combinatorial optimization problem and we need to concentrate some quadratic forms of the noise uniformly over all partitions. The difference with \cite{Even24} lies in the fact that we have to control tightly quadratic forms of Bernoulli variables. This is much more challenging as generic concentration inequalities such as sparse Hanson-Wright inequality \cite{park2022sparsehansonwrightinequalitybilinear, he2026sparsehansonwrightinequalitiesapplications} are not sufficient.

\paragraph{Interpretation of the low-degree thresholds $\rho_c^{LD}$ and $\pa{\Delta_c^{LD}}^2$} The low-degree thresholds $\rho_c^{LD}$ and $\pa{\Delta_c^{LD}}^2$ are both expressed as the minimum of two thresholds which are each prevalent in two distinct regimes;
\begin{itemize}
    \item [] \emph{($n\geq_{\log}K^2$) : } In this regime where the number of points is sufficiently large, the low-degree thresholds $\rho_c^{LD}$ and $\pa{\Delta_c^{LD}}^2$ reduce to $$\rho_c^{LD}=\sqrt{\frac{K^2}{pn}}\enspace, \quad \text{and}\quad \pa{\Delta_c^{LD}}^2=\sqrt{\frac{pK^2}{\rho^2n}}$$
    These thresholds correspond, up to logarithmic factors, to the thresholds above which the largest eigenvalue of the Gramm matrix escapes from the bulk of eigenvalues. We propose the following heuristic for analysing this spectral property. We consider $K$ (almost) orthogonal centers $\mu_1,\ldots, \mu_K$ and we suppose for simplification that all the entries are of absolute value $\frac{\Delta^2}{p}$. We observe $Y_{ij}=M_{ij}\times \pa{\mu_{k^*_i j}+E_{ij}}$ with $\pa{M_{ij}}_{ij\in[n]\times [p]}$ i.i.d $\mathcal{B}\pa{\rho}$, $\mathcal{B}\pa{\rho}$ being the notation for a Bernoulli variable of paramter $\rho$, and $\pa{E_{ij}}_{ij\in[n]\times [p]}$ i.i.d Gaussian $\mathcal{N}\pa{0,1}$. The $Y_{ij}$'s have variance $\rho\pa{1+\pa{1-\rho}\frac{\Delta^2}{p}}$. We suppose $n\geq p$ and  we consider the centered Gramm matrix $\frac{1}{n}Y^T Y-\rho\pa{1+(1-\rho)\frac{\Delta^2}{p}} I_p$. The case $n\leq p$ can be handled similarly be analyzing  $\frac{1}{p}YY^T-\rho\pa{1+\pa{1-\rho}\frac{\Delta^2}{p}} I_n$. By centering $Y$ by its expectation $\rho X$, we get 
;
\begin{itemize}
    \item A noise term $\frac{1}{n}\pa{Y-\rho X}^T\pa{Y-\rho X}-\rho\pa{1+\pa{1-\rho}\frac{\Delta^2}{p}}  I_p$. Assuming $\rho^2 pn\geq_{\log} 1$, \cite{götze2022locallawssparsesample} suggests in an asymptotic framework that the eigenvalues of this noise term converge towards a Marchenko-Pastur law. In particular, we expect that its operator norm converges to $\pa{\rho\pa{1+\pa{1-\rho}\frac{\Delta^2}{p}}} \pa{\sqrt{2\frac{p}{n}}+\frac{p}{n}}\asymp \sqrt{\frac{p}{n}}\rho\pa{\Delta^2/p+1}$. We remark that the assumption $\rho^2 pn\geq_{\log}1$ is verified at the computational threshold $\rho\geq\rho_c^{LD}$ whenever $K\geq_{\log}1$. This assumption ensures that the degree (i.e the number of non-zero entries) of each row of the Gramm matrix concentrates. We emphasize that this is not a rigorous analysis of the quadratic noise term, since it only holds in a asymptotic regime and since the entries of $Y-\rho X$ are not identically distributed.  
    \item A signal term $\frac{\rho^2}{n}X^T X$ which is approximately a block diagonal matrix with blocks of size approximately $n/K$ and with entries of value $\frac{\rho^2}{n}\Delta^2$. Therefore, the largest eigenvalue of $\frac{\rho^2}{n}X^T X$ scales as $\frac{\rho^2}{K}\Delta^2$. 
    \item A crossed-product term that we forget here for sake of simplicity.
\end{itemize}
Hence, for having at least one eigenvalue that escapes from the bulk, one needs $\frac{\rho^2}{K}\Delta^2\gtrsim \sqrt{\frac{p}{n}}\rho \pa{\Delta^2/p+1}$, or equivalently $$\rho \gtrsim \sqrt{\frac{K}{pn}}\quad \text{and} \quad \Delta^2 \gtrsim \sqrt{\frac{pK^2}{\rho^2n}}\enspace.$$ Conversely, when $\rho \lesssim \sqrt{\frac{K}{pn}}$ or $\Delta^2 \lesssim \sqrt{\frac{pK^2}{\rho^2n}}$, no eigenvalue goes out of the bulk of the spectrum. This BBP type phase transition corresponds up to logarithmic factors to the computational barriers $\rho\leq_{\log} \rho_c^{LD}$ and $\Delta^2 \leq_{\log} \pa{\Delta_c^{LD}}^2$. This heuristic is not rigorous but gives an idea of the spectral nature of the computational barriers. 

\item [] \emph{($n\leq K^2$) : } In this particular regime where there is a large number of groups, the computational thresholds $\rho_c^{LD}$ and $\pa{\Delta_c^{LD}}^2$ reduce to $$\rho_c^{LD}=\sqrt{\frac{1}{p}}\quad \text{and}\quad \pa{\Delta_c^{LD}}^2=\frac{1}{\rho}\sqrt{p}\enspace.$$ 

The threshold $\rho_c^{LD}$ corresponds up to logaritmic factors to the threshold above which two given rows of the matrix $Y$ share common observed features. More precisely, when $\rho\gtrsim \log(n) \sqrt{\frac{1}{p}}$, then, with high probability, for all $i\neq i'\in[n]$, we have $$\sum_{j\in [p]}M_{ij}M_{i'j}\neq 0\enspace. $$ 
Above this threshold, provided $\Delta^2\gtrsim \frac{1}{\rho}\sqrt{\log(n)p}=\sqrt{\log(n)}\pa{\Delta_c^{LD}}^2$, it is possible to recover the hidden partition $G^*$ with pairwise comparison of the rows (using some hierarchical clustering procedure for example).
\end{itemize} 

\paragraph{Interpretation of $\rho_c^{stat}$} The statistical threshold $\rho_c^{stat}$ is the maximum of two thresholds. For being able to recover the hidden partition, one needs simultaneously: \begin{enumerate}
    \item $\rho \gtrsim  \frac{\log(K)}{p}$ which corresponds to the threshold above which we observe a large number of rows. If $\rho p\lesssim \eps \log(K)$, a fraction $\frac{1}{K^\eps}$ of the rows of $Y$ will not be observed. And, it will be impossible to assign these rows to any group better than at random;
    \item $\rho\gtrsim \sqrt{\frac{K\log(K)}{pn}}$ which corresponds to a ``connectivity'' threshold. Consider, for $k\in [K]$, the graph $\mathcal{G}_k$ with vertex set $G_k^*$ and with an edge between $i,i'\in G_k^*$ if and only if $i,i'$ share a common observed feature, i.e if $\sum_j M_{ij}M_{i'j}\geq 1$.  If $\rho\lesssim \eps\sqrt{\frac{K\log(K)}{pn}}$, a fraction $\frac{1}{K^\eps}$ of the nodes will be isolated nodes. It is impossible to assign those isolated nodes to a group better than at random. 
\end{enumerate}

\paragraph{Low-degree Framework} This framework is motivated by the study of computational thresholds in many unsupervised high dimensional statistical problems. Instead of studying the whole class of estimators that are computable in polynomial time, one focuses on the class of low-degree polynomials in the entries of the model. This framework has first been introduced for hypothesis testing problems as a surrogate for SOS lower bounds. The conjecture behind this framework \cite{hopkins2018statistical} is that, for regular enough hypothesis testing models, the performance of the best $\log(N)^{1+\eta}$-degree polynomial is as good as the performance of the best test that is computable in polynomial time, where $N$ is the "size" of the problem and $\eta$ some arbitrarly small constant. Later on, this framework has been generalized to estimation problems \cite{SchrammWein22}.

It has been shown with some very specific counterexamples that the low-degree  conjecture is not true in general 
\cite{buhai2025quasipolynomiallowdegreeconjecturefalse, jia2026lowdegreemethodfailspredict}. However, it is believed that this conjecture should hold in some canonical models, such as Gaussian additive models with a permutation invariant signal. Another motivation is that many of the state-of-the-art algortihms, including spectral methods and approximate message passing, can be approximated by low-degree polynomials. Hence, low-degree lower bounds can be seen as barriers against a large family of classical statistical methods. 

The low-degree framework has an history of success in predicting computational thresholds in many problems, such as clustering gaussian mixture models \cite{Even24,Even25a,carpentier2026lowdegreelowerboundsclustering}, stochastic block model \cite{SohnWein25, pmlr-v336-carpentier26a}, graphon estimation \cite{luo2023computational}, graph alignment \cite{evenganassali26,correlatedSBLChen26}, permutation estimation \cite{berenfeld2024seriation, even2026MFM}. We refer to the note \cite{wein2025computationalcomplexitystatisticsnew} for further discussion on this framework.

\paragraph{Litterature review} 
The problem of clustering in high dimension has been investigated in \cite{lesieur2016phase, LuZhou2016,fei2018hidden,giraud2019partial,Even24,Even25a}. \cite{lesieur2016phase} conjectures, in a heuristic from statistical physics studying AMP in a specific asymptotic regime with a few number of clusters, that clustering is hard below the BBP threshold $\Delta^4<\frac{pK^2}{n}$. This conjecture is generalized in the LD framework by \cite{Even25a,Even24} whenever $n\geq_{\log} K^2$. Conversely, in the particular regime $n\leq_{\log} K^2$, a simple procedure based on pairwise comparison of the distances beats the BBP threshold, and \cite{Even24,Even25a} also characterize the computational threshold in this regime up to logarithmic factors, namely $\Delta^2\leq_{\log} \sqrt{p}$. However, in low dimensions $p\leq \frac{n}{K}$, and when $n\in [K^2, K^c]$ for some numerical constant $c$, the computational barrier is not fully understood and the BBP threshold may be not sharp. \cite{carpentier2026lowdegreelowerboundsclustering} shows a new low-degree lower bound, proving that, even above the BBP threshold, clustering in moderately low dimensions can be low-degree hard.

The problem of clustering with missing data remains open on theoretical aspects. In the litterature of missing data, the main theoretical contributions are focused on completing a partially observed low rank matrix \cite{gao2015optimalcompletion,candes2009exact}. \cite{gaucher2021missingdata} is also interested in estimating the probability connections of a network with missing data. We refer to \cite{Bookmissingdata} for a general backround on statistics with missing data. 

In \cite{kunisky2024lowcoordinatedegreealgorithms}, the author studies lower bounds in hypothesis testing against low coordinate algorithms (a generalization of low-degree polynomials) in models with missing data (see Theorem 3.28). In particular, it is proven that in the spiked matrix model, having missing data shrinks the (squared) signal-to-noise ratio proportionally to the rate of missing data $\rho$. We point out that a recent work \cite{verchand2026highdimensionalestimationmissingdata} also studies computational thresholds for estimation with missing data. The difference is that their computational gap comes from the fact that the missingness mechanism is adversarial and not random.

\paragraph{Organization of the paper} 

In Section \ref{sec:LD}, we provide low-degree lower bounds, first on the fraction of observed data and then on the separation. Moreover, we analyse two specific polynomials to provide low-degree upper bounds and complete the low-degree analysis.

In Section \ref{sec:IT}, we study the statistical thresholds on the fraction of observed data and on the separation. First, we study a specific estimator, inspired by the exact $K$-means estimator. Then, we provide lower bounds on the statistical thresholds. 

The proof of the results are postponed to the Appendix sections.

\paragraph{Notation} Given a vector $v$, we write $\|v\|$ for its Euclidean norm, and $|v|_1$ for it $l_1$ norm. For a matrix $A$, we denote $\|A\|_F$  for its Frobenius norm, and $\|A\|_{op}$ for its operator norm.
For two function $u$ and $v$, we write $u\lesssim v$ if there a exists a numerical constant such that $u\leq c v$. We write $u\asymp v$ if $u\lesssim v$ and $v\lesssim u$. 
For two functions that may depend on $n$ and $p$, we write $u\leq_{\log} v$, if there exist  numerical constants $c$ and $c'$ such that $u\leq c \log^{c'}(np) v$. If $u,v$ also depend on some other parameter $\gamma$, we write $u\leq_{\log,\gamma} v$, if there exist a constant $c_\gamma$ depending only on $\gamma$ and a numerical constant $c'$ such that $u\leq c_\gamma \log^{c'}(np) v$. For a subset $S$, we write $|S|$ for its cardinality. 

We identify a matrix $\alpha\in \N^{n\times p}$ with the multiset of $[n]\times[p]$ containing $\alpha_{ij}$ copies of $(i,j)$. For $i\in [n]$, we write $\alpha_{i:}$ the $i$-th row of $\alpha$. Similarly, for $j\in [p]$, we write $\alpha_{:j}$ the $j$-th column of $\alpha$. We denote $supp(\alpha)=\ac{i\in [n], \alpha_{i:}\neq 0}$ and $col(\alpha)=\ac{j\in [p], \alpha_{:j}\neq 0}$. Then, we denote $\#\alpha=|supp(\alpha)|$ and $r_\alpha=r_\alpha$. Finally, we shall write $|\alpha|$ the $l_1$-norm of $\alpha$, which is the cardinality of $\alpha$ viewed as a multiset. Finally, $\alpha!$ stands for $\prod_{ij}\alpha_{ij}!$ and, for any real valued matrix $Q$, we define $Q^\alpha=\prod_{ij}Q_{ij}^{\alpha_{ij}}$.

For $W_1, \ldots, W_l$ random variables on the same space, we write $\cum\pa{W_1,\ldots,W_l}$ for their joint cumulant.

\section{Low degree threshold for clustering with missing data}\label{sec:LD}

%\cite{Even24} and \cite{Even25a} both suggest using LD lower bounds that there exists a computation information gap for clustering without missing data. This is therefore natural to believe that there should be a computation information gap on the separation $\Delta^2$ necessary for clustering in polynomial time. In addition, we characterize the necessary condition on $\rho$ for clustering with LD polynomials. This brings out a new phenomenon; even in the noiseless case, LD polynomials are not as performative as estimators without computational constraints.

In this section, we derive (i) a low-degree lower bound on the fraction of observed data $\rho$ (ii) low-degree lower and upper bounds on the separation $\Delta^2$. In both cases, for deriving our bounds, we choose randomly labels $\pa{k^*_i}_{i\in [n]}$. The partition $G^*$ is deduced from these labels by $G^*_k=\ac{i\in[n],\, k^*_i=k}$. 

As in \cite{luo2023computational}, we notice that low-degree polynomials are not well suited for directly outputting a partition $\hat{G}$. Instead, we focus on the problem of estimating the partnership matrix $\Gamma_{ij}^*=\1_{k_i^*=k_j^*}$. In \cite{Even25a} (Appendix A.2), the authors prove that the hardness of estimating the hidden labels $k^*$ with a small proportion of misclassified points is implied by the hardness of estimating $\Gamma^*$. 

Let $\R_D[Y]$ be the set of all polynomials in the observation $\pa{Y_{ij}}_{ij\in[n]\times [p]}$ of degree at most $D$ and let us consider the degree-$D$ minimum squared error

\begin{equation}\label{eq:MMSED}
    MMSE_{\leq D}:=\inf_{f_{ij}\in \R_D[W]}\frac{1}{n(n-1)}\E\cro{\sum_{i,j\in [n]}(f_{ij}-\Gamma^*_{ij})^2}=\inf_{f\in \R_D[Y]}\E\cro{\pa{f(Y)-\Gamma^*_{12}}}\enspace.
\end{equation}

We write in the following $x=\Gamma^*_{12}$. Constant estimators are independent of $x$ and correspond to random guessing. The best constant estimator $\hat{x}=\E\cro{x}$ has a square error $\mathbb{V}\cro{x}=MMSE_{\leq 0}$. We seek to identify regimes in which no low-degree polynomials perform significantly better than the trivial estimator $\E\cro{x}$. 

The next lemma, taken from \cite{SchrammWein22}, gives an alternate formulation of $MMSE_{\leq D}$.

\begin{lem}[\cite{SchrammWein22}]\label{lem:mmsetocorr}
    We have $MMSE_{\leq D}=\E\cro{x^2}-corr^2_{\leq D}$ where we define the degree-$D$ correlation \begin{equation}\label{eq:corr_D}
    corr^2_{\leq D}:=\sup_{f\in \R_D[W]:\,\E\cro{f^2(W)}\neq 0}\frac{\E\cro{xf(W)}^2}{\E\cro{f^2(W)}}\enspace.
\end{equation}
\end{lem}

In the light of this lemma, it is sufficient to upper bound the low-degree correlation \eqref{eq:corr_D}. Any constant estimator has a square correlation $\E\cro{x}^2$. Hence, having $corr^2_{\leq D}\sim \E\cro{x}^2$ for $D\asymp \log(n)^{1+\eta}$ for some constant $\eta$ is taken as evidence in the low-degree framework that the problem of clustering is hard.

\subsection{Low-degree threshold $\rho_c^{LD}$.}

In this section, we focus on charaterizing the minimal observation rate for clustering with low-degree polynomials. We seek to prove that, even when $\Delta=+\infty$, clustering can be low-degree hard when $\rho\leq_{\log}\rho_c^{LD}$, where $\rho_c^{LD}$ is defined by \eqref{eq:rho-guess}. We remark that, even if it means dividing the matrix $Y$ by $\Delta$, letting the separation go to infinity is equivalent to having no Gaussian noise.  

Therefore, we consider a noiseless model and we suppose that there is an even number of groups and we choose a specific prior on the hypercube for the centers $\mu_1,\ldots,\mu_{2K}$.

\begin{definition}\label{def:priorsym}
    We draw independently $k^*_1,\ldots, k^*_n$ uniformly at random on $\ac{1,\ldots, 2K}$. Then, we draw the centers $\mu_{2k}$, for $k\in [K]$, i.i.d and uniformly on the hypercube $\ac{-1,1}^p$. We set $\mu_{2k-1}=-\mu_{2k}$. We denote by $X\in \R^{n\times p}$ the matrix whose entries are $X_{ij}=\mu_{k^*_i j}$. We draw $M\in\R^{n\times p}$ with i.i.d entries $\mathcal{B}\pa{\rho}$ and we observe the matrix $W_{ij}:=M_{ij}\times \mu_{k^*_{i}j}$.
\end{definition}

The next theorem gives a lower-bound on $MMSE_{\leq D}$ (defined by \eqref{eq:MMSED}), and identifies a regime in which no low-degree polynomials perform significantly better than the trivial estimator $\hat{x}=\frac{1}{2K}$.

\begin{thm}\label{thm:LDsym}
Consider $D:=D(n)\in \N$ and suppose $K\geq 64D^6$. Then, if $$\zeta:=\frac{256D^8(1+2D)^8\rho^2}{(1-\rho)^2}\max\pa{K^2, p,n, \frac{pn}{K^2}}<1\enspace,$$
we have $$MMSE_{\leq D}\geq \frac{1}{2K}-\frac{1}{4K^2}\pa{1+\frac{4\sqrt{\zeta}(1+\sqrt{\zeta})}{\pa{1-\sqrt{\zeta}}^3}}\enspace. $$
\end{thm}

In a regime where $p\geq K^2$ and  \begin{equation*}
    \rho\leq_{\log} \rho_c^{LD}=\min\pa{\sqrt{\frac{1}{p}},\sqrt{\frac{K^2}{pn}}}\enspace,
\end{equation*} 
Theorem \ref{thm:LDsym} implies that $MMSE_{\leq \log(n)^{1+\eta}}=\frac{1}{2K}-\frac{1}{4K^2}\pa{1+o(1)}$. Since the failure of degree $D\asymp \log(n)^{1+\eta}$ polynomials is considered as evidence of hardness, Theorem \ref{thm:LDsym} suggests that clustering is hard, even without noise or equivalently with an infinite separation, when $\rho\leq_{\log}\rho_c^{LD}$.

Comparing $\rho_c^{LD}$ with the statistical threshold $\rho_c^{stat}= \frac{\log(K)}{p}+\sqrt{\frac{\log(K)K}{pn}}$   (characterized rigorously in Section \ref{sec:IT}), this gives evidence of a computational gap due to the missing data when $K\geq_{\log} 1$ and $p\geq_{\log}\frac{n}{K^2}\vee K^2$.

In our analysis, the hypothesis $p\geq K^2$ seems to be only technical. We believe that this low-degree lower bound on $\rho$ should also hold for smaller dimensions.

\subsection{Low-degree threshold $\Delta_c^{LD}$.}

We consider $\rho\geq \rho_c^{LD}$ and we seek to identify the minimal separation necessary for clustering with low-degree polynomials. For our analysis, we choose to work here with a Gaussian prior. 

\begin{definition}\label{def:prior}
    We draw independently $k_1^*,\ldots,k_n^*$ uniformly at random from $\{1,\ldots,K\}$. Then, the centers $\mu_1,\ldots,\mu_K$ are drawn i.i.d and $\mu_k\sim \mathcal{N}\pa{0, \lambda^2 I_p}$ for some parameter $\lambda>0$.  
\end{definition}

Under this prior and when $p\gtrsim  \log(K)$, we remark that $\Delta^2=\bar{\Delta}^2(1+o_p(1))$ with high probability, where $\bar{\Delta^2}=p\lambda^2$. Thus, a lower-bound depending on $\bar{\Delta^2}=p\lambda^2$ gives conditions on the separation needed for clustering. Again, we seek to control the degree-D minimum squared error \eqref{eq:MMSED}. The next theorem identifies a regime in which no low-degree polynomials performs significantly better than the trivial estimator $\hat{x}=\E\cro{x}$.

\begin{thm}\label{thm:LDlower}
    Let $D\in \N$ and suppose $\rho p\geq D^5$ and $$\zeta:=\max\pa{\frac{\bar{\Delta}^4}{p^2} D^{14}, \frac{\bar{\Delta}^4}{p}\rho^2  D^9, \frac{\rho^2 n\bar{\Delta}^4}{pK^2}}<1\enspace.$$ Then, under the prior of Definition \ref{def:prior}, we have $$MMSE_{\leq D}\geq \frac{1}{K}-\frac{1}{K^2}\cro{1+\frac{\sqrt{\zeta}\pa{\zeta+4\sqrt{\zeta}+1}}{\pa{1-\sqrt{\zeta}}^4}}\enspace.$$
\end{thm}

Since having $MMSE_{\leq D}\geq \frac{1}{K}(1+o(1))=MMSE_{\leq 0}(1+o(1))$ for $D=\log(n)^{1+\eta}$ suggests, under the low degree conjecture, the hardness of clustering, Theorem \ref{thm:LDlower} establishes that, in the regime $\rho\geq \rho_c^{LD}$, clustering is hard when $$\Delta\leq_{\log} \Delta_c^{LD}\enspace.$$ 

The computational threshold $\Delta_c^{LD}$  is a resclaling by $\sqrt{\rho}$ of the computational threshold of vanilla clustering obtained by \cite{Even24,Even25a}. This rescaling has also been obsvered by \cite{kunisky2024lowcoordinatedegreealgorithms} in other problems, such as in the spiked matrix model.

Together with the satistical upper bound proven later as Theorem \ref{thm:ITupperbound}, Theorem \ref{thm:LDlower} exhibits a computational gap when $p\geq_{\log}\frac{n}{K^2}\vee 1$ and when $K\geq_{\log} 1$.

\paragraph{Matching low-degree upper-bound above the BBP threshold when $p\geq \frac{n}{K}$.} In the regime $n\geq_{\log}K^2$, Theorem \ref{thm:LDlower} upper-bounds the low-degree correlation \eqref{eq:corr_D}  and obtains $corr_{\leq D}^2\leq \mathcal{O}\pa{\frac{1}{K^2}}=\mathcal{O}\pa{\E\cro{x}^2}$
when $$\bar{\Delta}^2\leq (1-\eps)\pa{\Delta_c^{LD}}^2$$ with, in this regime, $\pa{\Delta_c^{LD}}^2=\sqrt{\frac{pK^2}{\rho^2n}}$ corresponding to a BBP type phase transition (see the heuristic in the introduction). The next proposition shows that, in high dimension $p\geq_{\log} \frac{n}{K}$, non-trivial estimation of $\Gamma^*$ under the prior of Definition $\ref{def:prior}$ is possible with low-degree polynomials above the threshold $$\bar{\Delta}^2> \pa{1+\eps} \sqrt{\frac{pK^2}{\rho^2n}}\enspace,$$
when, in addition, the rate of observed data is sufficiently large, i.e $\rho\geq_{\log} \rho_c^{LD}$.

\begin{thm}\label{prop:UBLDspectralMDsimple}
    Let us fix $\eps,\gamma>0$ and suppose we are in a regime $n,p,K\to \infty$ and $D=D(n)\geq_{\eps,\gamma} \log(n)$. Suppose $p\geq_{\log,\eps,\gamma} \frac{n}{K}\vee K$, $n\geq_{\log,\eps,\gamma} K$, $K\geq_{\log} 1$ and $\rho \geq_{\log} \sqrt{\frac{K^2}{pn}}$. Then, if $$\bar{\Delta}^2> \pa{1+\eps} \sqrt{\frac{pK^2}{\rho^2n}}\enspace,$$
    we have $$corr^2_{\leq D}\geq \frac{\gamma}{K^2}$$
\end{thm}

Together with Theorem \ref{thm:ITlowerseparation}, Proposition \ref{prop:UBLDspectralMDsimple} shows the exact sharpness of the threshold $\pa{\Delta_c^{LD}}^2$ in high dimension $p\geq_{\log}\frac{n}{K}$ and when $n\geq_{\log} K^2$, in the regime where $\rho\geq_{\log} \rho_c^{LD}$. 

In moderately low dimension $p\leq_{\log} \frac{n}{K}$, the computational threshold is not clear, even without missing data. We discuss this more deeply in Section \ref{sec:discussion}. 

\paragraph{Matching low-degree upper bound in the regime $n\leq_{\log}K^2$} In the regime $n\leq_{\log} K^2$, we have $$\pa{\Delta_c^{LD}}^2=\sqrt{\frac{p}{\rho^2}}\enspace.$$ This suggests that a method based on pairwise comparison of the distances should be optimal. We analyse in the next proposition the performance of a polynomial which compares the distance between the first two rows of the matrix $Y$, provided $\rho\gg \rho_c^{LD}$.

\begin{prop}\label{prop:UBLDhierMD}
    Let us fix $\gamma>0$. Suppose that $K\geq 2\gamma$, $\bar{\Delta}^2 \geq \sqrt{\frac{24\gamma p}{\rho^2}}$ and $\rho\geq \sqrt{24\gamma}\rho_c^{LD}$. Then, under the prior of Definition \ref{def:prior}, we have $corr_{\leq 2}^2\geq \frac{\gamma}{K^2}$. 
\end{prop}

\section{Statistical threshold for clustering with missing data}\label{sec:IT}

In this section, we seek to characterize the minimax conditions on the separation $\Delta^2$ and the fraction of observed data $\rho$ such that clustering is possible without any computational constraint. As in \cite{Even24,giraud2019partial}, we define the proportion of misclassified points \begin{equation}\label{eq:errorclustering}
    err(G,G^*):=\min_{\psi \in \mathcal{S}_K}\frac{1}{2n}\sum_{k\in [K]}|G_{\psi(k)}\cap G^*_k|\enspace,
\end{equation}
where we write $\mathcal{S}_K$ the set of all permutations of $[K]$. Our goal is to find an estimator which has a small error $err(\hat{G}, G^*)$ with high probability or equivalently in expectation. 

In the previous low-degree analysis, we were working with a specific prior on the centers and on the partition. In this section, for the upper bound, we do not assume any prior distribution on those hidden parameters. However, we make the following classical assumptions on the model.

\begin{ass} \label{ass:balanced}
    We suppose that the groups are balanced, i.e there exists $\gamma>0$ such that $$\frac{\max_k |G^*_k|}{\min_k |G^*_k|}\leq \gamma\enspace.$$
\end{ass}

\begin{ass}\label{ass:separation}
    There exists a numerical constant $c>0$ such that $\|\mu_k\|^2\leq c\Delta^2$, where we recall that $
    \Delta^2$ is the separation \eqref{eq:separation}. 
\end{ass}

\begin{ass}\label{ass:homogeneity}
    We suppose $\sup_{kj}\mu_{kj}^2\leq t$ for some parameter $t>0$.
\end{ass}

Assumption \ref{ass:homogeneity} ensures that the signal is not concentrated on only a few columns of the matrix. This is necessary if one wants to be able to observe the signal with high probability. A similar assumption on the infinity norm of the signal is made for matrix completion (Definition 5 of \cite{gao2015optimalcompletion} or Theorem 3 of \cite{klopp2014noisy}). In this section, we (i) analyse a specific estimator (ii) derive lower bounds with a Gaussian prior to prove the optimality of this estimator. This characterizes the statistical threshold of the problem, with only a logarithmic gap in a specific regime.

Throughout this section, we denote by $\mathcal{G}_K$ the set of all partitions of $[n]$ into $K$ groups, and $\mathcal{G}_K^\gamma$ the set of all $\gamma$-balanced partitions, i.e partitions satisfying Assumption \ref{ass:balanced}.

\subsection{An estimator that achieves the minimax optimal rate}

For a partition $G\in \mathcal{G}_K$, we define the normalized partnership matrix $B\in \R^{n\times n}$ as $$B_{ab}:=\sum_{k\in [K]}\1_{a,b\in G_k}\frac{1}{|G_k|}\enspace.$$

In \cite{Even24}, the minimax optimal estimator for clustering Gaussian mixtures is the exact $K$-means estimator, which maximizes over all possible partitions $G$ the criterion $$Crit_{K\text{-means}}(G)=\sum_{j}\sum_{a,b\in [n]}B_{ab}Y_{aj}Y_{bj}\enspace.$$

However, in the presence of missing data, we are not able to analyse directly this estimator and we need to modify the criterion. 

A first issue coming from missing data is the control of quadratic forms of Bernoulli variables. To be able to do this, we shall us some trick that enables us to pretend that we have two independent Bernoulli masks $M,M'$. Concretly, we draw $\pa{q_{aj}}_{aj\in[n]\times [p]}$ independent Bernoulli variables of parameter $\frac{1}{2}$, and for any partition $G$, we define 
$$Crit(G)=\sum_{j}\sum_{a,b\in [n]}q_{aj}(1-q_{bj})M_{aj}M_{bj}B_{ab}Y_{aj}Y_{bj}\enspace.$$

We define the estimator $\hat G$ by 

\begin{equation}\label{def:estimatorminimax}
    \hat G\in \argmax_{\mathcal{G}^\gamma_K(\rho)}Crit(G)\enspace,
\end{equation}

with $\mathcal{G}^\gamma_K(\rho)$ the set of all $\gamma$-balanced permutations (i.e satisfying Assumption \eqref{ass:balanced}), which additionaly satisfy

\begin{equation}\label{eq:conditionpartitionrows}
\sup_{a,j}\sum_b B_{ab}M_{bj}\leq 2\rho + 12\frac{\gamma K}{n}\log(np)\enspace.
\end{equation}

Condition \eqref{eq:conditionpartitionrows} is very helpful in our analysis, in particular for controlling the operator norm of the matrix $B\odot M$ defined by $\pa{B\odot M}_{ij}=B_{ij}M_{ij}$. We check with the next lemma that the true hidden partition $G^*$ satisifies Condition \eqref{eq:conditionpartitionrows} with high probability.

\begin{lem}\label{lem:truepartition}
    With probability at least $1-\frac{1}{n^2}$, the hidden partition $G^*$ satisfies \eqref{eq:conditionpartitionrows}.
\end{lem}

\begin{proof}[Proof of Lemma \ref{lem:truepartition}]
Let us fix $a\in [n]$ and $j\in [p]$. We have $$\sum_b B^*_{ab}M_{bj}=\frac{1}{|G^*_{k^*_a}|}\sum_{b\in G^*_{k^*_a}}M_{bj}\enspace,$$ which is the empirical mean of $|G^*_{k^*_a}|$ iid Bernoulli variables of parameter $\rho$. Using Bernstein inequality, we get that, for any positive $x$, with probability at least $1-e^{-x}$,

$$\sum_b B^*_{ab}M_{bj}\leq \rho + \sqrt{\frac{2\rho x}{|G^*_{k^*_a}|}}+\frac{2x}{3|G^*_{k^*_a}|}\leq 2\rho+3\frac{\gamma K}{n}x\enspace.$$

Taking $x=\log(n^3p)$ and doing an union bound over all $a,j\in [n]\times [p]$ leads to the sought result.
\end{proof}

We prove in Section \ref{prf:ITupperbound} the following theorem, which gives an upper bound on the error of the estimator $\hat G$.

\begin{thm}\label{thm:ITupperbound}
    Suppose Assumptions \ref{ass:balanced},\ref{ass:separation} and \ref{ass:homogeneity} hold. There exists numerical constants $C,c_1, c_2, c_3, c_4$ and $c_5$ such that the following holds with probability at least $1-\frac{c_1}{n^2}$ whenever $n\geq C\gamma^2 K$. Suppose that the separation condition
    
    \begin{equation}\label{eq:separationconditionIT}
        \rho^2\Delta^2\geq c_2\cro{\pa{\rho+\frac{\gamma K}{n}\log(np)}(1+t)\gamma\pa{\gamma+\log(K)}+\rho\sqrt{\frac{\gamma^2 pK}{n}\pa{\gamma+\log(K)}}}\enspace,
    \end{equation}    
    
    holds, then, 
    
    \begin{equation}\label{eq:expdecay}
        err(\hat{G}, G^*)\leq c_3\exp\pa{-c_4\cro{\frac{\rho^2\Delta^2}{\pa{\rho+\frac{\gamma K}{n}\log(np)}(1+t)\gamma}\wedge \frac{\rho^2\Delta^4n}{\gamma^2 K p}}}\enspace.
    \end{equation}
\end{thm}

Suppose that \eqref{eq:separationconditionIT} holds with the numerical constant $c_2$ large enough. Then, \eqref{eq:expdecay} ensures that $err(\hat{G}, G^*)\leq \frac{1}{K^{uc_2}}$, with $u$ some numerical constant. Hence, partial recovery of $G^*$ is possible when \eqref{eq:separationconditionIT} is satisfied.

\paragraph{Implicit Condition on $\rho$.}

From Condition \eqref{eq:separationconditionIT}, we deduce in particular that $$\rho^2\Delta^2\gtrsim t\gamma\pa{\rho+\frac{\gamma K}{n}\log(np)}\pa{\gamma+\log(K)}\enspace.$$ 

And, since $t\gtrsim \frac{\Delta^2}{p}$, we deduce  

\begin{equation*}
    p\rho^2\gtrsim \gamma\pa{\rho+\frac{\gamma K}{n}\log(np)}\pa{\gamma+\log(K)}\enspace,
\end{equation*}

or equivalently \begin{equation}\label{eq:conditionrho}
    \rho\geq_{\log,\gamma}\rho_c^{stat}\enspace.
\end{equation}
Condition \eqref{eq:conditionrho} is a neccesary condition for Theorem \ref{thm:ITupperbound}, even with an infinite separation. We prove below the optimality (up to a logarithmic factor) of this condition: clustering is impossible with a small error when \eqref{eq:conditionrho} is not satisfied.

\paragraph{Simplified version of \eqref{eq:separationconditionIT}: condition on the separation.} When we suppose that \eqref{eq:conditionrho} holds, and if we suppose that $t\leq  1$, Condition \eqref{eq:separationconditionIT} reduces to \begin{equation}\label{eq:ITseparationsimple}
    \Delta^2\geq_\gamma \pa{\Delta_c^{stat}}^{2}\enspace,
\end{equation}
where we recall that $\pa{\Delta_c^{stat}}^{2}=\rho^{-1}\cro{\log(K)+\sqrt{\frac{pK\log(K)}{n}}}$. 
This condition on the separation is a rescaling by the fraction of observed data $\rho$ of the the statistical threshold of clustering without missing data \cite{Even24}. In Theorem \ref{thm:ITlowerseparation}, we prove that this separation condition is necessary for having a small proportion of misclassified points. 

\paragraph{Influence of $t$.} Suppose that the condition on the separation $\Delta^2\geq_\gamma \pa{\Delta_c^{stat}}^{2}$ is satisfied. Then, for applying Theorem \ref{thm:ITupperbound}, one needs $t\leq_{\gamma,\log} \frac{\rho^2\Delta^2}{\rho+\frac{K}{n}}.$ This condition on $t$ allows us to control the deviations of the quadratic forms involving the Bernoulli variables. 

We remark that, at the statistical threshold $\Delta^2=_{\log,\gamma}\pa{\Delta_c^{stat}}^2$ and with $\rho\geq_{\log,\gamma}\rho_c^{stat}$, we have $$\Delta^2=_{\log,\gamma}\frac{1}{\rho}+\frac{1}{\rho}\sqrt{\frac{pK}{n}}\leq_{\log,\gamma} p\enspace.$$
In a canonical model where all the entries are of the same order (up to logarithmic factors), we have $\Delta^2=_{\log,\gamma} pt$, which leads to $$t\leq_{\log,\gamma}1\enspace.$$
Therefore, in such a model, the condition on $t$ is redundant with the conditions on $\Delta^2$ and $\rho$. The condition on $t$ becomes relevant when the model is non homogeneous, i.e when some entries of the signal matrix $X=\frac{1}{\rho}\E\cro{Y}$ explode.

\subsection{Lower bounds on the statistical threshold}

In this section, we lower bound the statistical thresholds on the fraction of observed data $\rho$ and on the separation $\Delta^2$. To do so, we choose a Gaussian prior on the centers $\mu_1,\ldots,\mu_K$.

\begin{definition}\label{def:priorcenters}
    The centers $\mu_1,\ldots,\mu_K$ are drawn i.i.d and $\mu_k\sim \mathcal{N}\pa{0, \lambda^2 I_p}$ for some parameter $\lambda>0$. 
\end{definition}

For $G\in\mathcal{G}_K$, we write $Y\sim \P_{G}$ (and write $\E_G\cro{f(Y)}$ the corresponding expectation) if:\begin{enumerate}
    \item $\mu_1,\ldots,\mu_K$ are drawn accordingly to \eqref{def:priorcenters}
    \item There exists a matrix $E\in \R^{n\times p}$ with i.i.d $\mathcal{N}\pa{0,1}$ entries and a matrix $M$ with $\mathcal{B}\pa{\rho}$ entries such that, $$Y_{ij}=M_{ij}\times\pa{\mu_{kj}+E_{ij}},\quad \forall k\in[K],\,\forall i\in G_k\enspace. $$
\end{enumerate}

With high probability when $p\gtrsim \log(K)$, with the $\mu_k$'s drawn according to \eqref{def:priorcenters}, the separation is $$\Delta^2=\bar{\Delta}^2\pa{1+o_p(1)}\quad, \text{with }\, \bar{\Delta}^2=p\lambda^2\enspace,$$

and, with high probability, $\max_{kj}|\mu_{kj}|\lesssim \sqrt{\log(np)}\lambda$ and $\max_k \|\mu_k\|^2\lesssim \bar{\Delta}^2$. These observations suggest that this prior is well chosen for understanding the influence of the separation and of the fraction of observed data $\rho$.

\textbf{Impossibility when $\rho\lesssim \rho_c^{stat}$.} First, we prove that, up to logarithmic factors, the condition on the fraction of observed data \eqref{eq:conditionrho} is necessary. 

\begin{thm}\label{thm:ITlowerrho}
    There exists numerical constants $c,c', C$ such that the following holds for all $\eps>0$. Suppose that $n\geq c'K$ and $p\geq C\log(K)$. Then, under the prior \eqref{def:priorcenters}, if $\rho p\wedge \frac{\rho^2pn}{K}\leq c\eps \log(K)$, $$\inf_{\hat{G}:\R^{n\times p}\to \mathcal{G}}\sup_{G\in\mathcal{G}_K^{\frac{3}{2}}}\E_G\cro{err(G,\hat{G})}\geq \frac{b}{K^\eps}\enspace. $$
\end{thm}

Taking $\eps\asymp \frac{1}{log(K)}$, Theorem \ref{thm:ITlowerrho} implies that for having $err(\hat{G},G^*)$ arbitrarly small, on needs to have $\rho \gtrsim \rho_c^{stat}/\log(K)$. Moreover, if one wants to have a polynomial decrease of the error, the condition $\rho \gtrsim \rho_c^{stat}$ is necessary. This matches, up to some logarithmic factor, the condition \eqref{eq:conditionrho} necessary for clustering using the estimator \eqref{def:estimatorminimax}. A natural question is to investigate if the term $\log(np)$ in \eqref{eq:conditionrho} is necessary.

\paragraph{Impossibility when $\bar{\Delta}^2\lesssim \pa{\Delta_c^{stat}}^2$.} The next theorem provides a lower bound on the proportion of misclassified points when \eqref{eq:ITseparationsimple} is not satisfied, under the prior \eqref{def:priorcenters}.

\begin{thm}\label{thm:ITlowerseparation}
    Suppose $n\geq CK$ and $K\geq K_0$ for some numerical constants $K_0, C$. There exists numerical constants $c,b$ such that the following holds under the prior \eqref{def:priorcenters}. Suppose that $$\rho p\lambda^2\leq c\cro{\log(K)+\sqrt{\frac{pK}{n}\log(K)}}\enspace,$$
    then, $$\inf_{\hat{G}:\R^{n\times p}\to \mathcal{G}_K}sup_{G\in \mathcal{G}_K^{\frac{3}{2}}}\E_G\cro{err(\hat{G}, G)}\geq b\enspace.$$
\end{thm}

Theorem \ref{thm:ITlowerseparation} together with Theorem \ref{thm:ITupperbound} characterizes  in high dimension $p\gtrsim \log(K)$ the statistical threshold when Assumption \eqref{ass:homogeneity} is satisfied with $t\leq 1$, which is up to some multiplicative constant $$\pa{\Delta_c^{stat}}^2\asymp \frac{1}{\rho}\cro{\log(K)+\sqrt{\frac{pK\log(K)}{n}}}\enspace.$$

\section{Discussion}\label{sec:discussion}

\paragraph{Computational threshold in moderately low dimensions.} In the regime $n\geq_{\log}K^2$, our low-degree lower bound and our low-degree upper bound match only in the high dimensional regime $p\geq \frac{n}{K}$. An interesting and natural line of of work would be to determine the computational threshold in moderately low dimensions $p\leq \frac{n}{K}$. To give some insight, in classical clustering without missing data, the approach is to apply a low dimensional procedure after a dimensional reduction with a spectral method. A potential direction would be to adapt a clustering procedure in low dimension (such as \cite{LiuLi2022}) to the framework with missing data. Even without missing data, this strategy only works when $n\geq K^c$ for some numerical constant $c$. In the particular regime where $n\in [K^2, K^c]$ and $p\ll \frac{n}{K}$, a new computational barrier \cite{carpentier2026lowdegreelowerboundsclustering} suggests hardness of clustering above the BBP threhold. An open question, which is also still open without missing data, is to characterize the computational threshold in this regime.   

In the same spirit of tackling lower dimensions, a limitation of our low-degree lower bound on the rate of observed data $\rho$ is the hypothesis $p\geq K^2$. We believe that this condition is artificial and only technical.

\paragraph{Logarithmic Factors}
In our analysis, the thresholds $\rho_c^{LD}$ and $\rho_c^{stat}$ are characterized only up to logarithmic factors. It would be interesting to refine the analysis for characterizing exactly those thresholds. In particular, we may want to characterize exactly the BBP type spectral phase transition with missing data.

\paragraph{Polynomial time upper-bounds} The focus of this present paper is to give an insight on the theoretical aspects of clustering with missing data. We mainly focus on characterizing the hardness of the problem, both on the computational and informational aspects, bringing out the influence of missing data. Hence, we do not propose any practical polynomial time algorithm that would have theoretical guarentees conditionally on the separation of the clusters. This would be an interesting direction to consider, but beyond the scope of this current work. 

The low-degree upper-bound of Theorem \ref{prop:UBLDspectralMDsimple} is not based on an algorithm computable in polynomial time. Indeed, counting self-avoiding paths of logarithmic lenght takes approximatively $\pa{np}^{\log(n)}$ time.  This still suggests that one should consider spectral methods as potential candidate for clustering in polynomial time in the regime $p\geq_{\log}n/K$. 

\paragraph{On the different priors.} In the two different low-degree lower bounds, we use two distincts priors for the choice of the centers (a prior on the hypercube for $\rho_c^{LD}$ and a Gaussian prior for $\pa{\Delta_c^{LD}}^2$). Our noiseless low-degree lower bound for the characterization of $\rho_c^{LD}$
would not work with a Gaussian prior. Indeed, without noise and with a Gaussian prior, we could use the positive separation of the centers on every dimension to estimate the labels. We choose to work with a prior on the hypercube because it has a null separation on each column ($\P\cro{\mu_{2k,j}=\mu_{2k',j}}=\frac{1}{2}$ for all $j\in [p]$ and for all $k\in [K]$). It appears that such a prior is the bottleneck for clustering without noise.

For our low-degree lower and upper bounds with noise, our choice of a Gaussian prior is mainly motivated by the simplication of the computations. In fact, we could have obtained the same upper and lower bounds, up to some logarithmic factors, with a prior on the hypercube.

\paragraph{Other frameworks of missing data} Our analysis is focused on the missing completly at random framework, which is a canonical benchmark but not adapted to real work data such as biological data. A remaining question is to investigate the influence of missing data both on the statistical threshold and the computational threshold when the missing data procedure is not completly random. A direction would be to consider a missingness mechanism that is either completely adversarial or that depends on the value of each entry (e.g the model of clustering with non-ignorable missing data\cite{duroydechaumaray2023clustering}). Even for supervised mean and covariance estimation, \cite{verchand2026highdimensionalestimationmissingdata} suggests that having an adversarial missingness mechanism leads to a computational gap.

\medskip
\medskip

\paragraph{Acknowledgments.}
I would like to thank my PhD advisors Christophe Giraud and Nicolas Verzelen for their guidance and insightful feedback on this work. This work has been partially supported by ANR-19-CHIA-0021-01 (BiSCottE, ANR).

\paragraph{AI Statement.} This work was carried without the help of artificial intelligence, except for identifying related publications in the litterature and checking typos.

%\newpage
\printbibliography

\newpage

\appendix

\tableofcontents
\addtocontents{toc}{\protect\setcounter{tocdepth}{2}}
\section{Proof for the low-degree thresholds}

This section is devoted to proving Theorem \ref{thm:LDsym}, Theorem \ref{thm:LDlower} and Proposition \ref{prop:UBLDspectralMDsimple}. Throught this section, we will consider elements $\alpha\in\N^{n\times p}$. To such an element, we assign $\mathcal{G}_\alpha$ a bipartite multigraph on edge sets $U=\ac{u_1,\ldots, u_n}$ and $V=\ac{v_1, \ldots, v_n}$ with $\alpha_{ij}$ edges between nodes $u_1$ and $v_j$. We call $U(\alpha)$ (resp. $V(\alpha)$) the non-isolated nodes of $\mathcal{G}_\alpha$ from the set $U$ (resp. V). We write $\mathcal{G}_\alpha^-$ the restriction of $\mathcal{G}_\alpha$ to its non-isolated nodes.

For $i\in [n]$, we write $\alpha_{i:}$ the $i$-th row of $\alpha$. Similarly, for $j\in [p]$, we write $\alpha_{:j}$ the $j$-th column of $\alpha$. We denote $supp(\alpha)=\ac{i\in [n], \alpha_{i:}\neq 0}$ and $col(\alpha)=\ac{j\in [p], \alpha_{:j}\neq 0}$. Then, we denote $\#\alpha=|supp(\alpha)|$ and $r_\alpha=r_\alpha$. Finally, we shall write $|\alpha|$ the $l_1$-norm of $\alpha$, which is the cardinality of $\alpha$ viewed as a multiset. Finally, $\alpha!$ stands for $\prod_{ij}\alpha_{ij}!$ and, for any real valued matrix $Q$, we define $Q^\alpha=\prod_{ij}Q_{ij}^{\alpha_{ij}}$.

For any $\alpha\in\N^{n\times p}$, we write $\alpha\wedge 1\in \ac{0,1}^{n\times p}$ defined by $\pa{\alpha\wedge 1}_{ij}=\1\ac{\alpha_{ij}\neq 0}$. For $\alpha,\beta\in\N^{n\times p}$, we write $\beta\leq \alpha$ if and only if, for all $i,j\in [n]\times [p]$, we have $\beta_{ij}\leq \alpha_{ij}$. We write $\beta<\alpha$ if $\beta\leq \alpha$ and $\beta\neq \alpha$.

\subsection{Proof of Theorem \ref{thm:LDsym}}\label{prf:LDsym}

We recall that we define

$$\zeta:=\frac{256D^8(1+2D)^8\rho^2}{(1-\rho)^2}\max\pa{K^2, p,n, \frac{pn}{K^2}}\enspace,$$

and we suppose that $\zeta<1$. We recall the definition $x=\1\ac{k^*_1=k^*_2}$ and we seek to lower bound $MMSE_{\leq D}$ defined by \eqref{eq:MMSED}. By remplacing any polynomial $f$ by $f-\frac{1}{2K}$, we have $MMSE_{\leq D}=\inf_{f\in\R_D[W]}\E\cro{\pa{f(W)-(\Gamma^*_{12}-\frac{1}{2K})}}$. We write $y=\Gamma^*_{12}-\frac{1}{2K}=x-\frac{1}{2K}$.

We recall the definition of the  squared low-degree correlation \eqref{eq:corr_D}

\begin{equation*}
    corr^2_{\leq D}:=\sup_{f\in \R_D[W]:\,\E\cro{f^2(W)}\neq 0}\frac{\E\cro{yf(W)}^2}{\E\cro{f^2(W)}}\enspace.
\end{equation*}

Lemma \ref{lem:mmsetocorr} ensures that upper bounding $corr^2_{\leq D}$ is sufficient. Our approach to upper-bound this correlation is based on the technics of \cite{SohnWein25}. The idea is to decompose the denominator of \eqref{eq:corr_D} on an orthonormal family of $L_2\cro{M,k^*,X}$ and the numerator on a basis of $\R_{D}\cro{W}$.For that purpose, we define;

\begin{enumerate}
    \item $\phi_{\alpha}(W)=\prod_{ij\in\alpha}\pa{W_{ij}\1_{\alpha_{ij}=1}+(W^2_{ij}-\rho)\1\ac{\alpha_{ij}=2}}$ for $\alpha\in \ac{0,1,2}^{n\times p}$;
    \item For $\gamma\in [K]^{supp(\alpha)}$, we define $$\psi_{\alpha,\gamma}(M,k^*, X)=\pa{2K}^{\#\alpha/2}\pa{\frac{1}{\rho(1-\rho)}}^{\frac{|\alpha\wedge 1|}{2}}\pa{M-\rho}^{\alpha\wedge 1}\1\ac{k^*_i=2\gamma_i,\,\,\forall i\in supp(\alpha)}X^{\alpha}\enspace.$$
\end{enumerate}

We write $\ac{0,1,2}^{n\times p}_{\leq D}$ the set of $\alpha\in \ac{0,1,2}^{n\times p}$ satisfying $|\alpha|\leq D$. The two next lemmas check that the chosen families of polynomials satisfy the seeked properties. 

\begin{lem}\label{lem:basis}
$\pa{\phi_{\alpha}}_{\alpha\in\ac{0,1,2}_{\leq D}^{n\times p}}$ is a basis of $\R_{D}[W]$.
\end{lem}

\begin{proof}[Proof of Lemma \ref{lem:basis}]
This is a direct consequence of $W_{ij}^3=W_{ij}$. 
\end{proof}

\begin{lem}\label{lem:quasiorth}
    The family $\psi_{\alpha,\gamma}$, for $\alpha\in\ac{0,1,2}_{\leq D}^{n\times p}$ and $\gamma$ injective, is an orthonormal family of $L_2\cro{M,k^*,X}$.
\end{lem}

\begin{proof}[Proof of Lemma \ref{lem:quasiorth}]
    First, for any $\alpha,\gamma$ with $\gamma$ injective, we check, using the independence of the $M_{ij}$'s and of the $k^*_i$'s,
    \begin{align*}
        \E\cro{\psi_{\alpha,\gamma}(M,k^*,X)^2}=&\pa{2K}^{\#\alpha}\pa{\frac{1}{\rho(1-\rho)}}^{|\alpha\wedge 1|}\P\cro{k^*_i=2\gamma_i,\,\,\forall i\in supp(\alpha)}\E\cro{(M-\rho)^{2(\alpha\wedge 1)}}\\
        =&\pa{2K}^{\#\alpha}\pa{\frac{1}{\rho(1-\rho)}}^{|\alpha\wedge 1|}\pa{\frac{1}{2K}}^{\#\alpha}\pa{\rho(1-\rho)}^{|\alpha\wedge 1|}=1\enspace.
    \end{align*}
    Now, we consider $(\alpha,\gamma), (\alpha',\gamma')$ with both $\gamma,\gamma'$ injective. We shall suppose that the correlation $\E\cro{\psi_{\alpha,\gamma}(M,k^*,X)\psi_{\alpha',\gamma'}(W,k^*,X)}\neq 0$ and we seek to prove $(\alpha,\gamma)=(\alpha',\gamma')$. Since the random variables $M_{ij}-\rho$ are independent and centered, we deduce that $\alpha\wedge 1=\alpha'\wedge 1$, and in particular $supp(\alpha)=supp(\alpha')$. Then, $\gamma=\gamma'$ otherwise $\prod_{i\in supp(\alpha)}\1\ac{k^*_i=2\gamma_i}\1\ac{k^*_i=2\gamma'_i}=0$ a.s. It remains to prove that $\alpha_{ij}=1$ implies $\alpha'_{ij}=1$. Suppose on the contrary that $\alpha'_{ij}=2$ and $\alpha_{ij}=1$ and let us seek for a contradiction. Then, since $\gamma=\gamma'$ is injective and since $\mu_{ij}$ is independent from $\mu_{ij}^2, \pa{\mu_{i'j'}}_{i'j'\neq ij}$, we get $\E\cro{\psi_{\alpha,\gamma}(W,k^*,X)\psi_{\alpha',\gamma'}(W,k^*,X)}= 0$, which leads to a contradiction. We thus have $\alpha=\alpha'$. This concludes the proof of the lemma.   
\end{proof}

In the following, we define $$T_{\beta\gamma,\alpha}=\E\cro{\phi_\alpha(W)\psi_{\beta,\gamma}(M,k^*, X)}\enspace.$$
The next lemma states that the matrix $T$ has an almost triangular structure.

\begin{lem}\label{lem:Mbetaalpha}
     (i)$T_{\beta\gamma,\alpha}=0$ for $\gamma$ injective unless $\beta\wedge 1\leq \alpha\wedge 1$. (ii) Moreover, if $T_{\beta\gamma,\alpha}\neq 0$ with $\alpha\wedge 1=\beta\wedge 1$ and $\gamma$ injective, then $\alpha=\beta$.
\end{lem}

\begin{proof}[Proof of Lemma \ref{lem:Mbetaalpha}]
(i) Suppose there exists $ij$ such that $\beta_{ij}\geq 1$ and $\alpha_{ij}=0$. Then we directly have $T_{\beta\gamma,\alpha}=0$ from the independence of the $M_{ij}^2-\rho$'s.

(ii) When $\alpha\wedge 1=\beta\wedge 1$, we have $$T_{\beta\gamma,\alpha}=\pa{\frac{1}{\sqrt{2K}}}^{\#\alpha}\sqrt{\rho(1-\rho)}^{|\alpha\wedge 1|}\prod_{ij}\E\cro{\mu_{2\gamma_i j}^{\alpha_{ij}+\beta_{ij}}}\enspace.$$ Since $\gamma$ is injective and independence of $\pa{\mu_{2k,j}}_{k\in[K],j\in[p]}$ , $T_{\beta\gamma,\alpha}$ is null unless $\alpha_{ij}+\beta_{ij}$ is even for all $(ij)$. Combined with $\alpha\wedge 1=\beta\wedge 1$, this leads to $\alpha=\beta$. 
\end{proof}

Recall that we want to upper-bound the maximum degree-$D$ correlation \eqref{eq:corr_D} $$corr^2_{\leq D}:=\sup_{f\in \R_D[W]:\,\E\cro{f^2(W)}\neq 0}\frac{\E\cro{yf(W)}^2}{\E\cro{f^2(W)}}\enspace.$$

For a polynomial $f\in\R_{D}[W]$, we decompose $f=\sum_{\alpha\in\ac{0,1,2}^{n\times p}_{\leq D}}\hat{f}_\alpha \phi_\alpha (W)$. We write $\hat{f}$ the vectorization of $f$ and we deduce $$\E\cro{yf(W)}=\<c,\hat{f}\>\enspace,$$
where $c\in \R^{\ac{0,1,2}^{n\times p}_{\leq D}}$ is defined by $c_\alpha=\E\cro{y\phi_\alpha(W)}$. 

Working in the Hilbert Space $L_{2}\cro{M,k^*,X}$, and since the family $\pa{\psi_{\alpha,\gamma}}_{\gamma\,\text{injective}}$ is orthonormal, we have $$\E\cro{f^2(W)}\geq \underset{\gamma\,\text{injective}}{\sum_{\beta\gamma}}\E\cro{f(W)\psi_{\beta\gamma}(M,k^*,X)}^2\enspace,$$

which, in turn, implies 

$$\E\cro{f^2(W)}\geq \|T\hat{f}\|^2\enspace.$$

To summarize, we have $$corr_{\leq D}\leq sup_{\hat{f}\in\R^{\ac{0,1,2}^{n\times p}_{\leq D}}}\frac{\<c,\hat{f}\>}{\|T\hat{f}\|}\enspace.$$

Unfortunately, as mentionned in \cite{SohnWein25} the matrix $T$ is not invertible (it is a rectangular matrix). Instead, we will focus on exhibiting a vector $w_{\beta\gamma}$ such that, for all $\alpha\in\ac{0,1,2}^{n\times p}_{\leq D}$, it holds

\begin{equation}\label{eq:pseudoinverse}
    \underset{\gamma\,\,\text{injective}}{\sum_{\beta\gamma}}w_{\beta\gamma}T_{\beta\gamma,\alpha}=c_{\alpha}\enspace. 
\end{equation}

If \eqref{eq:pseudoinverse} is satisfied, we end up with 

\begin{equation}\label{eq:wtocorr}
    corr_{\leq D}\leq \sup_{\hat{f}}\frac{c^T \hat{f}}{\|T\hat{f}\|}=\frac{w^T T\hat{f}}{\|T\hat{f}\|}\leq \|w\|\enspace.
\end{equation}

Therefore, to prove the theorem, we need to find a vector $w$ satifying \eqref{eq:pseudoinverse} with sufficiently small norm. 

In the next section, we show that we can reduce ourself to a subspace of $\ac{0,1,2}^{n\times p}_{\leq D}$ containing only $\alpha$'s which are \textit{informative}. Then, in Section \ref{sec:constructionw}, we contruct recursively the vector $w$ and we are able to upper-bound its norm $\|w\|$. 

\subsubsection{Removing the uninformative terms}

\begin{definition}\label{def:informative}
    We define $\hat{\mathcal{I}}\subseteq \ac{0,1,2}^{n\times p}$ the set of "informative" $\alpha$'s  as the ones satisfying the following conditions, with $\emptyset\in \hat{\mathcal{I}}$ by convention:
    \begin{itemize}
        \item $1,2\in U(\alpha)$,
        \item for all $i\in U(\alpha)\setminus \ac{1,2}$,we have $|\pa{\alpha\wedge 1}_{i:}|\geq 2$,
        \item For all $j\in V(\alpha)$, we have $|\pa{\alpha\wedge 1}_{:j}|\geq 2$,
        \item $\mathcal{G}^-_\alpha\cup\ac{(u_1,u_2)}$ is connected.
    \end{itemize}
    In particular, for any $\alpha\in\hat{\mathcal{I}}$, we have $|\alpha\wedge 1|\geq \max\pa{2\#\alpha-2,2r_{\alpha}}$. We also call $\hat{\mathcal{J}}:=\ac{(\beta,\gamma): \beta\in \hat{\mathcal{I}},\ \gamma\in[K]^{supp(\beta)}\ \text{injective}}$ with the convention that if $\beta=\emptyset$ then $\gamma=\emptyset$.
\end{definition}

\begin{lem}\label{lem:uninformativeterms}
For each $\alpha\notin \hat{\mathcal{I}}$ there exists $\hat{\alpha}\in\hat{\mathcal{I}}$ and $\eta\in\R$ such that $c_\alpha=\eta c_{\hat{\alpha}}$ and $T_{\beta\gamma,\alpha}=\eta T_{\beta\gamma,\hat{\alpha}}$ for all $(\beta,\gamma)\in\hat{\mathcal{J}}$.
\end{lem}

\begin{proof}[Proof of Lemma \ref{lem:uninformativeterms}]
We consider $\alpha\notin \hat{\mathcal{I}}$. We distinguish different cases.\begin{itemize}
    \item We suppose that $u_1\notin U(\alpha)$ or $u_2\notin U(\alpha)$. By symmetry, we suppose that $u_2\notin U(\alpha)$. We set $\hat{\alpha}=\emptyset$. For any $\gamma\beta\in\hat{\mathcal{J}}$ with $\beta\neq \emptyset$, it holds $2\in U(\beta)$. By Lemma \ref{lem:Mbetaalpha}, we have $T_{\beta \gamma,\alpha}=0$ and $T_{\beta\gamma,\hat{\alpha}}=0$. Moreover, since $2\notin U(\alpha)\cup U(\hat{\alpha})$, and since $y=x-\frac{1}{K}$ is centered, we have $c_\alpha=0=c_{\hat{\alpha}}$. Thus, we can choose $\eta=T_{\emptyset,\alpha}/T_{\emptyset\emptyset}=T_{\emptyset,\alpha}.$
    \item We suppose that there exists $i_0\in U(\alpha)\setminus\ac{1,2}$ with $|\pa{\alpha\wedge 1}_{i_0:}|=1$. We write $j_0$ the unique element such that $\pa{\alpha\wedge 1}_{i_0 j_0}=1$. Conditionally on $\pa{k^*_{i}}_{i\neq i_0}$, $\pa{M_{ij}}_{i\neq i_{0}}$ and $\pa{X_{ij}}_{i\neq i_{0}}$, $X_{i_0 j_0}$ is uniformly drawn on $\ac{-1,1}$ and thus centered, and $\pa{M_{i_0j_0}-\rho}$ is also centered. Thus, $c_\alpha=0$. Moreover, for all $\beta\gamma\in \mathcal{J}$ with $\beta\wedge 1\leq \alpha\wedge 1$, we have $\pa{\beta\wedge 1}_{i_0}=0$ and so $T_{\beta\gamma \alpha}=0$. And, if $\beta\wedge 1\nleq \alpha\wedge 1$, Lemma \ref{lem:Mbetaalpha} implies $T_{\beta\gamma,\alpha}=0$. We can choose $\hat{\alpha}=\emptyset$ and $\eta=0$.

    \item We suppose that there exists $j_0\in V(\alpha)$ with $|\pa{\alpha\wedge 1}_{:j_0}|=1$. We write $i_0$ the unique element such that $\pa{\alpha\wedge 1}_{i_0 j_0}=1$. Again, conditionally on $\pa{M_{ij}}_{i,j\neq i_{0},j_{0}}$ and $\pa{X_{ij}}_{i,j\neq i_{0}, j_{0}}$, $X_{i_0 j_0}$ is uniformly drawn on $\ac{-1,1}$ and thus centered, and $M_{i_0j_0}-\rho$ is also centered. We deduce $c_\alpha=0$ and, for all $\beta\gamma\in\hat{\mathcal{J}}$, $T_{\beta\gamma, \alpha}=0$. We choose $\alpha=0$ and $\eta=0$. 
    
    \item We suppose that $\mathcal{G}^-_\alpha\cup\ac{(u_1,u_2)}$ is not connected and we consider $\hat{\alpha}$ the connected component of $\ac{u_1,u_2}$. We write $\eta:=\E\cro{\phi_{\alpha-\hat{\alpha}}(W)}$. It is clear that the random variables $\pa{W_{ij}}_{ij\in \alpha-\hat{\alpha}}$ are independent from $y,\pa{k^*_i}_{i\in supp(\hat{\alpha})},\pa{M_{ij}, X_{ij}}_{ij\in \hat{\alpha}}$. Thus, $c_\alpha=\E\cro{y\phi_{\hat{\alpha}}(W)}\E\cro{\phi_{\alpha-\hat{\alpha}}(W)}=\eta c_{\hat{\alpha}}$. Moreover, for any $\beta\in\hat{\mathcal{J}}$, if $\beta\wedge 1\nleq \alpha\wedge 1$, then Lemma \ref{lem:Mbetaalpha} implies $T_{\beta\gamma,\alpha}=T_{\beta\gamma,\hat{\alpha}}=0$. If $\beta\wedge 1\leq \alpha\wedge 1$, since $\mathcal{G}^-_\beta \cup\ac{(u_1,u_2)}$ must be connected, we deduce that $\beta\wedge 1\leq \hat{\alpha}\wedge 1$. Then, $T_{\beta\gamma,\alpha}=\E\cro{\phi_{\alpha-\hat{\alpha}(W)}}\E\cro{\phi_{\hat{\alpha}}(W)\psi_{\beta\gamma}(k^*,M,X)}=\eta T_{\beta\gamma,\hat{\alpha}}$. 
\end{itemize}
\end{proof}

\subsubsection{Construction of $w$}\label{sec:constructionw}

Referring to lemma 1.4 of \cite{SohnWein25}, our goal is now to construct $w=\pa{w_{\beta\gamma}}_{\beta\gamma\in\hat{J}}$ such that, for all $\alpha \in \hat{\mathcal{I}}$, $$\sum_{\beta\gamma\in\hat{\mathcal{J}}}w_{\beta\gamma}T_{\beta\gamma,\alpha}=c_{\alpha}\enspace. $$

We construct $w$ recursively, using the fact that $T_{\beta\gamma,\alpha}=0$ unless $\beta\wedge 1\leq \alpha\wedge 1$;\begin{enumerate}
    \item Set $w_{\emptyset}=c_{\emptyset}=0$;
    \item Having determined $w_{\beta\gamma}$ for all $\beta,\gamma\in\hat{\mathcal{J}}$ such that $|\beta\wedge 1|<|\alpha\wedge 1|$, we set \begin{equation}\label{eq:kappaalpha}
        \kappa_{\alpha}:=c_{\alpha}-\sum_{\beta\gamma\in\hat{\mathcal{J}};\beta\wedge 1< \alpha\wedge 1}w_{\beta\gamma}T_{\beta\gamma,\alpha}\enspace,
    \end{equation}
    and \begin{equation}\label{eq:walpha}
        w_{\alpha\gamma}:=\frac{T_{\alpha\gamma,\alpha}}{\sum_{\gamma'\ \text{injective}}T^2_{\alpha\gamma',\alpha}}\kappa_{\alpha}\enspace.
    \end{equation}
\end{enumerate}

\begin{lem}\label{lem:choicew}
    The choice of $\kappa_{\alpha}$ and $w_{\alpha\gamma}$ of Equations \ref{eq:kappaalpha} and \ref{eq:walpha} implies, for all $\alpha\in\hat{\mathcal{I}}$, $$\sum_{\beta\gamma\in \hat{\mathcal{J}}}w_{\beta\gamma}T_{\beta\gamma,\alpha}=c_{\alpha}\enspace.$$
\end{lem}
\begin{proof}[Proof of Lemma \ref{lem:choicew}]
    From Equation \eqref{eq:kappaalpha}, it is sufficient to check $\kappa_{\alpha}=\sum_{\beta,\gamma\in\hat{\mathcal{J}};\,\beta\wedge 1=\alpha\wedge1}w_{\beta\gamma}T_{\beta\gamma,\alpha}$. Lemma \ref{lem:Mbetaalpha} states that, when $\beta\wedge 1=\alpha\wedge 1$, $T_{\beta\gamma,\alpha}=0$ unless $\alpha=\beta$. Thus, it is sufficient to have $\kappa_{\alpha}=\sum_{\gamma\,\text{injective}}w_{\alpha\gamma}T_{\alpha\gamma}$, which is satisfied with the choice \eqref{eq:walpha}.
\end{proof}

Thus, from \eqref{eq:wtocorr}, we have 

\begin{equation}\label{eq:corrSohnWein}
    Corr_{\leq D}^2\leq \|w\|^2=\sum_{\alpha\in \hat{\mathcal{I}}:\, 1\leq |\alpha|\leq D}\frac{\kappa_{\alpha}^2}{\sum_{\gamma\, \text{injective}}T_{\alpha\gamma,\alpha}^2}\enspace.
\end{equation}

To complete the proof, we need to upper-bound $\kappa_{\alpha}^2$ and to lower-bound $\sum_{\gamma}T^2_{\alpha\gamma,\gamma}$. The proof of the two next lemmas are postponed to the end of the section. 

\begin{lem}\label{lem:upperboundkappa}
    Suppose that $K\geq 64D^6$. For $\alpha\in \hat{\mathcal{I}}$ with $|\alpha|\leq D$, we have $$|\kappa_\alpha|\leq\#\alpha^{\#\alpha}\rho^{|\alpha\wedge 1|}\pa{\frac{1}{K}}^{\#\alpha+r_{\alpha}-\frac{|\alpha\wedge 1|}{2}-1}\pa{1+2|\alpha\wedge 1|}^{|\alpha|}\enspace.$$
\end{lem}

\begin{lem}\label{lem:lowerboundTalpha}
    Suppose $K\geq 2D$. For all $\alpha\in\hat{\mathcal{I}}$, we have $$\sum_{\gamma\,\text{injective}}T_{\alpha\gamma,\alpha}^2\geq \pa{\frac{\rho(1-\rho)}{4}}^{|\alpha\wedge 1|}\enspace.$$
\end{lem}

Supposing $K\geq 64D^6$, Lemmas \ref{lem:upperboundkappa} and Lemma \ref{lem:lowerboundTalpha} lead to $$corr_{\leq D}^2\leq \underset{\alpha\neq 0}{\sum_{\alpha\in\hat{\mathcal{I}}:\,|\alpha|\leq D}}\pa{\frac{4D^2(1+2D)^4\rho}{(1-\rho)}}^{|\alpha\wedge 1|}\pa{\frac{1}{K^2}}^{\#\alpha+r_\alpha-\frac{|\alpha\wedge 1|}{2}-1}\enspace.$$

It remains to count the elements $\alpha\in\hat{\mathcal{I}}$. For $d\leq D$, $r\in[d]$ and $m\in[2,d]$ such that $d\geq \max\pa{2r,2m-2}$, there are at most $n^{m-2}p^r (2d)^{2d}$ elements $\alpha\in\hat{\mathcal{I}}$ with $\#\alpha=m$, $r_\alpha=r$ and $|\alpha\wedge 1|=d$. We deduce 

\begin{align*}
corr_{\leq D}^2\leq& \frac{1}{K^2}\sum_{d\in[D]}\underset{d\geq\max\pa{2m-2,2r}}{\sum_{r,m}} \pa{\frac{16KD^4\pa{1+2D}^4\rho}{(1-\rho)}}^{d}\pa{\frac{n}{K^2}}^{m-2}\pa{\frac{p}{K^2}}^{r}\enspace.
\end{align*}

Let us fix $d\in[D]$ and $r,m$ with $d\geq \max\pa{2m-2, 2r}$ and upper-bound the term $$\pa{\frac{16KD^4\pa{1+2D}^4\rho}{(1-\rho)}}^{d}\pa{\frac{n}{K^2}}^{m-2}\pa{\frac{p}{K^2}}^{r}\enspace.$$ First, let us suppose that $m-2\geq r$ and we have 

\begin{align*}
    \pa{\frac{16KD^4\pa{1+2D}^4\rho}{(1-\rho)}}^{d}\pa{\frac{n}{K^2}}^{m-2}\pa{\frac{p}{K^2}}^{r}\leq& \pa{\frac{16KD^4\pa{1+2D}^4\rho}{(1-\rho)}}^{d-2m+4}\times\\
    &\times \pa{\frac{256D^8(1+2D)^8\rho^2 n}{(1-\rho)^2}}^{m-2-r}\pa{\frac{256D^8(1+2D)^8\rho^2 np}{K^2(1-\rho)^2}}^r\\
    \leq& \zeta^{d/2}\enspace.
\end{align*}

Let us now suppose that $m-2<r$ and we get

\begin{align*}
\pa{\frac{16KD^4\pa{1+2D}^4\rho}{(1-\rho)}}^{d}\pa{\frac{n}{K^2}}^{m-2}\pa{\frac{p}{K^2}}^{r}\leq&  \pa{\frac{16KD^4\pa{1+2D}^4\rho}{(1-\rho)}}^{d-r}\times\\
&\times \pa{\frac{256D^8(1+2D)^8\rho^2 p}{(1-\rho)^2}}^{r-(m-2)}\pa{\frac{256D^8(1+2D)^8\rho^2 np}{K^2(1-\rho)^2}}^{m-2}\\
\leq& \zeta^{d/2}\enspace.
\end{align*}

We can conclude \begin{align*}
    corr^2_{\leq D}\leq& \frac{1}{K^2}\sum_{d\in [D]}d^2\sqrt{\zeta}^d\\
    \leq& \frac{1}{K^2}\frac{\sqrt{\zeta}\pa{1+\sqrt{\zeta}}}{(1-\sqrt{\zeta})^3}\enspace,
\end{align*}

which concludes the proof of the theorem.

\begin{proof}[Proof of Lemma \ref{lem:lowerboundTalpha}]
    For any given injective $\gamma$, we have $T_{\alpha\gamma,\alpha}^2=\pa{2K}^{-\#\alpha}\pa{\rho(1-\rho)}^{|\alpha\wedge 1|}$. Thus, we have $\sum_{\gamma\,\text{injective}}T_{\alpha\gamma,\alpha}^2\geq K(K-1)\ldots \pa{K-\#\alpha+1}\pa{2K}^{-\#\alpha}\pa{\rho(1-\rho)}^{|\alpha\wedge 1|}\geq \pa{\frac{\rho(1-\rho)}{4}}^{|\alpha\wedge 1|}$, where the last inequality is valid whenever $K\geq 2D$.
\end{proof}

\begin{proof}[Proof of Lemma \ref{lem:upperboundkappa}]
    We start from combining Equations \eqref{eq:kappaalpha} and \eqref{eq:walpha} and and we get $$\kappa_{\alpha}=c_{\alpha}-\sum_{\beta\gamma\in\hat{\mathcal{J}}:\, \beta\wedge 1<\alpha\wedge 1}\kappa_{\beta}\frac{T_{\beta\gamma,\alpha}T_{\beta\gamma,\beta}}{\sum_{\gamma'\, \text{injective}}T_{\beta\gamma,\beta}^2}\enspace,$$
    and thus $$|\kappa_{\alpha}|\leq |c_{\alpha}|+\sum_{\beta\gamma\in\hat{\mathcal{J}}:\, \beta\wedge 1<\alpha\wedge 1}|\kappa_{\beta}|\frac{|T_{\beta\gamma,\alpha}|T_{\beta\gamma,\beta}}{\sum_{\gamma'\, \text{injective}}T_{\beta\gamma,\beta}^2}\enspace.$$

    In the following, we shall define, for $\beta\in\hat{\mathcal{I}}$ with $\beta\wedge 1<\alpha\wedge 1$, $(\beta-\alpha)_+$ by $\cro{(\beta-\alpha)_+}_{ij}=\1\ac{\beta_{ij}>\alpha_{ij}}=\pa{\beta_{ij}-\alpha_{ij}}_+$. 

\begin{lem}\label{lem:upperboundcalpha}
    We have $$|c_{\alpha}|\leq \#\alpha^{\#\alpha}\rho^{|\alpha\wedge 1|}\pa{\frac{1}{K}}^{\#\alpha+r_{\alpha}-\frac{|\alpha\wedge 1|}{2}-1}\enspace.$$

    and, for $\beta\wedge 1<\alpha\wedge 1$,  

    $$|T_{\beta\gamma,\alpha}|\leq T_{\beta\gamma,\beta}\pa{\frac{1}{K}}^{\#\alpha-\#\beta+r_{\alpha}-|col(\beta)|-\frac{|\alpha\wedge 1|-|\beta\wedge 1|}{2}}\rho^{|\alpha\wedge 1|-|\beta\wedge 1|}\pa{\frac{1}{\sqrt{K}}}^{|\pa{\beta-\alpha}_+|}\#\alpha^{\#\alpha-\#\beta}\enspace.$$
\end{lem}

We deduce that 

\begin{align}\nonumber
    |\kappa_{\alpha}|\leq& \rho^{|\alpha\wedge 1|}\#\alpha^{\#\alpha}\pa{\frac{1}{K}}^{\#\alpha+r_{\alpha}-\frac{|\alpha\wedge 1|}{2}-1}+\\
    &+\sum_{\beta\in \hat{\mathcal{I}}:\,\beta\wedge 1<\alpha\wedge 1}|\kappa_\beta|\#\alpha^{\#\alpha-\#\beta}\pa{\frac{1}{\sqrt{K}}}^{|\pa{\beta-\alpha}_+|}\rho^{|\alpha\wedge 1|-|\beta\wedge 1|}\pa{\frac{1}{K}}^{\#\alpha+r_{\alpha}-\frac{|\alpha\wedge 1|}{2}-\#\beta-r_{\beta}+\frac{|\beta\wedge 1|}{2}}\enspace.\label{eq:recursionkappa}
\end{align}

Let us now proceed with a recursion. We suppose that, for all $\beta\in\hat{\mathcal{I}}$ such that $\beta\wedge 1<\alpha\wedge 1$, we have $|\kappa_{\beta}|\leq \#\beta^{\#\beta}\pa{1+2|\beta\wedge 1|}^{|\beta|}\rho^{|\beta\wedge 1|}\pa{\frac{1}{K}}^{\#\beta+r_{\beta}-\frac{|\beta\wedge 1|}{2}-1}$. Plugging the recursion hypothesis in \eqref{eq:recursionkappa} leads to 
\begin{align*}
    |\kappa_{\alpha}|\leq& \rho^{|\alpha\wedge 1|}\#\alpha^{\#\alpha}\pa{\frac{1}{K}}^{\#\alpha+r_{\alpha}-\frac{|\alpha\wedge 1|}{2}-1}+\\
    &+\#\alpha^{\#\alpha}\sum_{\beta:\beta\wedge 1<\alpha\wedge 1}\pa{1+2|\beta\wedge 1|}^{|\beta|}\rho^{|\alpha\wedge 1|}\pa{\frac{2|\alpha|}{\sqrt{K}}}^{|\pa{\beta-\alpha}_+|}\pa{\frac{1}{K}}^{\#\alpha+r_{\alpha}-\frac{|\alpha\wedge 1|}{2}-1}\\
    \leq&\#\alpha^{\#\alpha}\rho^{ |\alpha\wedge 1|}\pa{\frac{1}{K}}^{\#\alpha+r_{\alpha}-\frac{|\alpha\wedge 1|}{2}-1}\cro{1+\sum_{\beta:\,\beta\wedge 1< \alpha\wedge 1}\pa{1+2|\beta\wedge 1|}^{|\beta|}\pa{\frac{2|\alpha|}{\sqrt{K}}}^{|\pa{\beta-\alpha}_+|}}\\
    \leq&\#\alpha^{\#\alpha}\rho^{ |\alpha\wedge 1|}\pa{\frac{1}{K}}^{\#\alpha+r_\alpha-\frac{|\alpha\wedge 1|}{2}-1}\cro{1+\sum_{\iota< \alpha\wedge 1}\sum_{\beta:\beta\wedge 1=\iota\wedge 1}\pa{2|\alpha\wedge 1|-1}^{|\beta|}\pa{\frac{2|\alpha|}{\sqrt{K}}}^{|\pa{\beta-\alpha}_+|}}\\
    \leq&\#\alpha^{\#\alpha}\rho^{ |\alpha\wedge 1|}\pa{\frac{1}{K}}^{\#\alpha+r_\alpha-\frac{|\alpha\wedge 1|}{2}-1}\cro{\sum_{\iota\leq  \alpha\wedge 1}\prod_{ij\in\iota}\pa{2|\alpha\wedge 1|-1}\pa{1+\pa{2|\alpha\wedge 1|-1}\pa{\1_{\alpha_{ij}=2}+\frac{2\1_{|\alpha_{ij}|=1}|\alpha|}{\sqrt{K}}}}}\enspace.
\end{align*}

Suppose that $K\geq 64D^6$. Then, $\pa{2|\alpha\wedge 1|-1}\pa{1+\frac{2|\alpha|\pa{2|\alpha\wedge 1|-1}}{\sqrt{K}}}\leq 2|\alpha\wedge 1|$. Moreover, if $\alpha_{ij}=2$, it is clear that $\pa{2|\alpha\wedge 1|-1}\pa{1+2|\alpha\wedge 1|-1}\leq \pa{2|\alpha\wedge 1|}^2$.  We get

\begin{align*}
    |\kappa_{\alpha}|\leq&\#\alpha^{\#\alpha}\rho^{ |\alpha\wedge 1|}\pa{\frac{1}{K}}^{\#\alpha+r_{\alpha}-\frac{|\alpha\wedge 1|}{2}-1}\sum_{\iota\leq  \alpha\wedge 1}\prod_{ij\in\iota}\pa{2|\alpha\wedge 1|}^{|\alpha_{ij}|}\\
    \leq&\#\alpha^{\#\alpha}\rho^{|\alpha\wedge 1|}\pa{\frac{1}{K}}^{\#\alpha+r_\alpha-\frac{|\alpha\wedge 1|}{2}-1}\pa{1+2|\alpha\wedge 1|}^{|\alpha|}\enspace,
\end{align*}

which concludes the recursion and the proof of the lemma.

\end{proof}

\begin{proof}[Proof of Lemma \ref{lem:upperboundcalpha}]

We start by upper-bounding $|c_\alpha|=|\E\cro{y\phi_{\alpha}\pa{W}}|$. First, we remark that, since the $W_{ij}^2-\rho$ are independent and centered, if there exists $i,j$ with $\alpha_{ij}=2$ then $c_\alpha=0$. In the following, we suppose that $\alpha=\alpha\wedge 1$. We recall that we write $X\in\R^{n\times p}$ the matrix defined by $X_{ij}=\mu_{k^*_i j}$, and $X^{\alpha}=\prod_{ij}\mu_{k^*_i j}^{\alpha_{ij}}$. Since $M$ is independent from $X$, we have  $$|\E\cro{y\phi_\alpha(W)}|=\E\cro{M^\alpha}|\E\cro{yX^\alpha}|\leq \rho^{|\alpha\wedge 1|}\frac{1}{K}\pa{|\E\cro{X^\alpha}|+|\E\cro{X^{\alpha}|k^*_1=k^*_2}|}\enspace.$$ 

The next lemma can be deduced from Lemma 8 of \cite{Even24}, applied to the partition induced by the labels $\lceil \frac{k^*}{2}\rceil$. 

\begin{lem}\label{lem:boundmomentsbeta}
    For all $\beta\in\ac{0,1,2}^{n\times p}$, we have $|\E\cro{X^{\beta}}|\leq \#\beta^{\#\beta}\pa{\frac{1}{K}}^{\#\beta+r_{\beta}-cc(\beta)-\frac{|\beta|}{2}}.$
\end{lem}

\begin{proof}[Proof of Lemma \ref{lem:boundmomentsbeta}]
    Let us fix $\beta\in \ac{0,1,2}^{n\times p}$ and let us work conditionally on $k^*_i,\,i\in supp(\beta)$. Then, for any $\underline{k}_i\in[2K]^{supp(\beta)}$,  $|\E\cro{X^\beta|\, k^*_i=\underline{k}_i,\, i\in supp(\beta)}|=\1\ac{\lceil \frac{\underline{k}_i}{2}\rceil \quad \text{is}\quad \beta\text{-even}}$ where we say that $\lceil \frac{\underline{k}_i}{2}\rceil$ is $\beta$-even if, for all $j\in[p]$ and $k\in [K]$, $\sum_i \beta_{ij}\1\ac{\lceil \frac{\underline{k}_i}{2}\rceil =k}\equiv 0\,\, [2]$. From Lemma 8 of \cite{Even24}, we know that any $\lceil \underline{k}/2\rceil$ that is $\beta$-even must satisfy $$|\ac{\lceil \underline{k}_i/2\rceil,\, i\in supp(\beta) }|\leq \min\pa{\frac{|\beta|}{2}-r_\beta+cc_{\beta},\,\#\beta}\enspace.$$ The number of labellings $\pa{\underline{k}_i}_{i\in supp(\beta)}$ satisfying this condition is at most $\pa{2\#\beta}^{\#\beta}K^{\frac{|\beta|}{2}-r_\beta+cc_{\beta}}$. For each of these labellings, the probability that $k^*_i=\underline{k}_i,\,\,\forall i\in supp(\beta)$ is $\pa{\frac{1}{2K}}^{\#\beta}$. We deduce that $$|\E\cro{X^{\beta}}|\leq \#\beta^{\#\beta}\pa{\frac{1}{K}}^{\#\beta+r_{\beta}-\frac{|\beta|}{2}-cc(\beta)}\enspace.$$
\end{proof}

Remember $\mathcal{G}_\alpha^-\cup\ac{(1,2)}$ is connected, which implies $cc(\alpha)\leq 2$. We get $$|\E\cro{X^\alpha}|\leq \#\alpha^{\#\alpha}\pa{\frac{1}{K}}^{\#\alpha+r_\alpha-\frac{|\alpha|}{2}-2}\enspace.$$ Then, let us define $\bar{\alpha}_{ij}=\alpha_{ij}$ if $i\geq 3$ and $\bar{\alpha}_{1j}=\alpha_{1j}+\alpha_{2j}$ and $\bar{\alpha}_{2j}=0$. it is clear that $\E\cro{X^{\alpha}|k^*_1=k^*_2}=\E\cro{X^{\bar{\alpha}}}$. And, since $\#\bar{\alpha}=\#\alpha-1$ and $cc(\bar{\alpha})=1$,we deduce $$|\E\cro{X^{\alpha}|k^*_1=k^*_2}|\leq \#\alpha^{\#\alpha}\pa{\frac{1}{K}}^{\#\alpha+r_{\alpha}-\frac{|\alpha|}{2}-2}\enspace.$$

We conclude, keeping in mind $\alpha=\alpha\wedge 1$, $$c_\alpha\leq \#\alpha^{\#\alpha}\rho^{|\alpha\wedge 1|}\pa{\frac{1}{K}}^{\#\alpha+r_\alpha-\frac{|\alpha|}{2}-1}=\#\alpha^{\#\alpha}\rho^{|\alpha\wedge 1|}\pa{\frac{1}{K}}^{\#\alpha+r_\alpha-\frac{|\alpha\wedge 1|}{2}-1}\enspace.$$

Now, let us upper-bound $|T_{\beta\gamma,\alpha}|$ for $\beta,\gamma\in\hat{\mathcal{J}}$ with $\beta\wedge 1<\alpha\wedge 1$. We drop the hypothesis $\alpha=\alpha\wedge 1$ and we consider any $\alpha\in\hat{\mathcal{I}}$. Still, since $M$ is independent from $X$, if there exists $i,j$ with $\alpha_{ij}=2$ and $\beta_{ij}=0$, then $T_{\beta\gamma,\alpha}=0$. We suppose that $\beta_{ij}=0$ implies $\alpha_{ij}\in\ac{0,1}$. We compute \begin{align*}
    T_{\beta\gamma,\alpha}=&\E\cro{\psi_{\beta,\gamma}(W,k^*, X)\phi_{\alpha}(W)}\\
    =&\pa{\frac{1}{\sqrt{2K}}}^{\#\beta}\sqrt{\rho(1-\rho)}^{|\beta\wedge 1|}\rho^{|\alpha\wedge 1|-|\beta\wedge 1|}\E\cro{X^{\alpha-\beta}|k^*_i=2\gamma_i,\,\forall i\in supp(\beta)}\\
    =&T_{\beta\gamma,\beta}\rho^{|\alpha\wedge 1|-|\beta\wedge 1|}\E\cro{X^{\alpha-\beta}|k^*_i=2\gamma_i,\,\forall i\in supp(\beta)}\enspace.
\end{align*} 

We shall control the mixed moment $\E\cro{X^{\alpha-\beta}|k^*_i=2\gamma_i,\,\forall i\in supp(\beta)}$. We define the matrix $$\tau=\1\ac{\alpha\neq \beta}\in\ac{0,1}^{n\times p}\enspace,$$
and we have $\E\cro{X^{\alpha-\beta}|k^*_i=2\gamma_i,\,\forall i\in supp(\beta)}=\E\cro{X^{\tau}|k^*_i=2\gamma_i,\,\forall i\in supp(\beta)}$. Let us condition over $k^*_i,\, i\in supp(\tau)$. Let us consider $\underline{k}\in [2K]^{supp(\tau)}$ such that, for all $i\in supp(\beta)$, we have $\underline{k}_i=2\gamma_i$. Then, $$|\E\cro{X^\tau|\, k^*=\underline{k}_i}|=\1\ac{\lceil \underline{k}/2\rceil \,\,\text{is}\,\, \tau-\text{even}}\enspace.$$

We shall proceed by counting the number of labellings $\underline{k}$ such that $\lceil \underline{k}/2\rceil $ is $\tau$-even. For any such $\underline{k}$, the following holds;

\begin{enumerate}
    \item For all $i,j\in [n]\times [p]$ such that $\beta_{ij}>\alpha_{ij}$ (a fortiori $\beta_{ij}=2$ and $\alpha_{ij}=1$ since $\beta\wedge 1<\alpha\wedge 1$), there exists $i'$ with $\beta_{i'j}=0$, $\alpha_{i' j}=1$ and $\underline{k}_i\in\ac{2\gamma_i,2\gamma_i-1}$;
    \item We define $\delta=\delta(\underline{k})$ by $\delta_{ij}=\alpha_{ij}\1\ac{\underline{k}_i\notin\cup_{i\in supp(\beta)}\ac{2\gamma_i,2\gamma_i-1}}$. It is clear that $\lceil \underline{k}/2\rceil$ is $\delta$-even. 
\end{enumerate}

From Lemma 8 of \cite{Even24}, we get that 

\begin{equation}
    |\ac{\lceil\underline{k}_i/2\rceil,\,\, i\in supp(\delta)}|\leq \min\pa{\frac{|\delta|}{2}-r_\delta+cc(\delta),\#\delta} \enspace. \label{eq:numbergroups}
\end{equation}

We recall that $\mathcal{G}^-_\alpha\cup\ac{\pa{u_1,u_2}}$ is connected. And, $\mathcal{G}^-_\alpha\cup\ac{\pa{u_1,u_2}}$ is the union of $\mathcal{G}^-_{\alpha-\delta}\cup\ac{\pa{u_1,u_2}}$ and $\mathcal{G}^-_{\delta}$. Thus, all connected components of $\mathcal{G}^-_{\delta}$ must be connected to $\mathcal{G}^-_{\alpha-\delta}\cup\ac{\pa{u_1,u_2}}$, i.e must share a common node from $U(\alpha)\cup V(\alpha)$. Hence, $\#\delta+r_{\delta}+\#\pa{\alpha-\delta}+r_{\alpha-\delta}\geq \#\alpha+r_\alpha+cc(\delta)$. Moreover, $supp(\delta)\cap supp(\alpha-\delta)=\emptyset$ implies $\#\delta+\#\pa{\alpha-\delta}=\#\alpha$. Therefore, $r_\delta+r_{\alpha-\delta}\geq r_\alpha+cc(\delta)$.

Let us now upper bound $|\delta|$. Let us first consider $j\in col(\beta)$. For all $i$ such that $\beta_{ij}>\alpha_{ij}$, there exists $i'\notin supp(\beta)$ suh that $\underline{k}_{i'}\in\ac{2\gamma_i,2\gamma_i-1}$ and thus $\delta_{i'j}=0$. We deduce $|\delta_{:j}|\leq |\pa{\alpha\wedge 1}_{:j}|-|\pa{\beta\wedge 1}_{:j}|-|\pa{(\beta-\alpha)_{+}}_{:j}|$. Now, let us consider $j\notin col(\beta)$. Then, $\beta_{j:}=0$ and so $|\delta_{:j}|\leq |\pa{\alpha\wedge 1}_{:j}|-|\pa{\beta\wedge 1}_{:j}|-|\pa{(\beta-\alpha)_{+}}_{:j}|$. Moreover, if in addition we suppose $j\in col(\alpha-\delta)$, we know that $|(\alpha-\beta)_{j:}|\geq 2$ and so $|\delta_{j:}|\leq |\pa{\alpha\wedge 1}_{:j}|-|\pa{\beta\wedge 1}_{:j}|-|\pa{(\beta-\alpha)_{+}}_{:j}|-2$.

Those three claims imply $$|\delta|\leq |\alpha\wedge 1|-|\beta\wedge 1|-|\pa{\beta-\alpha}_+|-2r_{\alpha-\delta}+2r_{\beta}\enspace.$$

Coming back to \eqref{eq:numbergroups}, we have 

$$|\ac{\lceil\underline{k}_i/2\rceil,\,\, i\in supp(\delta)}|\leq \min\pa{\frac{|\alpha\wedge 1|-|\beta\wedge 1|-|\pa{\beta-\alpha}_+|}{2}-r_{\alpha}+r_{\beta},\#\alpha-\#\beta}\enspace.$$

Hence, we have at most

$$\pa{2\#\alpha}^{\#\alpha-\#\beta}K^{\frac{|\alpha\wedge 1|-|\beta\wedge 1|-|\pa{\beta-\alpha}_+|}{2}-r_{\alpha}+r_{\beta}}$$ possibilities for choosing the labels $\underline{k}_i,\,i\in supp(\alpha)\setminus supp(\beta)$. Thus, we arrive at 

$$|\E\cro{X^\tau|\, k^*_i=2\gamma_i,\,\forall i\in supp(\beta)}|\leq \pa{\frac{1}{K}}^{\#\alpha-\#\beta+r_\alpha-r_\beta-\frac{|\alpha\wedge 1|-|\beta\wedge 1|}{2}}\pa{\frac{1}{\sqrt{K}}}^{|\pa{\beta-\alpha}_+|}\#\alpha^{\#\alpha-\#\beta}\enspace,$$

which leads to 

$$|T_{\beta\gamma,\alpha}|\leq T_{\beta\gamma,\beta}\pa{\frac{1}{K}}^{\#\alpha-\#\beta+r_\alpha-r_\beta-\frac{|\alpha\wedge 1|-|\beta\wedge 1|}{2}}\rho^{|\alpha\wedge 1|-|\beta\wedge 1|}\pa{\frac{1}{\sqrt{K}}}^{|\pa{\beta-\alpha}_+|}\#\alpha^{\#\alpha-\#\beta}\enspace.$$

This concludes the proof of the lemma.

\end{proof}

\subsection{Proof of Theorem \ref{thm:LDlower}}\label{prf:LDlower}

We suppose $$\zeta:=\max\pa{\lambda^4 D^{14}, \lambda^4 \rho^2 p D^9, \frac{\rho^2 pn\lambda^4}{K^2}}<1\enspace.$$

Again, as stated by Lemma \ref{lem:mmsetocorr}, the $MMSE_{\leq D}$ can be decomposed as $$MMSE_{\leq D}=\frac{1}{K}-corr^2_{\leq D}\enspace,$$ where $corr_D^2$ is defined by \eqref{eq:corr_D}. It is thus sufficient to upper-bound the square correlation $corr^2_{\leq D}$. To do so, we shall use the following proposition, which is a consequence of \cite{SchrammWein22}.

\begin{prop}\label{prop:SWMissingData}
The degree-D maximum correlation $corr_{\leq D}$ satisfies the following upper-bound $$corr_{\leq D}^2\leq \underset{|\alpha|\leq D}{\sum_{\alpha\in \N^{n\times p}}}\rho^{|\alpha\wedge 1|}\frac{\kappa_{x,\alpha}^2}{\alpha!}\enspace,$$ whee, for $\alpha\in \N^{n\times p}$, $\kappa_{x,\alpha}=\cum\pa{x, \pa{X_{ij}}_{ij\in \alpha}}$ is the joint cumulant of the random variables $x$ and of the multiset of random variables $\pa{X_{ij}}_{ij\in \alpha}$.
\end{prop}

\begin{proof}[Proof of Proposition \ref{prop:SWMissingData}]

    Let us work conditionally on the mask $M$ and let us define $$corr_{\leq D}[M]=\underset{\E\cro{f^2(Y)|\, M}\neq 0}{\sup_{f\in \R_D[Y]}}\frac{\E\cro{xf(Y)|\, M}}{\sqrt{\E\cro{f^2(Y)|\, M}}}\enspace.$$ Conditionally on $M$, $Y=X+E$ is a Gaussian Additive Model on $\R^{supp(M)}$ where we define $supp(M)=\ac{(i,j)\in[n]\times [p]\,\, s.t\,\, M_{ij}=1}$. Hence, applying Theorem 2.2 of \cite{SchrammWein22}, we deduce 

    $$corr^2_{\leq D}[M]\leq \sum_{\alpha\in \N^{supp(M)}}\frac{\kappa_{x,\alpha}^2}{\alpha!}=\sum_{\alpha\in\N^{n\times p}}M^{\alpha\wedge 1}\frac{\kappa_{x,\alpha}^2}{\alpha!}\enspace.$$

    It only remains to prove that $corr^2_{\leq D}\leq \E\cro{corr^2_{\leq D}[M]}$. Let us consider a polynomial $f\in\R_{D}[Y]$ with $\E\cro{f^2(Y)}\neq 0$. Conditionally on $M$, we have $$\E\cro{xf(Y)|\, M}\leq corr_{\leq D}[M]\times \sqrt{\E\cro{f^2(Y)|\, M}}\enspace.
    $$ 
    Using Cauchy-Schwartz inequality, we arrive at $$\E\cro{f(Y)}\leq \sqrt{\E\cro{corr^2_{\leq D}[M]}}\times \sqrt{\E\cro{f^2(Y)}}\enspace.$$

    Then, taking the supremum over all $f\in\R_{D}[Y]$, we deeduce $$corr_{\leq D}^2\leq \E\cro{corr_{\leq D}^2[M]}\enspace,$$ and thus $$corr_{\leq D}^2\leq \underset{|\alpha|\leq D}{\sum_{\alpha\in \N^{n\times p}}}\rho^{|\alpha\wedge 1|}\frac{\kappa_{x,\alpha}^2}{\alpha!}\enspace.$$
    
\end{proof}

The two next lemmas are directly taken from \cite{Even25a}.

\begin{lem}\label{lem:controlcumulants}
    Let $\alpha\in \N^{n\times p}$ be non-zero. We have the upper-bound $$|\kappa_{x,\alpha}|\leq \pa{\frac{1}{K}}^{\#\alpha-1}\lambda^{|\alpha|}|\alpha|^{|\alpha|-2\#\alpha+4}|\alpha|^{|\alpha|-\#\alpha-r_\alpha+1}\enspace.$$
\end{lem}

\begin{lem}\label{lem:nullcumulants}
    Let $\alpha\in \N^{n\times p}$ be non-zero. If $\kappa_{x,\alpha}\neq 0$, then \begin{enumerate}
    \item $u_1, u_2\in U(\alpha)$;
    \item $\mathcal{G}^-_\alpha\cup \ac{(u_1,u_2)}$ is connected;
    \item All the elements of $U(\alpha)\setminus \{u_1,u_2\}$ and $V(\alpha)$ are of degree at least $2$.
    \end{enumerate}
    In particular, we have $\#\alpha\geq 2$, $|\alpha|\geq 2r_\alpha$ and $|\alpha|\geq 2\#\alpha-2$.
\end{lem}

In addition, we prove the following lemma. 

\begin{lem}\label{lem:nullcumulantsMD}
    Let $\alpha\in \N^{n\times p}$ be non-zero. If $\kappa_{x,\alpha}\neq 0$, then $|\alpha\wedge 1|\geq r_\alpha+\#\alpha-2$ and $|\alpha\wedge 1|\geq 2r_\alpha$.
\end{lem}
\begin{proof}[Proof of Lemma \ref{lem:nullcumulantsMD}]
Lemma \ref{lem:nullcumulants} ensures that $\mathcal{G}^-_\alpha\cup \ac{(u_1,u_2)}$ is connected. $\mathcal{G}^-_{\alpha\wedge 1}\cup \ac{(u_1,u_2)}$ has the same connected compenents so it is also connected. We deduce $|\alpha\wedge 1|\geq r_\alpha+\#\alpha-2$. 

For the second inequlaity of the lemma, it is sufficient to prove that, if $\kappa_{x,\alpha}\neq 0$, then $|\pa{\alpha\wedge 1}_{:j_0}|\neq 1$ for all $j\in[p]$. Let us suppose that there exists $j_0\in col(\alpha)$ such that $|\pa{\alpha\wedge 1}_{:j_0}|=1$ and let us prove that $\kappa_{x,\alpha}=0$. Let us denote $i_0$ the element such that $\alpha_{i_0,j_0}\neq 0$. We have that $X_{i_0,j_0}$ is independent of $x,\pa{X_{ij}}_{j\neq j_{0}}$. We shall use the next classical lemma on joint cumulants (see e.g \cite{novak2014three})
\begin{lem}\label{lem:independentcumulant}
Let $W_1,\ldots, W_l$ be random variables on the same space $\mathcal{W}$. Suppose that there exist disjoint sets $L_1$ and $L_2$, non-empty and covering $[l]$, such that $(W_i)_{i\in L_1}$ and $(W_i)_{i\in L_2}$ are independent. Then, we have the nullity of the joint cumulant $\cum\pa{W_1,\ldots, W_l}=0$.
\end{lem}

From Lemma \ref{lem:independentcumulant}, we deduce $\kappa_{x,\alpha}=0$.  
\end{proof}

Then, we use the following lemma, also taken from \cite{Even25a}, which upper-bounds the number of multisets $\alpha$ such that $\kappa_{x,\alpha}\neq 0$.

\begin{lem}\label{lem:countalphaMD}
Let $d>0$ and $s\in [1,d]$. Let $m\geq 2$ and $r\geq 1$ such that $d\geq \max\{2r, 2m-2\}$ and $s\geq \max\{r+m-2, 2r\}$. Then, there exists at most $d^{3(d-r-m+2)}n^{m-2}p^r$ multisets $\alpha\in \N^{n\times p}$ such that $|\alpha|=d$, $|\alpha\wedge 1|=s$, $\#\alpha=m$ and $r_\alpha=r$ and such that $\kappa_{x,\alpha}\neq 0$.
\end{lem}

We define $\mathcal{A}_{D}$ the set of all $d,s,m,r$ with $d\in[1,D]$, $s\in [1,d]$ and satisfying $d\geq \max\{2r, 2m-2\}$ and $s\geq \max\{r+m-2, 2r\}$. Putting together Proposition \ref{prop:SWMissingData}, Lemmas \ref{lem:controlcumulants}, \ref{lem:nullcumulants}, \ref{lem:nullcumulantsMD} and \ref{lem:countalphaMD}, we get that, for all $D\geq 1$,

\begin{align*}
corr_{\leq D}^2-\frac{1}{K^2}\leq & \sum_{d,s,m,r\in\mathcal{A}_{D}} d^{3(d-r-m+2)}n^{m-2}p^r \rho^s \lambda^{2d}\pa{\frac{1}{K^2}}^{m-1}d^{2(d-2(m-2))}d^{2(d-r-m+1)}\\
\leq & \frac{1}{K^2}\sum_{d,s,m,r\in\mathcal{A}_{D}} \pa{\lambda^2 d^7}^{d}\rho^{s}\pa{\frac{n}{K^2 d^{9}}}^{m-2}\pa{\frac{p}{d^{5}}}^{r}\enspace.
\end{align*}

Let us fix $d,s,m,r\in\mathcal{A}_D$ and let us upper-bound the term $\pa{\lambda^2 d^7}^{d}\rho^{s}\pa{\frac{n}{K^2 d^{9}}}^{m-2}\pa{\frac{p}{d^{5}}}^{r}$. Let us first suppose that $r\geq m-2$ and we arrive at 

\begin{align*}
\pa{\lambda^2 d^7}^{d}\rho^{s}\pa{\frac{n}{K^2 d^{9}}}^{m-2}\pa{\frac{p}{d^{5}}}^{r}=& \pa{\lambda^2 d^7}^{d-s}\pa{\rho \lambda^2 d^7}^{s-2r}\pa{d^{9}p\lambda^4 \rho^2}^{r-(m-2)}\pa{\frac{\rho^2 pn\lambda^4}{K^2}}^{m-2}\\
\leq& \sqrt{\zeta}^{d-s}\sqrt{\zeta}^{s-2r}\zeta^{r-(m-2)}\zeta^{m-2}\\
\leq& \zeta^{\frac{d}{2}}\enspace.
\end{align*}

Let us now suppose that $r<m-2$. We compute 

\begin{align*}
\pa{\lambda^2 d^7}^{d}\rho^{s}\pa{\frac{n}{K^2 d^{9}}}^{m-2}\pa{\frac{p}{d^{5}}}^{r}=& \pa{\lambda^2 d^7}^{d-2(m-2)}\rho^{s-r-(m-2)}\pa{\frac{n}{K^2}\lambda^4 \rho d^5}^{m-2-r}\pa{\rho^2\lambda^4\frac{pn}{K^2}}^r\\
\leq& \zeta^{\frac{d}{2}}\enspace, 
\end{align*}

provided $\rho p \geq D^5$. Finally, we arrive at 

\begin{align*}
\pa{\lambda^2 d^7}^{d}\rho^{s}\pa{\frac{n}{K^2 d^{9}}}^{m-2}\pa{\frac{p}{d^{5}}}^{r}\leq& \frac{1}{K^2}\sum_{d,s,m,r\in\mathcal{A}_{D}}\sqrt{\zeta}^d\\
\leq&\frac{1}{K^2}\sum_{d\in[D]}\sqrt{\zeta}^{d}d^3\\
\leq&\frac{1}{K^2}\frac{\sqrt{\zeta}\pa{\zeta+4\sqrt{\zeta}+1}}{\pa{1-\sqrt{\zeta}}^4}\enspace,
\end{align*}

where the last inequality is valid whenever $\zeta<1$.

\subsection{Proof of Theorem \ref{prop:UBLDspectralMDsimple}}\label{prf:UBLDspectralMDsimple}

Adding gaussian noise of variance $\kappa^2$ indpendently to the entries $Y_{ij}\neq 0$ and dividing by $\sqrt{1+\kappa^2}$ leads to a modified signal-to-noise ratio $\tilde{\lambda}^2=\frac{\lambda^2}{1+\kappa^2}$. Therefore, we can suppose without loss of generality that $\frac{\rho^2 \lambda^4 pn}{K^2}=1+\eps$. And, if we additionally suppose $\rho^2pn/K^2\geq (1+\eps)D^{c}$ for some $c>0$ we get $\lambda\leq D^{c/4}$. Then, Proposition \ref{prop:UBLDspectralMDsimple} is a direct consequence of the following proposition.

\begin{prop}\label{prop:UBLDspectralMD}
    Let us consider an asymptotic regime where $n\to\infty$ and $K,p,\lambda,\rho$ and $D$ depend on $n$. There exists a universal constant $c>0$ such that the following holds under the prior \ref{def:prior}. Suppose, for some fixed $\eps$ and $\gamma>0$, the four following conditions hold;
    \begin{enumerate}
        \item $D\geq \frac{\log(\frac{3\gamma n}{K^2})}{\log(1+\eps)}$;
        \item $p\geq \max\{\frac{3c\gamma n}{K}\pa{1+\eps^{-3}}(1+\frac{9}{K})(108D)^6, (1+\eps)K(108D)^3(1+\frac{9}{K})\}$ and $n\geq (1+\eps)K(108D)^3$;
        \item $K\geq 3c\gamma (1+\eps^{-3})(108D)^6$ and $K\to\infty$;
        \item $\lambda= o(1)$ and $\sqrt{\rho}\frac{\lambda(108 D)^{\frac{3}{2}}}{\sqrt{1+\lambda^2}}\leq 1$.
    \end{enumerate}

    Then, if $\frac{\rho^2\lambda^4np}{K^2}\geq (1+2\eps)$, we have $corr_{\leq 2D}^2\geq \frac{\gamma}{K^2}(1+o(1))$. 
\end{prop}

We shall now prove Proposition \ref{prop:UBLDspectralMD}. The proof is adapted from \cite{Even25a}. We recall that we aim at estimating $x=\1\ac{k^*_1=k^*_2}$ with a low degree polynomial. We set $$P(Y)=\underset{j_1,\ldots, j_D\in A^D_{[p]}}{\sum_{i_2,\ldots, i_D\in A^{D-1}_{[n]\setminus \ac{1,2}}}}Y_{1j_1}Y_{i_2j_1}Y_{i_2j_2}Y_{i_3j_2}\ldots Y_{i_D j_D}Y_{2j_D}\enspace,$$

where $A^D_{[p]}$ (resp. $A^{D-1}_{[n]\setminus \ac{1,2}}$) is the set of $D$-tuple (resp. $D-1$-tuple) of distinct elements of $[p]$ (resp. of $[n]\setminus \ac{1,2}$). We define

$$\zeta'=\min\pa{\frac{\rho^2\lambda^4np}{K^2(1+\frac{9}{K})(1+\lambda^2)^2},\frac{n}{K(108D)^3}, \frac{p}{K(108D)^3(1+\frac{9}{K})}}\enspace.$$
By definition of the low-degree correlation, we have $$corr_{\leq 2D}^2\geq\frac{(\E\cro{xP})^2}{\E\cro{P^2}}\enspace.$$
In the next lemma, we compute the numerator and the denominator of the quantity above.
 
\begin{lem}\label{lem:expectationvariance}
We have $$\E\cro{xP}=\frac{(n-2)!}{(n-1-D)!}\frac{p!}{(p-D)!}\lambda^{2D}\rho^{2D}\frac{1}{K^{D}}\enspace,$$

and, whenever $\zeta'>1$ and $\sqrt{\rho}\frac{\lambda (108D)^{\frac{3}{2}}}{\sqrt{1+\lambda^2}}\leq 1$, we have 

\begin{align*}
\E\cro{P^2}\leq&n^{D-1}p^D\rho^{2D}(1+\lambda^2)^{2D}\pa{1+\frac{9}{K}}^D+\\
&+\pa{\frac{np\rho^2\lambda^2}{K}}^{2D}\frac{K}{n^2}(108D)^6\cro{\frac{(\zeta')^2(\zeta'+3)}{(\zeta'-1)^3}+\frac{n(1+\frac{9}{K})}{p}\frac{\zeta'(5\zeta'-1)}{(\zeta'-1)^3}+\sqrt{\frac{n}{p}}\frac{\sqrt{\zeta'}(3\zeta'+1)}{(\zeta'-1)^2}}\enspace.
\end{align*}

\end{lem}

We now have all the ingredients to conclude the proof. Let us check that the conditions of Proposition \ref{prop:UBLDspectralMD} imply the conditions of Lemma \ref{lem:expectationvariance}. The conditions $\frac{\lambda^4 \rho^2np}{K^2}=1+2\eps$ and $K=K(n)\to\infty$ imply $\frac{\lambda^4 \rho^2np}{K^2(1+\frac{9}{K})(1+\lambda^2)^2}\geq1+\eps>1$ for $n$ large enough. Together with Condition 2 of Proposition \ref{prop:UBLDspectralMD}, this implies $\zeta'\geq 1+\eps$ for $n$ sufficiently large.
 
 Then, using Lemma \ref{lem:expectationvariance} and factorizing both the numerator and the denominator by $n^{2D-2}p^{2D}\rho^{4D}\lambda^{4D}\frac{1}{K^{2D}}$, we arrive at, for some numerical constant $c$,
\begin{equation*}
\frac{\pa{\E\cro{xP}}^2}{\E\cro{P^2}}\geq \pa{1-\frac{D}{n}}^{2D-2}\pa{1-\frac{D-1}{p}}^{2D} \frac{1}{cK(1+ \eps^{-3})(108D)^6\cro{1+\frac{n(1+\frac{9}{K})}{p}}+n(1+\eps)^{-D}}\enspace.
\end{equation*}

Let us consider the parameter $\gamma>0$ fixed in the statement of Proposition \ref{prop:UBLDspectralMD} and let remark that, in particular, the conditions of Proposition \ref{prop:UBLDspectralMD} imply;
\begin{enumerate}
\item $D\geq \frac{\log\pa{\frac{3\gamma n}{K^2}}}{\log(1+\eps)}$;
\item $\frac{D^2}{p}=o(1)$ and $\frac{D^2}{n}=o(1)$;
\item $p\geq \frac{3c\gamma n}{K}(1+\frac{9}{K})(1+\eps^{-3})(108 D)^6$;
\item $K\geq 3c\gamma (1+\eps^{-3})
(108D)^6$ and $K\to\infty$.
\end{enumerate}

The second condition ensures that $\pa{1-\frac{D}{n}}^{2D-2}\pa{1-\frac{D-1}{p}}^{2D}=1+o(1)$. The first condition ensures that $n(1+\eps)^{-D}\leq \frac{K^2}{3\gamma}$. The third and fourth conditions ensure that $cK(1+ \eps^{-3})(108D)^6\cro{1+\frac{n}{p}}\leq \frac{2K^2}{3\gamma}$. 
Then, we arrive at $$\frac{\pa{\E\cro{xP}}^2}{\E\cro{P^2}}\geq \frac{\gamma}{K^2}(1+o(1))\enspace,$$
which leads to $corr_{\leq 2D}^2\geq \frac{\gamma}{K^2}(1+o(1))$. This concludes the proof of Proposition \ref{prop:UBLDspectralMD}.

\subsubsection{Computation of the expectation}

By linearity of the expectation, we have

$$\E\cro{xP}=\underset{j_1,\ldots, j_D\in A^D_{[p]}}{\sum_{i_2,\ldots, i_D\in A^{D-1}_{[n]\setminus \ac{1,2}}}}\E\cro{xY_{1j_1}Y_{i_2j_1}Y_{i_2j_2}Y_{i_3j_2}\ldots Y_{i_D j_D}Y_{2j_D}}\enspace,$$

where $A^D_{[p]}$ (resp. $A^{D-1}_{[n]\setminus \ac{1,2}}$) is the set of $D$-tuple (resp. $D-1$-tuple) of distinct elements of $[p]$ (resp. of $[n]\setminus \ac{1,2}$).

Let us fix distinct $i_2,\ldots, i_D\in [n]\setminus \ac{1,2}$ and distinct $j_1,\ldots, j_D\in [p]$ and let us compute

\begin{align*}
\E\cro{x Y_{1j_1}Y_{i_2j_1}Y_{i_2j_2}\ldots Y_{i_D j_D}Y_{2j_D}}=&\E\cro{M_{1j_1}M_{i_2j_1}M_{i_2j_2}\ldots M_{i_D j_D}Y_{2j_D}}\times \\
&\times \E\cro{x (X+E)_{1j_1}(X+E)_{i_2j_1}(X+E)_{i_2j_2}\ldots (X+E)_{i_D j_D}Y_{2j_D}}\\
=&\rho^{2D}\E\cro{x (X+E)_{1j_1}(X+E)_{i_2j_1}(X+E)_{i_2j_2}\ldots (X+E)_{i_D j_D}Y_{2j_D}}\enspace,
\end{align*}

where the last inequality holds since the couples $(1j_1), (i_2j_1),\ldots, (2j_D)$ are all distinct and that the entries of $M$ are independent. We also get that the random variables $E_{1j_1},E_{i_2j_1},E_{i_2j_2},\ldots, E_{i_D j_D},E_{2j_D}$ are independent. Combining this with the decomposition $Y=X+E$, we get 
$$\E\cro{xY_{1j_1}Y_{i_2j_1}Y_{i_2j_2}Y_{i_3j_2}\ldots Y_{i_D j_D}Y_{2j_D}}=\rho^{2D}\E\cro{xX_{1j_1}X_{i_2j_1}X_{i_2j_2}X_{i_3j_2}\ldots X_{i_D j_D}X_{2j_D}}\enspace.$$

Let us now condition over the labels $k^*_1, k^*_{i_2},\ldots, k^*_{i_{D}}, k^*_2$ and get $$\E\cro{xX_{1j_1}X_{i_2j_1}X_{i_2j_2}X_{i_3j_2}\ldots X_{i_D j_D}X_{2j_D}}=\frac{1}{K^{D+1}}\underset{\underline{k}_1,\underline{k}_2}{\sum_{\underline{k}_{i_2},\ldots,\underline{k}_{i_D}}}\E\cro{\mu_{\underline{k}_1j_1}\mu_{\underline{k}_{i_2}j_1}\ldots \mu_{\underline{k}_{i_D} j_D}\mu_{\underline{k}_2j_D}}\enspace,$$
where we recall that $\mu\in\R^{K\times p}$ satisfies $X_{ij}=\mu_{k^*_i j}$. We recall that the $\mu_{kj}$'s are centered and independent. Thus, for having $\E\cro{\mu_{\underline{k}_1j_1}\mu_{\underline{k}_{i_2}j_1}\ldots \mu_{\underline{k}_{i_D} j_D}\mu_{\underline{k}_2j_D}}\neq 0$, we need to have $(\underline{k}_1,j_1)=(\underline{k}_{i_2}j_1)$, $(\underline{k}_{i_D}, j_D)=(\underline{k}_2,j_D)$ and, for all $s\in[2, D-1]$, $(\underline{k}_{i_s}, j_s)=(\underline{k}_{i_{s+1}}, j_s)$. And, in that case, we have $\E\cro{\mu_{\underline{k}_1j_1}\mu_{\underline{k}_{i_2}j_1}\ldots \mu_{\underline{k}_{i_D} j_D}\mu_{\underline{k}_2j_D}}=\lambda^{2D}$. We deduce 

 \begin{align*}
\E\cro{xY_{1j_1}Y_{i_2j_1}Y_{i_2j_2}Y_{i_3j_2}\ldots Y_{i_D j_D}Y_{2j_D}}=& \rho^{2D}\lambda^{2D}\frac{1}{K^{D}}\enspace,
\end{align*}

which implies, counting the number of $(D-1)$-tuples of distinct elements of $[n]\setminus \ac{1,2}$ and the number of $D$ tuples of distinct elements of $[p]$, $$\E\cro{xP}=\frac{(n-2)!}{(n-1-D)!}\frac{p!}{(p-D)!}\rho^{2D}\lambda^{2D}\frac{1}{K^{D}}\enspace.$$

\subsubsection{Computation of $\E\cro{P^2}$}

Expanding the square and using the linearity of the expectation, we write $$\E\cro{P^2}=\underset{j_1,\ldots, j_D\in A^D_{[p]}}{\sum_{i_2,\ldots, i_D\in A^{D-1}_{[n]\setminus \ac{1,2}}}}\ \underset{j'_1,\ldots, j'_D\in A^D_{[p]}}{\sum_{i'_2,\ldots, i'_D\in A^{D-1}_{[n]\setminus \ac{1,2}}}}\E\cro{Y_{1j_1}Y_{i_2j_1}Y_{i_2j_2}\ldots Y_{i_D j_D}Y_{2j_D}Y_{1j'_1}\ldots Y_{i'_D j'_D}Y_{2j'_D}}\enspace.$$

Let us fix $i_2,\ldots, i_D\in A^{D-1}_{[n]\setminus \ac{1,2}}$, $i'_2,\ldots, i'_D\in A^{D-1}_{[n]\setminus \ac{1,2}}$, $j_1,\ldots, j_D\in A^D_{[p]}$  and $j'_1,\ldots, j'_D\in A^D_{[p]}$ and let us compute $$\E\cro{Y_{1j_1}Y_{i_2j_1}Y_{i_2j_2}Y_{i_3j_2}\ldots Y_{i_D j_D}Y_{2j_D}Y_{1j'_1}Y_{i'_2j'_1}\ldots Y_{i'_D j'_D}Y_{2j'_D}}\enspace.$$

Let $\alpha\in \N^{n\times p}$ be the matrix defined by
\begin{align*}
\alpha_{ij}:=&\1\ac{i=1, j=j_1}+\1\ac{i=2, j=j_D}+\1\ac{i=1, j=j'_1}+\1\ac{i=2, j=j'_D}+\\
&+\sum_{s=2}^D\1\ac{i=i_s, j\in\ac{j_s, j_{s-1}}}+\1\ac{i=i'_s, j\in\ac{j'_s, j'_{s-1}}}\enspace.
\end{align*}

Recall that we can associate to $\alpha$ a bipartite multigraph $\mathcal{G}_{\alpha}$ on vertex set $U=u_1,\ldots, u_n$ and $V=v_1,\ldots, v_p$ with $\alpha_{ij}$ edges between vertices $u_i$ and $v_j$. We write also $\mathcal{G}^{-}_\alpha$ the restriction of $\mathcal{G}_{\alpha}$ to non-isolated nodes. Since it is the union of two paths between $u_1$ and $u_2$, the graph $\mathcal{G}^{-}_\alpha$ is connected.

Let $\mathcal{A}$ the set of such $\alpha$'s that can be written as the sum of two paths of size $D$ linking $1$ to $2$, i.e the set of $\alpha$'s that can be written as
\begin{align*}
\alpha_{ij}:=&\1\ac{i=1, j=j_1}+\1\ac{i=2, j=j_D}+\1\ac{i=1, j=j'_1}+\1\ac{i=2, j=j'_D}+\\
&+\sum_{s=2}^{D}\1\ac{i=i_s, j\in\ac{j_s, j_{s-1}}}+\1\ac{i=i'_s, j\in\ac{j'_s, j'_{s-1}}}\enspace, 
\end{align*} for some $i_2,\ldots, i_D\in A^{D-1}_{[n]\setminus \ac{1,2}}$, $i'_2,\ldots, i'_D\in A^{D-1}_{[n]\setminus \ac{1,2}}$, $j_1,\ldots, j_D\in A^D_{[p]}$  and $j'_1,\ldots, j'_D\in A^D_{[p]}$.

Given $\alpha\in\mathcal{A}$, we define $\bar{\alpha}$ its restriction to entries equal to one. In other words $\bar{\alpha}_{ij}= \alpha_{ij}\mathbf{1}\{\alpha_{ij}=1\}$. We write $supp(\alpha)=\ac{1,2}\bigcup\pa{\cup_{s\in[2,D]}\ac{i_s, i'_s}}$ and $\#\alpha=|supp(\alpha)|$. Conditionning over the mask $M$, \begin{align*}
\E\cro{Y_{1j_1}Y_{i_2j_1}\ldots Y_{i_D j_D}Y_{2j_D}Y_{1j'_1}Y_{i'_2j'_1}\ldots Y_{i'_D j'_D}Y_{2j'_D}}=&\E\cro{Y^{\alpha}}\\
=&\rho^{\bar{\alpha}}\E\cro{Y^{\alpha}| \, M^\alpha=1}\enspace.
\end{align*}

In the next lemma, we provide an upper-bound of $\E\cro{Y^\alpha}$ for any $\alpha\in\mathcal{A}$. This upper bound is a direct corrolary of Lemma G.2 of \cite{Even25a}.

\begin{lem}\label{lem:boundmomentYalpha}
For all such $\alpha\in\mathcal{A}$, we have,
$$\E\cro{Y^{\alpha}}\leq 9^{2D+\frac{|\bar{\alpha}|}{2}+2-\#\alpha-r_\alpha}\pa{\frac{1}{K}}^{\#\alpha+r_\alpha-\frac{|\alpha|}{2}-1}\pa{\rho\lambda}^{|\bar{\alpha}|}\pa{\rho\pa{1+\lambda^2}}^{\frac{|\alpha|-|\bar{\alpha}|}{2}}\pa{1+9/K}^{|\alpha|/2-r_\alpha}\enspace.$$
\end{lem}

Let us then count the number of possible couples of paths. We remark that any  $\alpha\in\mathcal{A}$ satisfies $|\alpha|=4D$. Let $r\in [D,2D]$, $m\in[D+1, 2D]$ and $d\in[0, 4D]$. Let us denote $\mathcal{A}_{r,m,d}$ the set of all elements $\alpha\in \mathcal{A}$ satisfying $r_\alpha=r$, $\#\alpha=m$ and $|\bar{\alpha}|=d$. For any $\alpha\in\mathcal{A}$, we write $g(\alpha)$ the number of couples of paths $\pa{\underline{i},\underline{j}}\in A^{D-1}_{[n]\setminus \ac{1,2}}\times \in A^D_{[p]}$, $\pa{\underline{i'},\underline{j'}}\in A^{D-1}_{[n]\setminus \ac{1,2}}\times \in A^D_{[p]}$ such that corresponding multigraph (i.e the sum of these two paths) is $\alpha$. The next lemma is proven in \cite{Even25a}.

\begin{lem}\label{lem:combinatoricskappaUB}
Let $r\in [D,2D]$, $m\in[D+1, 2D]$ and $d\in[0, 4D]$. Then, $$\sum_{\alpha\in \mathcal{A}_{r,m,d}}g(\alpha)\leq n^{m-2}p^r \pa{12D}^{3(2D+\frac{d}{2}-r-m+2)}\enspace.$$
\end{lem}

The next lemma states that $\alpha\in \mathcal{A}$ only holds under certain conditions. Again, this lemma is proven in \cite{Even25a}.

\begin{lem}\label{lem:pruningUB}
For any $\alpha\in\mathcal{A}$, we have $$|\bar{\alpha}|\geq 4\max\pa{r_\alpha-D ,\#\alpha-D-1}\enspace.$$
Whenever $r_\alpha=\#\alpha-1$ and $\bar{\alpha}\neq 0$, we have $|\bar{\alpha}|\geq 4(\#\alpha-1-D)+2$.
\end{lem}

Putting together Lemmas \ref{lem:boundmomentYalpha}--\ref{lem:pruningUB}, we are now able to conclude. Let us denote $\mathcal{A}^+$ the set of elements $\alpha\in \mathcal{A}$ satisfying $r_\alpha\geq m$, $\mathcal{A}^-$ the set of elements $\alpha\in \mathcal{A}$ satisfying $r_\alpha\leq m-2$, and $\mathcal{A}^0$ the set of elements $\alpha\in \mathcal{A}$ satisfying $r_\alpha=m-1$. Then, 

\begin{align}\nonumber
\E\cro{P^2}=&\sum_{\alpha\in\mathcal{A}}\E\cro{Y^{\alpha}}g(\alpha)\\
=&\sum_{\alpha\in\mathcal{A}^+}\E\cro{Y^{\alpha}}g(\alpha)+\sum_{\alpha\in\mathcal{A}^-}\E\cro{Y^{\alpha}}g(\alpha)+\sum_{\alpha\in\mathcal{A}^0}\E\cro{Y^{\alpha}}g(\alpha)\enspace.\label{eq:S1S2S3}
\end{align}  

Let us first handle the term $\sum_{\alpha\in\mathcal{A}^+}\E\cro{Y^{\alpha}}g(\alpha)$. From Lemma \ref{lem:pruningUB}, we know that any $\alpha\in \mathcal{A}^+$ satisfies $|\bar{\alpha}|\geq 4(r_\alpha-D)$, and thus, using Lemma \ref{lem:combinatoricskappaUB} and Lemma \ref{lem:boundmomentYalpha}, we arrive at

\begin{align*}
\sum_{\alpha\in\mathcal{A}^+}\E\cro{Y^{\alpha}}g(\alpha)\leq&\sum_{r=D+1}^{2D}\sum_{m=D+1}^{r}\sum_{d=4(r-D)}^{4D}n^{m-2}p^r\pa{108D}^{3(2D+\frac{d}{2}-r-m+2)}\\
&\times \pa{\frac{1}{K}}^{m+r-2D-1}\pa{\rho\lambda}^d\pa{\rho\pa{1+\lambda^2}}^{2D-\frac{d}{2}}\pa{1+\frac{9}{K}}^{2D-r}\enspace.
\end{align*}

Rearranging the powers $m=m-2D+2D$, $r=r-2D+2D$ and $d=d-4D+4D$, we write 
\begin{align*}
\sum_{\alpha\in\mathcal{A}^+}\E\cro{Y^{\alpha}}g(\alpha)\leq&\pa{\frac{1}{K}}^{2D}\frac{(108D)^6 K}{n^2}n^{2D}p^{2D}\pa{\rho \lambda}^{4D}\sum_{r=D+1}^{2D}\sum_{m=D+1}^{r}\sum_{d=4(r-D)}^{4D}\pa{\frac{n}{K(108 D)^3}}^{m-2D}\\
&\times \pa{\frac{p}{K(1+\frac{9}{K})(108D)^3}}^{r-2D}\pa{\frac{\sqrt{\rho}\lambda (108 D)^{3/2}}{\sqrt{1+\lambda^2}}}^{d-4D}\enspace.
\end{align*}

Then, we rearrange the power $m-2D=m-r+r-2D$ and $d-4D=4(r-2D)+d-4(r-D)$, and we get

\begin{align*}
\sum_{\alpha\in\mathcal{A}^+}\E\cro{Y^{\alpha}}g(\alpha)\leq&\pa{\frac{1}{K}}^{2D}\frac{(108D)^6 K}{n^2}n^{2D}p^{2D}\pa{\rho\lambda}^{4D}\sum_{r=D+1}^{2D}\sum_{m=D+1}^{r}\sum_{d=4(r-D)}^{4D}\pa{\frac{n}{K(108 D)^3}}^{m-r}\\
&\times\pa{\frac{pn\rho^2\lambda^4}{K^2(1+\lambda^2)^2(1+\frac{9}{K})}}^{r-2D}\pa{\frac{\sqrt{\rho}\lambda (108 D)^{3/2}}{\sqrt{1+\lambda^2}}}^{d-4(r-D)}\enspace.
\end{align*}

Using the fact that $\sqrt{\rho}\frac{\lambda (108D)^{\frac{3}{2}}}{\sqrt{1+\lambda^2}}\leq 1$, together with $\frac{n}{K(108 D)^3}\geq \zeta'>1$ and $\frac{pn\rho^2\lambda^4}{K^2(1+\lambda^2)^2(1+\frac{9}{K})}\geq \zeta'$, together with the fact that, for all the terms of the sum, we have $m-r\leq 0$, $r-2D\leq 0$ and $d-4(r-D)\geq 0$, we conclude 

\begin{align}\nonumber
\sum_{\alpha\in\mathcal{A}^+}\E\cro{Y^{\alpha}}g(\alpha)
\leq&\pa{\frac{1}{K}}^{2D}\frac{(108D)^6 K}{n^2}n^{2D}p^{2D}\pa{\rho\lambda}^{4D}\sum_{r=D+1}^{2D}\sum_{m=D+1}^{r}\sum_{d=4(r-D)}^{4D}\pa{\frac{1}{\zeta'}}^{r-m}\pa{\frac{1}{\zeta'}}^{2D-r}\\\nonumber
\leq&\pa{\frac{1}{K}}^{2D}\frac{(108D)^6 K}{n^2}n^{2D}p^{2D}\pa{\rho\lambda}^{4D}\sum_{r= D+1}^{2D}\ \sum_{m=D+1}^r\ \sum_{d= 4(r-D)}^{4D}\pa{\frac{1}{\zeta'}}^{2D-m}\\\nonumber
\leq&\pa{\frac{1}{K}}^{2D}\frac{(108D)^6 K}{n^2}n^{2D}p^{2D}\pa{\rho\lambda}^{4D}\sum_{u\geq 0}\pa{\frac{1}{\zeta'}}^{u}(1+u+2u(u+1))\\
\leq&\pa{\frac{1}{K}}^{2D}\frac{(108D)^6 K}{n^2}n^{2D}p^{2D}\pa{\rho\lambda}^{4D}\frac{(\zeta')^2 (\zeta' + 3)}{(\zeta' - 1)^3}\enspace.\label{eq:S1}
\end{align}

Let us then handle the term $\sum_{\alpha\in\mathcal{A}^-}\E\cro{Y^{\alpha}}$. From Lemma \ref{lem:pruningUB}, we know that any $\alpha\in \mathcal{A}^+$ satisfies $|\bar{\alpha}|\geq 4(\#\alpha-D-1)$, and thus, using Lemma \ref{lem:combinatoricskappaUB} and Lemma \ref{lem:boundmomentYalpha}, we arrive at

\begin{align*}
\sum_{\alpha\in\mathcal{A}^-}\E\cro{Y^{\alpha}}g(\alpha)\leq&\sum_{r=D}^{2D-2}\sum_{m=r+2}^{2D}\sum_{d=4(m-1-D)}^{4D}n^{m-2}p^r\pa{108D}^{3(2D+\frac{d}{2}-r-m+2)}\\
&\times \pa{\frac{1}{K}}^{m+r-2D-1}\pa{\rho\lambda}^d\pa{\rho\pa{1+\lambda^2}}^{2D-\frac{d}{2}}\pa{1+\frac{9}{K}}^{2D-r}\enspace.
\end{align*} 

Again, we rearrange the powers $m=m-2D+2D$, $r=r-2D+2D$ and $d=d-4D+4D$. We get

\begin{align*}
\sum_{\alpha\in\mathcal{A}^-}\E\cro{Y^{\alpha}}g(\alpha)
\leq&\pa{\frac{1}{K}}^{2D}\frac{(108D)^6 K}{n^2}n^{2D}p^{2D}\pa{\rho\lambda}^{4D}\sum_{r=D}^{2D-2}\sum_{m=r+2}^{2D}\sum_{d=4(m-1-D)}^{4D}\pa{\frac{n}{K(108 D)^3}}^{m-2D}\\ \nonumber
&\times \pa{\frac{p}{K(1+\frac{9}{K})(108D)^3}}^{r-2D}\pa{\frac{\sqrt{\rho}\lambda (108 D)^{3/2}}{\sqrt{1+\lambda^2}}}^{d-4D}\enspace.
\end{align*}

Then, we rearrange the power $r=r-m+m$, and arrive at

\begin{align*}
\sum_{\alpha\in\mathcal{A}^-}\E\cro{Y^{\alpha}}g(\alpha)
\leq&\pa{\frac{1}{K}}^{2D}\frac{(108D)^6 K}{n^2}n^{2D}p^{2D}\pa{\rho\lambda}^{4D}\sum_{r=D}^{2D-2}\sum_{m=r+2}^{2D}\sum_{d=4(m-1-D)}^{4D}\pa{\frac{p}{K(108 D)^3(1+\frac{9}{K})}}^{r-m}\\
&\times\pa{\frac{pn\rho^2\lambda^4}{K^2(1+\lambda^2)^2(1+\frac{9}{K})}}^{m-2D}\pa{\frac{\sqrt{\rho}\lambda (108 D)^{3/2}}{\sqrt{1+\lambda^2}}}^{d-4(m-D)}\enspace.
\end{align*}

Factorizing by $\pa{\frac{\sqrt{\rho}\lambda (108 D)^{3/2}}{\sqrt{1+\lambda^2}}}^{-4}\pa{\frac{p}{K(108D)^3(1+\frac{9}{K})}}^{-2}=\frac{(1+\lambda^2)^2(1+\frac{9}{K})^2K^2}{p^2\rho^2\lambda^4}\leq\frac{n}{p\zeta'}\pa{1+\frac{9}{K}}$, we write \begin{align*}
\sum_{\alpha\in\mathcal{A}^-}\E\cro{Y^{\alpha}}g(\alpha)
\leq&\pa{\frac{np\rho^2\lambda^2}{K}}^{2D}\frac{(108D)^6 (1+\frac{9}{K})K}{np}\frac{1}{\zeta'}\sum_{r=D}^{2D-2}\sum_{m=r+2}^{2D}\sum_{d=4(m-1-D)}^{4D}\pa{\frac{p}{K(108 D)^3(1+\frac{9}{K})}}^{r+2-m}\\
&\times \pa{\frac{pn\rho^2\lambda^4}{K^2(1+\lambda^2)^2(1+\frac{9}{K})}}^{m-2D}\pa{\frac{\sqrt{\rho}\lambda (108 D)^{3/2}}{\sqrt{1+\lambda^2}}}^{d+4-4(m-D)}
\end{align*}

Since for all the terms of this sum, we have $r+2-m\leq 0$, $m-2D\leq 0$ and $d+4-4(m-D)\geq 0$, together with $\frac{\sqrt{\rho}\lambda (108 D)^{3/2}}{\sqrt{1+\lambda^2}}\leq 1$, $\frac{pn\rho^2\lambda^4}{K^2(1+\lambda^2)^2(1+\frac{9}{K})}\geq \zeta'$ and $\frac{p}{K(108 D)^3(1+\frac{9}{K})}\geq \zeta'$, we conclude

\begin{align}\nonumber
\sum_{\alpha\in\mathcal{A}^-}\E\cro{Y^{\alpha}}g(\alpha)
\leq&\pa{\frac{np\rho^2\lambda^2}{K}}^{2D}\frac{(108D)^6(1+\frac{9}{K})K}{np}\frac{1}{\zeta'} \sum_{r=D}^{2D-2}\sum_{m=r+2}^{2D}\sum_{d=4(m-1-D)}^{4D}\pa{\frac{1}{\zeta'}}^{2D-m}\pa{\frac{1}{\zeta'}}^{m-r-2}\\\nonumber
\leq&\pa{\frac{np\rho^2\lambda^2}{K}}^{2D}\frac{(108D)^6(1+\frac{9}{K})K}{np}\frac{1}{\zeta'}\sum_{r=D}^{2D-2}\sum_{m=r+2}^{2D}\sum_{d=4(m-1-D)}^{4D}\pa{\frac{1}{\zeta'}}^{2D-r-2}\\\nonumber
\leq&\pa{\frac{np\rho^2\lambda^2}{K}}^{2D}\frac{(108D)^6(1+\frac{9}{K})K}{np}\frac{1}{\zeta'}\sum_{u\geq 0}\pa{\frac{1}{\zeta'}}^{u}(5+5u+2u(u+1))\\\nonumber
\leq&\pa{\frac{np\rho^2\lambda^2}{K}}^{2D}\frac{(108D)^6(1+\frac{9}{K})K}{np}\frac{1}{\zeta'}\frac{(\zeta')^2 (5\zeta' -1)}{(\zeta' - 1)^3}\\
\leq&\pa{\frac{np\rho^2\lambda^2}{K}}^{2D}\frac{(108D)^6(1+\frac{9}{K})K}{np}\frac{\zeta' (5\zeta' -1)}{(\zeta' - 1)^3}\enspace.\label{eq:S2}
\end{align}

It remains to handle the term $\sum_{\alpha\in\mathcal{A}^0}\E\cro{Y^\alpha}$. From Lemma \ref{lem:pruningUB}, we know that each $\alpha\in\mathcal{A}^0$ satisfies one of the following;\begin{itemize}
\item $\bar{\alpha}=0$,
\item or $|\bar{\alpha}|\geq 4(\#\alpha-1-D)+2$. 
\end{itemize}

Any $\alpha$ such that $\bar{\alpha}=0$ is made of two paths of size $D$ that are equal. Thus, for such an $\alpha$, we have $\#\alpha=D+1$ and $r_\alpha=D$. Thus

\begin{equation}\label{eq:S3}
\underset{\bar{\alpha}=0}{\sum_{\alpha\in\mathcal{A}}}\E\cro{Y^{\alpha}}g(\alpha)\leq n^{D-1}p^D\rho^{2D}(1+\lambda^2)^{2D}\pa{1+\frac{9}{K}}^D\enspace.
\end{equation}

Let us now consider the sum over $\alpha\in\mathcal{A}^0\cap\ac{\alpha,\ s.t.\ \bar{\alpha}\neq 0}$. For such $\alpha$'s, we have $|\bar{\alpha}|\geq 4(\#\alpha-1-D)+2$ and $r_\alpha=\#\alpha-1$. Thus; 

\begin{align*}
\underset{\bar{\alpha}\neq 0}{\sum_{\alpha\in\mathcal{A}^0}}\E\cro{Y^{\alpha}}g(\alpha)\leq&\sum_{m=D+1}^{2D}\sum_{d=4(m-1-D)+2}^{4D}n^{m-2}p^{m-1}\pa{108D}^{3(2D+\frac{d}{2}-2m+3)}\\
&\ \times \pa{\frac{1}{K}}^{2m-2D-2}\pa{\rho\lambda}^d\pa{\rho\pa{1+\lambda^{2}}}^{2D-\frac{d}{2}}\pa{1+\frac{9}{K}}^{2D-m+1}\enspace.
\end{align*}

Rearranging the powers $m=m-2D+2D$ and $d=d-4D+4D$, we write 
\begin{align*}
\underset{\bar{\alpha}\neq 0}{\sum_{\alpha\in\mathcal{A}^0}}\E\cro{Y^{\alpha}}g(\alpha)\leq&\pa{\frac{np\rho^2\lambda^2}{K}}^{2D}\frac{p}{K^2\pa{1+\frac{9}{K}}(108D)^3}\sum_{m=D+1}^{2D}\sum_{d=4(m-1-D)+2}^{4D}\pa{\frac{np}{K^2 \pa{1+\frac{9}{K}}(108D)^6}}^{m-2-2D}\\
&\ \times \pa{\frac{\sqrt{(1+\lambda^2)}\pa{108D}^{\frac{3}{2}}}{\sqrt{\rho}\lambda}}^{4D-d}\\
\leq&\pa{\frac{np\rho^2\lambda^2}{K}}^{2D}\frac{p}{K^2\pa{1+\frac{9}{K}}(108D)^3}\sum_{m=D+1}^{2D}\sum_{d=4(m-1-D)+2}^{4D}\pa{\frac{np\pa{1+\frac{9}{K}}\rho^2\lambda^4}{K^2 (1+\lambda^2)^2}}^{m-2-2D}\\
&\ \times \pa{\frac{\sqrt{(1+\lambda^2)}\pa{108D}^{\frac{3}{2}}}{\sqrt{\rho}\lambda}}^{-d+4(m-2-D)}\enspace.
\end{align*}

Factorizing by $\pa{\frac{np\pa{1+\frac{9}{K}}\lambda^4}{K^2 (1+\lambda^2)^2}}^{-2}$ and by $\pa{\frac{\sqrt{(1+\lambda^2)}\pa{108D}^{\frac{3}{2}}}{\lambda}}^{-6}$, we get 

\begin{align*}
\underset{\bar{\alpha}\neq 0}{\sum_{\alpha\in\mathcal{A}^0}}\E\cro{Y^{\alpha}}g(\alpha)\leq&\pa{\frac{np\rho^2\lambda^2}{K}}^{2D}\frac{1}{\pa{1+\frac{9}{K}}(108D)^{12}} \frac{K(1+\lambda^2)}{n^2p(1+\frac{9}{K})^2\rho\lambda^2} \\
&\times \sum_{m=D+1}^{2D}\sum_{d=4(m-1-D)+2}^{4D} \pa{\frac{np\pa{1+\frac{9}{K}}\rho^2\lambda^4}{K^2 (1+\lambda^2)^2}}^{m-2D}\pa{\frac{\sqrt{(1+\lambda^2)}\pa{108D}^{\frac{3}{2}}}{\sqrt{\rho}\lambda}}^{-d+4(m-1-D)+2}\enspace.
\end{align*}

Then, we can conclude using the hypothesis $\frac{\sqrt{\rho}\lambda}{\sqrt{(1+\lambda^2)}\pa{108D}^{\frac{3}{2}}}\leq 1$ and $\frac{np\pa{1+\frac{9}{K}}\rho^2\lambda^4}{K^2 (1+\lambda^2)^2}\geq\zeta'> 1$,

\begin{align}\nonumber
\underset{\bar{\alpha}\neq 0}{\sum_{\alpha\in\mathcal{A}^0}}\E\cro{Y^{\alpha}}g(\alpha)\leq& \pa{\frac{np\rho^2\lambda^2}{K}}^{2D}\frac{1}{\pa{1+\frac{9}{K}}(108D)^{12}} \frac{K^2(1+\lambda^2)}{n^2p(1+\frac{9}{K})^2\rho^2\lambda^2}\sum_{m=D+1}^{2D}\sum_{d=4(m-1-D)+2}^{4D} \pa{\frac{1}{\zeta'}}^{2D-m}\\\nonumber
\leq&\pa{\frac{np\rho^2\lambda^2}{K}}^{2D}\frac{1}{\sqrt{\zeta'}}\frac{K}{n^2}\sqrt{\frac{n}{p}}\frac{1}{(108D)^{12}}\sum_{u\geq 0}(4u+3)\pa{\frac{1}{\zeta'}}^u\\
\leq& \pa{\frac{np\rho^2\lambda^2}{K}}^{2D}\frac{K}{n^2}\sqrt{\frac{n}{p}}\frac{1}{(108D)^{12}}\frac{\sqrt{\zeta'}(3\zeta'+1)}{(\zeta'-1)^2}\enspace.\label{eq:S4}
\end{align}
Plugging \eqref{eq:S1}-\eqref{eq:S4} into \eqref{eq:S1S2S3}, we arrive at \begin{align*}
\E\cro{P^2}\leq&n^{D-1}p^D\rho^{2D}(1+\lambda^2)^{2D}\pa{1+\frac{9}{K}}^D+\\
&+\pa{\frac{np\rho^2\lambda^2}{K}}^{2D}\frac{K}{n^2}(108D)^6\cro{\frac{(\zeta')^2(\zeta'+3)}{(\zeta'-1)^3}+\frac{n(1+\frac{9}{K})}{p}\frac{\zeta'(5\zeta'-1)}{(\zeta'-1)^3}+\sqrt{\frac{n}{p}}\frac{\sqrt{\zeta'}(3\zeta'+1)}{(\zeta'-1)^2}}\enspace,
\end{align*}

which concludes the proof of Lemma \ref{lem:expectationvariance}.

\subsection{Proof of Proposition \ref{prop:UBLDhierMD}}\label{prf:UBLDhierMD}

Let us consider the polynomial $P(Y)=\sum_{j\in[p]}Y_{1j}Y_{2j}$, and let us lower-bound $$\frac{\pa{\E\cro{xP}}^2}{\E\cro{P^2}}\enspace.$$

By linearity of the expectation, we have \begin{align*}
\E\cro{xP}=&\sum_{j\in [p]}\E\cro{xY_{1j}Y_{2j}}\enspace,
\end{align*}

and, since the $E_{ij}$'s are independent and since when $x=1$ we have $X_{1j}=X_{2j}$, we get, using the independence of the mask $M$ \begin{align*}
\E\cro{xP}=&\rho^2\sum_{j\in [p]}\E\cro{xX^2_{1j}}
=\rho^2\frac{p\lambda^2}{K}\enspace.
\end{align*}

It remains to compute the denominator $$\E\cro{P^2}=\sum_{j\in[p]}\E\cro{Y^2_{1j}Y^2_{2j}}+\sum_{j\neq j'\in[p]}\E\cro{Y_{1j}Y_{2j}Y_{1j'}Y_{2j'}}\enspace.$$

Since the $E_{ij}$'s and the $M_{ij}$'s are independent, we deduce  
\begin{align*}
\sum_{j\neq j'}\E\cro{Y_{1j}Y_{2j}Y_{1j'}Y_{2j'}}=&\rho^4\sum_{j\neq j'}\E\cro{X_{1j}X_{2j}X_{1j'}X_{2j'}}
\leq  \rho^4 p^2  \frac{\lambda^4}{K}\enspace.
\end{align*}

On the other hand, for any $j\in[p]$, we compute 

\begin{align*}
\E\cro{Y^2_{1j}Y^2_{2j}}=&\rho^2\E\cro{E_{1j}^2E_{2j}^2}+2\rho^2\E\cro{E_{1j}^2 X_{2j}^2}+\rho^2\E\cro{X_{1j}^2X_{2j}^2}\\
=& \rho^2+2\rho^2\lambda^2+\rho^2\frac{K-1}{K}\lambda^4+\rho^2\frac{3}{K}\lambda^4\\
=& \rho^2(1+\lambda^2)^2 + \rho^2\frac{2}{K}\lambda^4\enspace.
\end{align*}

Thus, $$\E\cro{P^2}\leq \rho^4p^2 \frac{\lambda^4}{K}+3\rho^2p\cro{1+\lambda^2}^2\enspace,$$

and, in turn,

\begin{align*}
\frac{\pa{\E\cro{xP}}^2}{\E\cro{P^2}}\geq& \frac{\rho^4p^2\lambda^4}{K^2\pa{\rho^4p^2 \frac{\lambda^4}{K}+3\rho^2p\cro{1+\lambda^2}^2}}
\geq \frac{1}{K^2}\frac{1}{\frac{1}{K}+\frac{3\cro{1+\lambda^2}^2}{p\rho^2\lambda^4}}\enspace.
\end{align*}

Distinguishing wether $\lambda\geq 1$ or $\lambda<1$ we have $\frac{p\rho^2\lambda^4}{3\pa{1+\lambda^2}^2}\geq \max\pa{\frac{p\rho^2 \lambda^4}{12}, \frac{p\rho^2 \lambda^4}{12}}$. Thus, supposing that $p\rho^2\lambda^4\geq 24\gamma$, $p\rho^2\geq 24\gamma$ and $K\geq 2\gamma$, we have $$\frac{\pa{\E\cro{xP}}^2}{\E\cro{P^2}}\geq \frac{\gamma}{K^2}\enspace.$$

We deduce that, under the conditions of Proposition \ref{prop:UBLDhierMD}, $$corr^2_{\leq 2}\geq \frac{\gamma}{2K^2}\enspace,$$ which concludes the proof of the proposition.

\section{Proof of the statistical thresholds}

\subsection{Proof of Theorem \ref{thm:ITupperbound}}\label{prf:ITupperbound}

Using Lemma \ref{lem:truepartition}, with high probability, we have $G^*\in \mathcal{G}_K^\gamma(\rho)$. Thus, by definition \ref{def:estimatorminimax}, on the same event of high probability, $\hat B$ satisfies

\begin{equation}\label{eq:optimcrit}
    \sum_{j}\sum_{a,b\in [n]}q_{aj}(1-q_{bj})M_{aj}M_{bj}(\hat{B}_{ab}-B^*_{ab})Y_{aj}Y_{bj}\geq 0\enspace.
\end{equation}

For any partition $G$, we can decompose the left-hand term of \eqref{eq:optimcrit} into three different terms;
\begin{enumerate}
    \item a \textbf{signal term} $$W_{signal}(G):=\sum_{j}\sum_{a,b\in [n]}q_{aj}(1-q_{bj})M_{aj}M_{bj}(B_{ab}-B^*_{ab})X_{aj}X_{bj}\enspace;$$
    \item a \textbf{quadratic noise term} $$W_{quadratic}(G):=\sum_{j}\sum_{a,b\in [n]}q_{aj}(1-q_{bj})M_{aj}M_{bj}(B_{ab}-B^*_{ab})E_{aj}E_{bj}\enspace;$$
    \item a \textbf{cross-product term} $$W_{cross}(G):=\sum_{j}\sum_{a,b\in [n]}q_{aj}(1-q_{bj})M_{aj}M_{bj}(B_{ab}-B^*_{ab})\pa{X_{aj}E_{bj}+E_{aj}X_{bj}}\enspace.$$
\end{enumerate}

We control uniformly over $\mathcal{G}^\gamma_K$ the three terms $W_{signal}(G)$, $W_{quadratic}(G)$ and $W_{cross}(G)$. For any partition $G$, we define $$\eta(G):=\sup_{a,j}\sum_b B_{ab}M_{bj}\enspace,$$
and 
$$\delta_B:=\|B^*-B^*B\|_1\enspace.$$

\begin{lem}\label{lem:signal}
    There exists numerical constants $C,c,c',c''>0$ such that the following holds with probability at least $1-\frac{c'}{n^2}$ whenever $n\geq C\gamma^2 K$. For all partition $G$ that is $\gamma$-balanced, we have $$W_{signal}(G)\leq -c'\rho^2\delta_B\Delta^2+  c''\gamma\pa{\rho+\eta(G)+\eta(G^*)} t\delta_B\pa{\gamma+\log(K)+\log\pa{\frac{en}{\delta_B}}}\enspace.$$
    In particular, if $G,G^*\in\mathcal{G}^\gamma_K(\rho)$, then $$W_{signal}(G)\leq -c'\rho^2\delta_B\Delta^2+  c''\gamma \pa{\rho+\frac{\gamma K}{n}\log(np)} t\delta_B\pa{\gamma+\log(K)+\log\pa{\frac{en}{\delta_B}}}\enspace,$$ with the numerical constant $c''$ maybe differing  from one inequality to the other. 
\end{lem}

The two next lemmas upper-bound the quadratic noise term and the cross-product term with respect to $\delta_B:=\|B^*-B^*B\|_1$.

\begin{lem}\label{lem:quadratic}
    Let $\gamma>0$. There exists numerical constants $c,c'$ such that the following holds with probability at least $1-\frac{c'}{n^2}$. For all partition $G$ that is $\gamma$-balanced , we have 
    
    \begin{align*}
    |W_{quadratic}(B)|\lesssim& \delta_B (\gamma+\log(K)+\log(\frac{en}{\delta_B}))\pa{\eta(G)+\eta(G^*)}+\\
    &+\delta_B\pa{\gamma+\log(K)+\log\pa{\frac{en}{\delta_B}}}\sqrt{\frac{\gamma K}{n}\pa{\rho+\eta(G)+\eta(G^*)}}\\
    &+\rho\delta_B\sqrt{\frac{p\gamma^2 K}{n}\pa{\gamma+\log(K)+\log\pa{\frac{en}{\delta_B}}}}\enspace.
    \end{align*}

    \end{lem}

\begin{lem}\label{lem:cross}
    There exists a numerical constant $c,c'>0$ such that the following holds with probability at least $1-\frac{c}{n^2}$. For all $\gamma$-balanced partition $G$, we have 
    
    \begin{align*}
        |W_{crossed}(G)|\leq& c'\delta_B\sqrt{\gamma\pa{\eta(G)+\eta(G^*)}\pa{\gamma+\log(K)+\log\pa{\frac{en}{\delta_B}}}}\times\\
        &\times\sqrt{\rho^2\Delta^2+\pa{\rho+\eta(G)+\eta(G^*)} t \pa{\gamma+\log(K)+\log\pa{\frac{en}{\delta_B}}}}\enspace.
    \end{align*}
\end{lem}

\paragraph{Conclusion}

We recall that $$\eta(G):=\sup_{a,j}\sum_b B_{ab}M_{bj}\enspace.$$ With high probability, the true partition $G^*$ satisfies $$\eta(G^*)\leq 2\rho + 12\frac{\gamma K}{n}\log(np)\enspace.$$ We restrict ourselves to the event of high probability on which this holds. And, by definition, the estimator $\hat G$ also satisfies $$\eta(\hat G)\leq 2\rho + 12\frac{\gamma K}{n}\log(np)\enspace.$$

From those two inequalities, we deduce that $$\eta(\hat{G})+\eta(G^*)\leq 4\rho + 24\frac{\gamma K}{n}\log(np)\enspace.$$

We start again from the property $W_{signal}(\hat{G})\geq -|W_{quadratic}(\hat{G})|-|W_{cross}(\hat{G})|$. Using the three lemmas \ref{lem:signal}, \ref{lem:quadratic} and \ref{lem:cross}, we get that, with high probability,

\begin{align*}
    \rho^2\delta_{\hat{B}}\Delta^2\lesssim& \gamma\pa{\rho+\frac{\gamma K}{n}\log(np)}(1+t)\delta_{\hat{B}}\pa{\gamma+\log(K)+\log\pa{\frac{en}{\delta_{\hat{B}}}}}+\\
    &+\delta_{\hat{B}}\rho\sqrt{\frac{p\gamma^2 K}{n}\pa{\gamma+\log(K)+\log\pa{\frac{en}{\delta_{\hat{B}}}}}}\enspace.
\end{align*}

which implies, whenever $\delta_{\hat{B}}\neq 0$, which is equivalent to $\hat{G}\neq G^*$, that

\begin{align*}
    \rho^2\Delta^2\lesssim& \gamma\pa{\rho+\frac{\gamma K}{n}\log(np)}(1+t)\pa{\gamma+\log(K)+\log\pa{\frac{en}{\delta_{\hat{B}}}}}+\\
    &+\rho\sqrt{\frac{p\gamma^2 K}{n}\pa{\gamma+\log(K)+\log\pa{\frac{en}{\delta_{\hat{B}}}}}}\enspace.
\end{align*}

We recall the assumption $$\rho^2\Delta^2\geq c \cro{\gamma\pa{\rho+\frac{\gamma K}{n}\log(np)}(1+t)\pa{\gamma+\log(K)}+\rho\sqrt{\frac{p\gamma^2 K}{n}\pa{\gamma+\log(K)}}}\enspace,$$ for some numerical constant $c$ that can be chosen small enough so that

$$\rho^2\Delta^2\lesssim  \gamma\pa{\rho+\frac{\gamma K}{n}\log(np)}(1+t)\log\pa{\frac{en}{\delta_{\hat{B}}}}+\rho\sqrt{\frac{p\gamma^2 K}{n}\log\pa{\frac{en}{\delta_{\hat{B}}}}}\enspace,
$$

which leads to $$\log(\frac{en}{\delta_{\hat{B}}})\gtrsim  \frac{\rho^2\Delta^2}{\gamma\pa{\rho+\frac{\gamma K}{n}\log(np)}(1+t)}\wedge \frac{\rho^2\Delta^4n}{\gamma^2 K p}\enspace.$$

We deduce the existence of two numerical constants $c,c'$ such that 

$$\delta_{\hat{B}}\leq cn\exp\pa{-c'\cro{\frac{\rho^2\Delta^2}{\gamma\pa{\rho+\frac{\gamma K}{n}\log(np)}(1+t)}\wedge \frac{\rho^2\Delta^4n}{\gamma^2 K p}}}\enspace.$$

Using Lemma \ref{lem:erreur} stated in the next section, we deduce that $$err(\hat G, G^*)\leq c\exp\pa{-c'\cro{\frac{\rho^2\Delta^2}{\gamma\pa{\rho+\frac{\gamma K}{n}\log(np)}(1+t)}\wedge \frac{\rho^2\Delta^4n}{\gamma^2 K p}}}\enspace,$$ which concludes the proof of Theorem \ref{thm:ITupperbound}.

\subsubsection{The error terms}

We state here Lemma 9 from \cite{Even24} that relates the proportion of misclassified points to $\delta_B:=\|B^*-B^*B\|_1\enspace.$

\begin{lem}\label{lem:erreur}
Consider two partitions $G^*$ and $G$. Write $B^*$ and $B$ for the corresponding normalized-partnership matrices. For some numerical constant $c>0$, we have 
 $$err(G,G^{*})\leq c \frac{\|B^{*}-B^{*}B\|_{1}}{n}=c\frac{\delta_B}{n}\enspace .$$
\end{lem}

With that in mind, we seek to upper-bound the different noise terms with respect to $\delta_B$. The two following lemmas are useful for that purpose, as they enable to upper-bound different norms of $B-B^*$ with respect to $\delta_B$.

\begin{lem}\label{lem:erreur2}
    Consider two $\gamma$-balanced partitions $G^*$ and $G$. Write $B^*$ and $B$ for the corresponding normalized partnership matrices. For some numerical constant $c>0$, we have $$|B-B^*|_F^2\leq c\frac{\gamma K}{n}\delta_B\enspace.$$
\end{lem}

\begin{lem}\label{lem:l1norm}
    Consider two $\gamma$-balanced partitions $G^*$ and $G$. Write $B^*$ and $B$ for the corresponding normalized partnership matrices. For some numerical constant $c>0$, we have $$\|B-B^*\|_{1}\leq c\gamma\delta_B\enspace.$$
\end{lem}

\begin{proof}[Proof of Lemma \ref{lem:erreur2}]
    We decompose $B-B^*=(I-B^*)(B-B^*)(I-B^*)+B^*(B-B^*)+(B-B^*)B^*-B^*(B-B^*)B^*$. We deduce $$\|B-B^*\|_F^2\lesssim \|(I-B^*)(B-B^*)(I-B^*)\|^2+\|B^*(B-B^*)\|^2+\|B^*(B-B^*)B^*\|^2_F\enspace.$$ It is sufficient to control each of the term of the sum;\begin{itemize}
    \item We have $\|(I-B^*)(B-B^*)(I-B^*)\|_F^2\leq \|(I-B^*)(B-B^*)(I-B^*)\|_*\lesssim \frac{\gamma K}{n}\delta_B$, where the last inequality comes from Lemma 1 of \cite{giraud2019partial},
    \item All the coefficients of $B^*(B-B^*)$ are upper-bounded by $2\frac{\gamma K}{n}$. Hence, $\|B^*(B-B^*)\|_F^2\lesssim \frac{\gamma K}{n}\|B^*(B-B^*)\|_1=\frac{\gamma K}{n}\delta_B$,
    \item All the coefficients of $B^*(B-B^*)B^*$ are also upper-bounded by $2\frac{\gamma K}{n}$. Hence, $\|B^*(B-B^*)B^*\|^2\lesssim \frac{\gamma K}{n}\|B^*(B-B^*)B^*\|_1=\frac{\gamma K}{n}\delta_B$, where the last equality also comes from Lemma 1 of \cite{giraud2019partial}.
    \end{itemize}
    
\end{proof}

\begin{proof}[Proof of Lemma \ref{lem:l1norm}]

    First, we compute \begin{align}\nonumber
        \frac{1}{2}\delta_B=&\sum_{k\neq k'}|B_{G^*_k,G^*_{k'}}|_1\\\nonumber
        =&\sum_{l\in[K]}\sum_{k\neq k'}\frac{1}{|G_l|}|G^*_k\cap G_l||G^*_{k'}\cap G_l|\\\nonumber
        =&\sum_l \frac{1}{|G_l|}\cro{|G_l|^2-\sum_k |G^*_k\cap G_l|^2}\\
        =& n-\sum_{k,l} \frac{1}{|G_l|} |G^*_k\cap G_l|^2\enspace.\label{eq:deltaBotherexpression}
    \end{align}
    Then, we compute $|B-B^*|_1$. We separate into two sums $$|B-B^*|_1=\sum_{k\neq l} |B_{G^*_k,G^*_l}|_1+\sum_k |B_{G^*_k,G^*_k}-B^*_{G^*_k,G^*_{k}}|_1=\frac{1}{2}\delta_B +\sum_k |B_{G^*_k,G^*_k}-B^*_{G^*_k,G^*_{k}}|_1\enspace.$$ 
    It is thus sufficient to consider the term $\sum_k |B_{G^*_k,G^*_k}-B^*_{G^*_k,G^*_{k}}|_1$. We compute
    \begin{align*}
    \sum_k |B_{G^*_k,G^*_k}-B^*_{G^*_k,G^*_{k}}|_1=& \sum_k \sum_{a,b\in G^*_k}|B_{ab}-\frac{1}{|G^*_k|}|\\
    =& \sum_k \sum_{l\neq l'}|G^*_k\cap G_l||G^*_k\cap G_{l'}|\frac{1}{|G_k^*|}+\sum_{k,l}|\frac{1}{|G_l|}-\frac{1}{|G_k^*|}|G_k^*\cap G_l|^2\\
    =&\sum_k \frac{1}{|G_k^*|}\cro{|G_k^*|^2-\sum_l |G_k^*\cap G_l|^2}+\sum_{k,l}|\frac{1}{|G_l|}-\frac{1}{|G_k^*|}||G_k^*\cap G_l|^2\\
    =&n-\sum_{k,l} \frac{1}{|G_k^*|} |G^*_k\cap G_l|^2+\sum_{k,l}|\frac{1}{|G_l|}-\frac{1}{|G_k^*|}||G_k^*\cap G_l|^2\enspace.
    \end{align*}
With the help of \eqref{eq:deltaBotherexpression}, we have \begin{equation}\label{eq:deltaBminusl1norm}
    \sum_k |B_{G^*_k,G^*_k}-B^*_{G^*_k,G^*_{k}}|_1-\frac{1}{2}\delta_B=\sum_{k,l}\pa{\frac{1}{|G_l|}-\frac{1}{|G_k^*|}}_+|G_k^*\cap G_l|^2\enspace.
\end{equation}
We now upper-bound the right-hand side of \eqref{eq:deltaBminusl1norm}. Let us recall that we write $G^*=G^*_1,\ldots, G^*_K$. Without loss of generality, we can choose a labelling $G=G_1,\ldots, G_K$ such that the following holds. If for some $k\neq l\in[K]$ we have $\frac{|G^*_k\cap G_l|}{|G_l|}> \frac{1}{2}$, then $\frac{|G^*_l\cap G_{l'}|}{|G_{l'}|}\leq \frac{1}{2}\, , \forall l'\in[K]$.

Let us define $$\tilde{err}(G^*, G)=\frac{1}{2n}\sum_k |G^*_k\Delta G_k|=\frac{1}{n}\sum_{k\neq l} |G^*_k\cap G_l|\geq err(G^*,G)\enspace.$$
Let us consider $i\in G_k^*\cap G_l$ for some $k\neq l\in [K]$. We distinguish two cases;
\begin{itemize}
    \item If $\frac{|G_k^*\cap G_l|}{|G_l|}\leq \frac{1}{2}$, then $\sum_{k'\neq k}B_{i G^*_{k'}}=\frac{|G_l\setminus G^*_k|}{|G_l|}>\frac{1}{2}$. We write $k,l\in \mathcal{K}_2$.
    \item If $\frac{|G_k^*\cap G_l|}{|G_l|}> \frac{1}{2}$, we shall use the fact that $\frac{|G_l^*\cap G_{l'}|}{|G_{l'}|}\leq \frac{1}{2}\, ,\, \forall l'\neq l$. We deduce from this that $\sum_{l'\neq l}B_{G^*_lG^*_{l'}}>\frac{|G^*_l|}{2}$. In that case, we say $k,l\in \mathcal{K}_2$.
\end{itemize}

We can compute \begin{align*}
    \tilde{err}(G^*,G)=&\frac{1}{n}\sum_{k\neq l}|G_k^*\cap G_l|\\
    =&\frac{1}{n}\sum_{k,l\in\mathcal{K}_1}|G_k^*\cap G_l|\\
    &+\frac{1}{n}\sum_{k,l\in\mathcal{K}_2}|G_k^*\cap G_l|\\
    \leq& \frac{2}{n}\sum_{k,l\in\mathcal{K}_1}\sum_{i\in G_{k}^*\cap G_l}\sum_{k'\neq k}|B_{iG^*_k}|\\
    &+\frac{1}{n}\sum_{k,l\in\mathcal{K}_2}\frac{2|G_{k}^*\cap G_l|}{|G^*_l|}\sum_{l'\neq l}B_{G^*_l G^*_{l'}}\\
    \leq& \frac{2}{n}\pa{1+\gamma}\delta_B\enspace.
\end{align*}

We deduce that $\delta_B\gtrsim n\times \frac{1}{1+\gamma}\tilde{err}(G^*, G)$. In order to conclude, it is sufficient to prove that $n\tilde{err}(G, G^*)\gtrsim \sum_{k,l}\pa{\frac{1}{|G_l|}-\frac{1}{|G_k^*|}}_+|G_k^*\cap G_l|^2$. We divide this sum into two sums $\sum_k \pa{\frac{1}{|G_k|}-\frac{1}{|G_k^*|}}_+|G_k^*\cap G_k|^2$ and $\sum_{k\neq l}\pa{\frac{1}{|G_l|}-\frac{1}{|G_k^*|}}_+|G_k^*\cap G_l|^2$.

Let us begin by dealing with the second sum. For $k\in [K]$, we have $$\sum_{l:\,l\neq k}\pa{\frac{1}{|G_l|}-\frac{1}{|G_k^*|}}_+|G_k^*\cap G_l|^2\lesssim \sum_{l:\,l\neq k}|G_k^*\cap G_l|\leq |G_k^*\Delta G_k|\enspace;$$ We end up with $\sum_{k\neq l}\pa{\frac{1}{|G_l|}-\frac{1}{|G_k^*|}}_+|G_k^*\cap G_l|^2\lesssim n\tilde{err}(G^*, G)$. Now, let us deal with the first sum. Let us fix $k\in [K]$ and let us suppose that $|G_k^*|>|G_k|$. Then, \begin{align*}
    \frac{1}{|G_k|}-\frac{1}{|G^*_k|}=& \frac{1}{|G^*_k|}\pa{\frac{1}{1-\frac{|G_k^*|-|G_k|}{|G_k^*|}}-1}\\
    \lesssim& \frac{1}{|G^*_k|^2}(|G_k^*|-|G_k|)\enspace,
\end{align*}
which leads to $$\pa{\frac{1}{|G_k|}-\frac{1}{|G^*_k|}}|G_k\cap G^*_k|^2\lesssim |G_k\Delta G^*_k|\enspace,$$ and, in turn, to $\sum_k \pa{\frac{1}{|G_k|}-\frac{1}{|G^*_k|}}_+|G_k^*\cap G_k|^2\lesssim n\tilde{err}(G^*, G)$, which concludes the proof of the lemma.
\end{proof}

\subsubsection{Analysis of the signal term: Proof of Lemma \ref{lem:signal}}

In this Section, we lower-bound the term
$$\sum_{j}\sum_{k,l}\sum_{a\in G_k^*}\sum_{b\in G_l^*}q_{aj}(1-q_{bj})M_{aj}M_{bj}\pa{B_{ab}-B^*_{ab}}X_{aj}X_{bj}\enspace.$$ uniformly over all partitions $G$ that are $\gamma$-balanced. First, let us condition ourselves on $\pa{q_{aj}}_{a,j\in[n]\times [p]}$ and let us define $signal_q(G)=\rho^2\sum_{j}\sum_{k,l}\sum_{a\in G_k^*}\sum_{b\in G_l^*}q_{aj}(1-q_{bj})(B_{ab}-B^*_{ab})X_{aj}X_{bj}$. Let us fix some partition $G$ that is $\gamma$-balanced.

Let us denote $I^+=\ac{(a,j)\in [n]\times [p], q_{aj}=1}$ and $I^-=\ac{(a,j)\in [n]\times [p], q_{aj}=0}$ and let us condition over $\pa{M_{bj}}_{bj\in I^-}$. We shall study the deviations of $$W_ {signal}(G):=\sum_{a,j\in I^+}\sum_{b,j\in I^-}M_{aj}M_{bj}\pa{B_{ab}-B^*_{ab}}X_{aj}X_{bj}\enspace,$$ which is a linear combination of independent Bernoulli variables conditionally over $\pa{M_{bj}}_{bj\in I^-}$.

We remark that, for all $a,j\in I^+$, we have $|\sum_{b:\,b,j\in I^-}M_{bj}\pa{B_{ab}-B^*_{ab}}X_{aj}X_{bj}|\leq t\pa{\eta(G)+\eta(G^*)}$.
Thus, from Bernstein Inequality applied to $\pa{M_{aj}}_{aj\in I^+}$, we deduce, with probability at least $1-e^{-x}$, 
\begin{align*}
\left|W_{signal}(G)-\rho \underset{b:\, (b,j)\in I^-}{\sum_{(a,j)\in I^+}}M_{bj}\pa{B_{ab}-B^*_{ab}}X_{aj}X_{bj}\right|\lesssim&\sqrt{xt\rho (\eta(G)+\eta(G^*))\underset{b:\, (b,j)\in I^-}{\sum_{(a,j)\in I^+}}|B_{ab}-B^*_{ab}|M_{bj}|X_{aj}X_{bj}|} +\\
&+xt(\eta(G)+\eta(G^*))\enspace,
\end{align*}

and thus, for all postive $y>0$, 

\begin{align*}
    |W_{signal}(G)-\rho \underset{b:\, (b,j)\in I^-}{\sum_{(a,j)\in I^+}}M_{bj}\pa{B_{ab}-B^*_{ab}}X_{aj}X_{bj}|\leq& (1+y)t(\eta(G)+\eta(G^*))x+\\
    &+\frac{1}{y}\rho \underset{b:\, (b,j)\in I^-}{\sum_{(a,j)\in I^+}}|B_{ab}-B^*_{ab}|M_{bj}|X_{aj}X_{bj}|\enspace.
\end{align*}

In order to get a uniform control over all $\gamma$-balanced partitions, we divide the set $$\mathcal{B}:=\ac{B(G),\, G\, \text{ is }\gamma-\text{balanced}}$$
into subsets $\mathcal{B}_s$ defined as $$\mathcal{B}_s=\ac{B\in \mathcal{B}, s-1< \delta_B\leq s}\enspace,$$

and we apply a union bound over all $s\in \ac{1,\ldots, 2n}$. To do so, we shall use Lemma 17 of \cite{Even24} that we rephrase here.

\begin{lem}\label{lem:numberpartitions}
For any $s\in \ac{1,\ldots, 2n}$, the cardinality of $\mathcal{B}_s$ is upper-bounded by $\binom{n}{s\wedge n}K^{3s}2^{s\gamma}$, and thus $\log |\mathcal{B}_s|\lesssim s\pa{\gamma+\log(K)+\log(\frac{en}{s})}$.
\end{lem}

Hence, uniformly over all $G$ such that $B\in\mathcal{B}_s$,we have, with probability at least $1-\frac{1}{2n^3}$, for all $y>0$,

\begin{align*}
    |W_{signal}(G)-\rho \underset{b:\, (b,j)\in I^-}{\sum_{(a,j)\in I^+}}M_{bj}\pa{B_{ab}-B^*_{ab}}X_{aj}X_{bj}|\lesssim& (1+y)t\pa{\eta(G)+\eta(G^*)}\delta_B\pa{\gamma+\log(K)+\log\pa{\frac{en}{\delta_B}}}+\\
    &+\frac{1}{y}\rho \underset{b:\, (b,j)\in I^-}{\sum_{(a,j)\in I^+}}|B_{ab}-B^*_{ab}|M_{bj}|X_{aj}X_{bj}|\enspace.
\end{align*}

and thus, doing an union bound over $s\in 1,\ldots, 2n$, we get that with probability at least $1-\frac{1}{n^2}$ conditionally over $\pa{q_{a,j}}_{a,j\in[n]\times [p]}$ and $\pa{M_{bj}}_{bj\in I^-}$, for all $\gamma$-balanced partition $G$, we have
\begin{align}\nonumber
    |W_{signal}(G)-\rho \underset{b:\, (b,j)\in I^-}{\sum_{(a,j)\in I^+}}M_{bj}\pa{B_{ab}-B^*_{ab}}X_{aj}X_{bj}|\lesssim& (1+y)t\pa{\eta(G)+\eta(G^*)}\delta_B\pa{\gamma+\log(K)+\log\pa{\frac{en}{\delta_B}}}+\\
    &+\frac{1}{y}\rho \underset{b:\, (b,j)\in I^-}{\sum_{(a,j)\in I^+}}|B_{ab}-B^*_{ab}|M_{bj}|X_{aj}X_{bj}|\enspace.\label{eq:bernstein1}
\end{align}

The next lemma helps control the right  side of Inequality \ref{eq:bernstein1}, and the one afterewards concentrates the term $\rho \underset{b:\, (b,j)\in I^-}{\sum_{(a,j)\in I^+}}M_{bj}\pa{B_{ab}-B^*_{ab}}X_{aj}X_{bj}$.

\begin{lem}\label{lem:signalofbernstein1}
There exists numerical constants $c,c'$ such that the following holds with probability at least $1-\frac{c}{n^2}$. For all $\gamma$-balanced partition $G$, we have $$\underset{b:\, (b,j)\in I^-}{\sum_{(a,j)\in I^+}}|B_{ab}-B^*_{ab}|M_{bj}|X_{aj}X_{bj}|\leq c'\rho\delta_B \Delta^2+t\gamma\delta_B \pa{\gamma+\log(K)+\log\pa{\frac{en}{\delta_B}}}\enspace.$$
\end{lem}

\begin{lem}\label{lem:noiseofbernstein1}
    There exists two numerical constants $c,c'>0$ such that the following holds with probability at least $1-\frac{c}{n^2}$. For all $\gamma$-balanced partition $G$, we have $$|\rho\underset{b:\, (b,j)\in I^-}{\sum_{(a,j)\in I^+}}(B_{ab}-B^*_{ab})(M_{bj}-\rho)X_{aj}X_{bj}|\leq c'\inf_{y>0}\cro{\frac{1}{y}\rho^2\delta_B\Delta^2+ \rho t(1+y)\delta_B\gamma\pa{\gamma+\log(K)+\log\pa{\frac{en}{\delta_B}}}}\enspace. $$
\end{lem}

Putting together Lemma \ref{lem:signalofbernstein1} and Lemma \ref{lem:noiseofbernstein1} together with \eqref{eq:bernstein1}, we get, with probability larger than $1-\frac{c}{n^2}$ for some numerical constant $c>0$, and for all $y>0$, 

\begin{align}\nonumber
\left|W_{signal}(G)-signal_q(G)\right|\lesssim&t(1+y+\frac{1}{y})\pa{\rho+\eta(G)+\eta(G^*)}\delta_B\pa{\gamma+\log(K)+\log\pa{\frac{en}{\delta_B}}}+\\
&+\frac{1}{y}\rho^2\delta_B\Delta^2+ \rho t(1+b)\delta_B\gamma\pa{\gamma+\log(K)+\log\pa{\frac{en}{\delta_B}}}\enspace.\label{eq:bernsteinsignal2}
\end{align}

The following lemma analyses the term $signal_q(G)$.

\begin{lem}\label{lem:signalqG}
There exists numerical constants $c,c',c'',C>0$ such that the following holds with probability at least $1-\frac{c}{n^2}$ whenever $n\geq C\gamma^2 K$. For all $\gamma$-balanced partition $G$, we have $$signal_q(G)\leq -c'\rho^2\delta_B\Delta^2+c''\rho^2t\delta_B\gamma\pa{\gamma+\log(K)+\log\pa{\frac{en}{\delta_B}}}\enspace.$$
\end{lem}

In the light of \eqref{eq:bernsteinsignal2} with $y$ fixed large enough, and using  Lemma \ref{lem:signalqG}, we get that, with probability at least $1-\frac{c}{n^2}$ for some numerical constant $c>0$, uniformly over all $\gamma$-balanced partitions, we have 

$$W_{signal}(G)\leq -c'\rho^2\delta_B\Delta^2+  c''\pa{\rho+\eta(G)+\eta(G^*)} t\delta_B\gamma\pa{\gamma+\log(K)+\log\pa{\frac{en}{\delta_B}}}\enspace,$$
where the numerical constant $c''>0$ may differ from one line to the other.
This concludes the proof of the lemma.

\begin{proof}[Proof of Lemma \ref{lem:signalqG}]
    We seek to analyse the random variable $$signal_q(G)=\rho^2\sum_j\sum_{a\neq b}q_{aj}(1-q_{bj})(B_{ab}-B^*_{ab})X_{aj}X_{bj}\enspace.$$
    We decompose this term into four terms; 
    \begin{align*}
    signal_q(G)=&\frac{1}{4}\rho^2\sum_j\sum_{a\neq b}(B_{ab}-B^*_{ab})X_{aj}X_{bj}-\\
    &-\rho^2\sum_j\sum_{a\neq b}(B_{ab}-B^*_{ab})(q_{aj}-\frac{1}{2})(q_{bj}-\frac{1}{2})X_{aj}X_{bj}\\
    &+\frac{1}{2}\rho^2\sum_j\sum_{a\neq b}(B_{ab}-B^*_{ab})q_{aj}X_{aj}X_{bj}+\\
    &-\frac{1}{2}\rho^2\sum_j\sum_{a\neq b}(B_{ab}-B^*_{ab})q_{bj}X_{aj}X_{bj}\enspace.
    \end{align*}
    The first term is deterministic and corresponds to the signal term for clustering without missing data, at the only difference that we remove the diagonal terms. We may use Lemma 1 of \cite{Even24} to lower-bound this term by $-\frac{1}{2}\rho^2 \delta_B\Delta^2-\rho^2\sum_{a}(B_{aa}-B^*_{aa})\|X_{a:}\|^2$. We verify in the next lemma that the diagonal terms are negligible.

    \begin{lem}\label{lem:diagonaltermsignal}
    For any $\gamma$-balanced partition $G$, it holds $\sum_{a}|(B_{aa}-B^*_{aa})|\|X_{a}\|^2\lesssim \Delta^2\frac{\gamma^2 K}{n}\delta_B$.
    \end{lem}

    Thus, provided $n\geq  C\gamma^2 K$ with $C$ large enough, we can upper bound the deterministic term with $$\frac{1}{4}\rho^2\sum_j\sum_{a\neq b}(B_{ab}-B^*_{ab})X_{aj}X_{bj}\leq -\frac{1}{16}\rho^2 \delta_B\Delta^2\enspace.$$

    The second term is a quadratic noise term that can be upper-bounded using Hanson-Wright inequality. We define $U\in \R^{np\times np}$ the matrix defined by $U_{aj,bj}=(B_{ab}-B^*_{ab})X_{aj}X_{bj}$.
    
    With probability at least $1-e^{-x}$, from Hanson-Wright Lemma, we have $$\left|\rho^2\sum_j\sum_{a\neq b}(B_{ab}-B^*_{ab})(q_{aj}-\frac{1}{2})(q_{bj}-\frac{1}{2})X_{aj}X_{bj}\right|\lesssim x\rho^2|U|_{op}+ \rho^2\sqrt{x\|U\|_F^2}.$$

    Bounding the $l_1$ norm of each row of $U$, we deduce that $|U|_{op}\lesssim t$. And, $\|U\|_F^2\leq t\Delta^2 \|B-B^*\|^2\lesssim t\frac{\gamma K}{n}\Delta^2\delta_B$ where the last inequlaity is a consequence of Lemma \ref{lem:erreur}.

    Therefore, with probability at least $1-e^{-x}$, we get 

    \begin{align*}
        \left|\rho^2\sum_j\sum_{a\neq b}(B_{ab}-B^*_{ab})(q_{aj}-\frac{1}{2})(q_{bj}-\frac{1}{2})X_{aj}X_{bj}\right|\lesssim& \rho^2xt+\rho^2\sqrt{xt\frac{\gamma K}{n}\Delta^2 \delta_B} \\
        \lesssim& \inf_{y>0} \frac{1}{y}\rho^2\frac{\gamma K}{n}\Delta^2\delta_B+\pa{1+y}\rho^2tx\enspace.
    \end{align*}

    Doing an union bound over all $B\in\mathcal{B}_s$ and then doing an union bound over all $s\in \ac{1,\ldots, 2n}$, we get that, with probability at least $1-\frac{1}{n^2}$, uniformly over all $\gamma$-balanced partitions,
    \[
    \left|\rho^2\sum_j\sum_{a\neq b}(B_{ab}-B^*_{ab})(q_{aj}-\tfrac{1}{2})(q_{bj}-\tfrac{1}{2})X_{aj}X_{bj}\right|
    \lesssim \inf_{y>0} \frac{1}{y}\frac{\gamma K}{n}\rho^2\Delta^2\delta_B+
    \pa{1+y}\rho^2t\delta_B\bigg(\gamma+\log(K)+\log\!\bigg(\frac{n}{\delta_B}\bigg)\bigg)\enspace.
    \]

    The last two terms are linear noise terms that can be upper-bounded using Bernstein inequality. The two terms can be upper-bounded similarly, so we only deal with the third term. From Bernstein, we get that, with probability at least $1-e^{-x}$, 
    
    $$\left|\frac{1}{2}\rho^2\sum_j\sum_{a\neq b}(B_{ab}-B^*_{ab})\pa{q_{aj}-\frac{1}{2}}X_{aj}X_{bj}\right|\lesssim x\rho^2t+ \rho^2\sqrt{x\gamma t\Delta^2 \delta_B}\enspace.$$

    And thus, similarly as for the quadratic noise term, we get that, with probability at least $1-\frac{1}{n^2}$, uniformly over all $\gamma$-balanced partitions,

    \[\left|\frac{1}{2}\rho^2\sum_j\sum_{a\neq b}(B_{ab}-B^*_{ab})\pa{q_{aj}-\frac{1}{2}}X_{aj}X_{bj}\right|\lesssim \inf_{y>0} \frac{1}{y}\rho^2\Delta^2\delta_B+
    \pa{1+y}\rho^2t\delta_B\gamma\bigg(\gamma+\log(K)+\log\!\bigg(\frac{n}{\delta_B}\bigg)\bigg)\enspace.\enspace.\]

    We conclude the proof of the lemma by taking $y$ large enough.

\end{proof}

\begin{proof}[Proof of Lemma \ref{lem:signalofbernstein1}]

Again, for a fixed $G$ which is $\gamma$-balanced, we have, from Bernstein together with the fact that $|B-B^*|_1\lesssim \gamma \delta_B$ (Lemma \ref{lem:erreur2}), with probability at least $1-e^{-x}$, $$|\sum_{a,j\in I^+}\underset{b,j\in I^-}{\sum_{b}}|B_{ab}-B^*_{ab}|(M_{bj}-\rho)|X_{aj}X_{bj}||\lesssim xt+ \sqrt{x\rho \sum_{b,j\in I^-}\pa{\underset{a,j\in I^+}{\sum_{a}}|B_{ab}-B^*_{ab}|X_{aj}X_{bj}|}^2}\lesssim xt+\sqrt{xt\gamma\rho\Delta^2 \delta_B}\enspace,$$

which implies, 

$$\sum_{a,j\in I^+}\underset{b,j\in I^-}{\sum_{b}}|B_{ab}-B^*_{ab}|M_{bj}|X_{aj}X_{bj}|\lesssim xt\gamma+\rho\delta_B\Delta^2\enspace.$$

In order to upper-bound uniformly over all $\gamma$-balanced partitions, we again divide the set $\mathcal{B}$ into subsets $\mathcal{B}_s$ defined as $$\mathcal{B}_s=\ac{B\in \mathcal{B}, s-1\leq \delta_B\leq s}\enspace,$$

and we apply a union bound over all $s\in \ac{1,\ldots, 2n}$. To do so, we shall use again Lemma \ref{lem:numberpartitions} and we get, uniformly over all $G$ such that $B\in\mathcal{B}_s$, with probability at least $1-\frac{1}{2n^3}$, 

\begin{equation}\label{eq:signalbernstein2}
\sum_{a,j\in I^+}\underset{b,j\in I^-}{\sum_{b}}|B_{ab}-B^*_{ab}|M_{bj}|X_{aj}X_{bj}|\lesssim \rho\delta_B\Delta^2+ t\gamma\delta_B\pa{\gamma+\log(K)+\log(\frac{en}{\delta_B})}\enspace.
\end{equation}

With an union bound over $s\in 1,\ldots, 2n$, we conclude that \eqref{eq:signalbernstein2} is valid for all partitions $G$ that are $\gamma$-balanced with probability at least $1-\frac{1}{n^2}$. This concludes the proof of the lemma. 
\end{proof}

\begin{proof}
[Proof of Lemma \ref{lem:noiseofbernstein1}]
We seek to analyse the random  term $\rho\sum_{a,j\in I^+}\underset{b,j\in I^-}{\sum_{b}}(B_{ab}-B^*_{ab})M_{bj}X_{aj}X_{bj}$. Again, we apply Bernstein inequality, and we get that, with probability at least $1-e^{-x}$, $$|\rho\sum_{a,j\in I^+}\underset{b,j\in I^-}{\sum_{b}}(B_{ab}-B^*_{ab})(M_{bj}-\rho)X_{aj}X_{bj}|\lesssim x\rho t+\rho \sqrt{\rho t\gamma \delta_B \Delta^2}\lesssim \frac{1}{a}\rho^2\delta_B\Delta^2+ x\rho t\gamma(1+a)\enspace, $$ this being valid for all $a>0$. Applying an union bound over all $G$ such that $B=B(G)\in\mathcal{B}_s$, we get that, with probability at least $1-\frac{1}{2n^3}$, uniformly over $B\in\mathcal{B}_s$, 

$$|\rho\sum_{a,j\in I^+}\underset{b,j\in I^-}{\sum_{b}}(B_{ab}-B^*_{ab})(M_{bj}-\rho)X_{aj}X_{bj}|\lesssim \inf_{a>0}\frac{1}{a}\rho^2\delta_B\Delta^2+ \rho t(1+a)\gamma\delta_B\pa{\gamma+\log(K)+\log\pa{\frac{en}{\delta_B}}}\enspace. $$

We conclude the proof of the lemma by applying an union bound over $s\in \ac{1,\ldots, 2n}$.

\end{proof}

\begin{proof}[Proof of Lemma \ref{lem:diagonaltermsignal}]
    For any $\gamma$-balanced partition $G$, we have $\sum_{a}(B_{aa}-B^*_{aa})\|\mu_{a}\|^2\lesssim \Delta^2\sum_a |B_{aa}-B^*_{aa}|$. We now upper-bound $\sum_a |B_{aa}-B^*_{aa}|$ with respect to $\delta_B$. Coming back to the proof of Lemma \ref{lem:erreur2}, we know that we can find a labelling $G=G_1,\ldots, G_K$ such that $$\delta_B\geq \frac{1}{4+4\gamma}\sum_{k\in[K]}|G_k\Delta G^*_k|\enspace.$$

    It is thus sufficient to prove that, for all $\gamma$-balanced partition $G$, we have $$\sum_a |B_{aa}-B^*_{aa}|\lesssim \frac{\gamma K}{n}\sum_k |G_k\Delta G^*_k|\enspace.$$

    Let us consider some $\gamma$-balanced partition $G$. First, we remark that $\sum_{k\neq l}\sum_{a\in G_k^*\cap G_l}|B_{aa}-B^*_{aa}|\lesssim \frac{\gamma K}{n}\sum_{k\neq l}\sum_{a\in G_k^*\cap G_l}\lesssim \frac{\gamma K}{n}\sum_k |G_k\Delta G^*_k|. $ It rempains to deal with \[\sum_k \sum_{a\in G_k\cap G^*_k}|B_{aa}-B^*_{aa}|=\sum_k |G_k\cap G^*_k||\frac{1}{|G_k|}-\frac{1}{|G_k^*|}|\quad.\]
    
    And, for all $k\in[K]$, we have 
    
    \begin{align*}
        |G_k\cap G^*_k||\frac{1}{|G_k|}-\frac{1}{|G_k^*|}|=&|G_k\cap G^*_k||\frac{1}{|G_k\cap G^*_k|+|G_k\setminus G_k^*|}-\frac{1}{|G_k\cap G^*_k|+|G^*_k\setminus G_k|}|\\
        =& |\frac{1}{1+\frac{|G_k\setminus G_k^*|}{|G_k\cap G^*_k|}}-\frac{1}{1+\frac{|G^*_k\setminus G_k|}{|G_k\cap G^*_k|}}|\\
        =& |\frac{1}{1+\frac{|G_k\setminus G_k^*|}{|G_k\cap G^*_k|}}-1+1-\frac{1}{1+\frac{|G^*_k\setminus G_k|}{|G_k\cap G^*_k|}}|\\
        \lesssim& \frac{|G_k\setminus G_k^*|}{|G_k\cap G^*_k|}+\frac{|G_k^*\setminus G_k|}{|G_k\cap G^*_k|}\\
        =&\frac{1}{|G_k\cap G^*_k|}| |G_k\Delta G_k^*|\enspace.
    \end{align*}

    Thus, if $|G_k\cap G_k^*|\geq \frac{n}{2\gamma K}$, we directly have $|G_k\cap G^*_k||\frac{1}{|G_k|}-\frac{1}{|G_k^*|}|\lesssim \frac{\gamma K}{n}|G_k\Delta G_k^*|$. On the other hand, if $|G_k\cap G_k^*|\leq \frac{n}{2\gamma K}$, we can use the fact that $|G_k\Delta G_k^*|\gtrsim \frac{ n}{\gamma K}$ and that $|G_k\cap G^*_k||\frac{1}{|G_k|}-\frac{1}{|G_k^*|}|\lesssim \frac{n}{2\gamma K}\frac{\gamma K}{n}\lesssim 1$, and we end up with $|G_k\cap G^*_k||\frac{1}{|G_k|}-\frac{1}{|G_k^*|}|\lesssim \frac{\gamma K}{n}|G_k\Delta G_k^*|$. In both cases, we have the sought inequality $|G_k\cap G^*_k||\frac{1}{|G_k|}-\frac{1}{|G_k^*|}|\lesssim \frac{\gamma K}{n}|G_k\Delta G_k^*|$. This concludes the proof of the lemma.

\end{proof}

\subsubsection{Analysis of the quadratic noise term: Proof of Lemma \ref{lem:quadratic}.}

In this section, we shall upper-bound uniformly over all admissible $B$ the quadratic noise term $$W_{quadratic}(B):=\sum_{j}\sum_{a,b\in [n]}M_{aj}M_{bj}q_{aj}(1-q_{bj})(B_{ab}-B^*_{ab})E_{aj}E_{bj}\enspace.$$

Conditionally over $M$ and $q$, $W_{quadratic}(B)$ is a quadratic form of the independent random variables $\pa{E_{aj}}_{aj\in n\times p}$, and we shall use Hanson-Wright inequality to upper-bound it.

Let us define $D_{M,q}$ the matrix $\pa{D_{M,q}}_{aj, bj}= M_{aj}M_{bj}q_{aj}(1-q_{bj})(B_{ab}-B^*_{ab})$. From Hanson-Wright inequality, we get that, with probability at least $1-e^{-x}$, $$|W_{quadratic}(B)|\lesssim x\|D_{M,q}\|_{op}+\sqrt{x\|D_{M,q}\|_F^2}\enspace.$$

And, considering an union bound over all $B\in\mathcal{B}_s$ and then over all $s\in \ac{1,\ldots, 2n}$, we get that, with probability at least $1-\frac{1}{n^2}$, for all $B\in \mathcal{B}$, $$|W_{quadratic}(B)|\lesssim \delta_B (\gamma+\log(K)+\log(\frac{en}{\delta_B}))\|D_{M,q}\|_{op}+\sqrt{(\gamma+\log(K)+\log(\frac{en}{\delta_B}))\delta_B\|D_{M,q}\|_F^2}\enspace.$$

It remains to upper-bound $\|D_{M,q}\|_{op}$ and $\|D_{M,q}\|_F^2$. We have $\|D_{M,q}\|_{op}\leq \max_{a,j}\underset{b,j}{\sum_b}|B_{ab}-B^*_{ab}|M_{bj}\leq \eta(G)+\eta(G^*)$.

Let us deal with $$\|D_{M,q}\|_F^2= \sum_{a,j\in I^+}\underset{b,j\in I^-}{\sum_b}(B_{ab}-B^*_{ab})^2 M_{aj}M_{bj}\lesssim \frac{\gamma K}{n}\sum_{a,j\in I^+}\underset{b,j\in I^-}{\sum_b}|B_{ab}-B^*_{ab}|M_{aj}M_{bj}\enspace.$$

We shall now control a qualdratic form of Bernoulli variables. Let us first condition over $\pa{M_{bj}}_{b,j\in I^-}$. From Bernstein inequality, we get that, with probability at least $1-e^{-x}$, 
\begin{align*}
    \sum_{a,j\in I^+}\underset{b,j\in I^-}{\sum_b}|B_{ab}-B^*_{ab}|M_{aj}M_{bj}\lesssim& x\pa{\eta(G)+\eta(G^*)}+\sqrt{x\rho \pa{\eta(G)+\eta(G^*)}\sum_{a,j\in I^+}\underset{b,j\in I^-}{\sum_b}|B_{ab}-B^*_{ab}|M_{bj}}+\\
    &+\rho \sum_{a,j\in I^+}\underset{b,j\in I^-}{\sum_b}|B_{ab}-B^*_{ab}|M_{bj}\\
    \lesssim& x\pa{\eta(G)+\eta(G^*)}+ \rho \sum_{a,j\in I^+}\underset{b,j\in I^-}{\sum_b}|B_{ab}-B^*_{ab}|M_{bj}\enspace.
\end{align*}

Applying an union bound over all $B\in\mathcal{B}_s$ and then over all $s\in \ac{1,\ldots, 2n}$, we get that, with probability at least $1-\frac{1}{n^2}$, conditionally over $\ac{M_{bj}}_{b,j\in I^-}$, for all $B\in \mathcal{B}$, 

$$\sum_{a,j\in I^+}\underset{b,j\in I^-}{\sum_b}|B_{ab}-B^*_{ab}|M_{aj}M_{bj}\lesssim \pa{\eta(G)+\eta(G^*)}\pa{\gamma+\log(K)+\log\pa{\frac{en}{\delta_B}}}\delta_B+\rho\sum_{a,j\in I^+}\underset{b,j\in I^-}{\sum_b}|B_{ab}-B^*_{ab}|M_{bj}\enspace.$$

It remains to upper-bound $\sum_{a,j\in I^+}\underset{b,j\in I^-}{\sum_b}|B_{ab}-B^*_{ab}|M_{bj}$ with high probability and uniformly for all $\gamma$-balanced partition $G$. Again, we use Bernstein Inequality and we get that, with probability at least $1-e^{-x}$, 

\begin{align*}
    \sum_{a,j\in I^+}\underset{b,j\in I^-}{\sum_b}|B_{ab}-B^*_{ab}|M_{bj}\lesssim& x+\sqrt{\rho \gamma x p\delta_B}+\\
    &+\rho\sum_{a,j\in I^+}\underset{b,j\in I^-}{\sum_b}|B_{ab}-B^*_{ab}|\\
    \lesssim& x+\rho\gamma p\delta_B\enspace.
\end{align*}

Thus, we get that, uniformly over all $\gamma$-balanced partitions, with probability larger than $1-\frac{1}{n^2}$, we have $$\rho\frac{\gamma K}{n} \sum_{a,j\in I^+}\underset{b,j\in I^-}{\sum_b}|B_{ab}-B^*_{ab}|M_{bj}\lesssim \rho^2\frac{p\gamma^2 K}{n}\delta_B+\frac{\gamma K}{n}\rho\pa{\gamma+\log(K)+\log\pa{\frac{en}{\delta_B}}}\delta\enspace.$$

We deduce that, with probability at least $1-\frac{c}{n^2}$, for all $B\in \mathcal{B}$,

\begin{align*}
    \|D_{M,q}\|_F^2\lesssim& \frac{\gamma K}{n}\pa{\eta(G)+\eta(G^*)}\pa{\gamma+\log(K)+\log\pa{\frac{en}{\delta_B}}}\delta_B+\\
    &+\rho^2\frac{p\gamma^2 K}{n}\delta_B+\frac{\gamma K}{n}\rho\pa{\gamma+\log(K)+\log\pa{\frac{en}{\delta_B}}}\delta_B\enspace.
\end{align*}

And so, with probability at least $1-\frac{c}{n^2}$, for all $\gamma$-balanced partition, we have 

\begin{align*}
|W_{quadratic}(B)|\lesssim& \delta_B (\gamma+\log(K)+\log(\frac{en}{\delta_B}))\pa{\eta(G)+\eta(G^*)}+\\
&+\delta_B\pa{\gamma+\log(K)+\log\pa{\frac{en}{\delta_B}}}\pa{\sqrt{\rho\frac{\gamma K}{n}}+\sqrt{\frac{\gamma K}{n}\pa{\eta(G)+\eta(G^*)}}}\\
&+\rho\delta_B\sqrt{\frac{p\gamma^2 K}{n}\pa{\gamma+\log(K)+\log\pa{\frac{en}{\delta_B}}}}\enspace,
\end{align*}

which concludes the proof of the lemma.

\subsubsection{Analysis of the crossed noise term: Proof of Lemma \ref{lem:cross}.}

In this section, we shall upper-bound for all $\gamma$-balanced partition $G$ the crossed noise term $$W_{cross}(G):=\sum_{j}\sum_{a,b\in [n]}M_{aj}M_{bj}q_{aj}(1-q_{bj})(B_{ab}-B^*_{ab})(E_{aj}X_{bj}+E_{bj}X_{aj})\enspace.$$

By symmetry, it is sufficient to upper-bound the term $$Z=\sum_{j}\sum_{a,b\in [n]}M_{aj}M_{bj}q_{aj}(1-q_{bj})(B_{ab}-B^*_{ab})E_{aj}X_{bj}\enspace.$$

Conditionally over $M$ and $q$, $Z$ is a gaussian vector of mean zero and of variance

\begin{align*}
    \mathbb{V}\cro{Z}=:&\sum_{a,j\in I^+}M_{aj}\pa{\underset{b,j\in I^-}{\sum_b}M_{bj}(B_{ab}-B^*_{ab})X_{bj}}^2\\
    \leq& \sum_{a,j\in I^+}M_{aj}\pa{\underset{b,j\in I^-}{\sum_b}M_{bj}|B_{ab}-B^*_{ab}||X_{bj}|}^2\\
    \lesssim&\pa{\eta(G)+\eta(G^*)}\sum_{a,j\in I^+}\underset{b,j\in I^-}{\sum_b}M_{aj}M_{bj}|B_{ab}-B^*_{ab}|X_{bj}^2\enspace,
\end{align*}

where the last inequality comes from Jensen Inequality together with the fact that, for all $a,j\in I^+$, $\underset{b,j\in I^-}{\sum_b}M_{bj}|B_{ab}-B^*_{ab}|\leq \eta(G)+\eta(G^*)$.

\begin{lem}\label{lem:variancecross}
    There exists a numerical constants $c,c'>0$ such that the following holds with probability at least $1-\frac{c}{n^2}$. For all $\gamma$-balanced partition $G$, we have $$\mathbb{V}\cro{Z}\lesssim \pa{\eta(G)+\eta(G^*)}\delta_B\cro{\rho^2\Delta^2\gamma+\pa{\rho+\eta(G)+\eta(G^*)} t \pa{\gamma+\log(K)+\log\pa{\frac{en}{\delta_B}}}}\enspace.$$
\end{lem}

We deduce that, conditionally over $M$ and $q$ such that the event of high probability of Lemma \ref{lem:variancecross} holds, with probability at least $1-e^{-x}$, we have $$|Z|\lesssim \sqrt{x\pa{\eta(G)+\eta(G^*)}\delta_B}\sqrt{\rho^2\Delta^2\gamma+\pa{\rho+\eta(G)+\eta(G^*)} t \pa{\gamma+\log(K)+\log\pa{\frac{en}{\delta_B}}}}\enspace.$$

And so, with probability at least $1-\frac{c}{n^2}$ for some numerical constant $c>0$, for all $\gamma$-balanced partition $G$, we have

\begin{align*}
    |Z|\lesssim &\delta_B\sqrt{\gamma\pa{\eta(G)+\eta(G^*)}\pa{\gamma+\log(K)+\log\pa{\frac{en}{\delta_B}}}}\\
    &\times\sqrt{\rho^2\Delta^2+\pa{\rho+\eta(G)+\eta(G^*)} t \pa{\gamma+\log(K)+\log\pa{\frac{en}{\delta_B}}}}\enspace.
\end{align*}

This concludes the proof of the lemma.

\begin{proof}[Proof of Lemma \ref{lem:variancecross}]

We shall now control with high probability the quadratic form in $M$ $$\sum_{a,j\in I^+}\underset{b,j\in I^-}{\sum_b}M_{aj}M_{bj}|B_{ab}-B^*_{ab}|X_{bj}^2\enspace.$$ To do so, we shall condition over $\pa{M_{bj}}_{b,j\in I^-}$ and we shall use Bernstein inequality. We get that, with probability at least $1-e^{-x}$,
\begin{align*}
    \sum_{a,j\in I^+}\underset{b,j\in I^-}{\sum_b}M_{aj}M_{bj}|B_{ab}-B^*_{ab}|X_{bj}^2\lesssim& \rho \sum_{a,j\in I^+}\underset{b,j\in I^-}{\sum_b}M_{bj}|B_{ab}-B^*_{ab}|X_{bj}^2\\
    &+xt\pa{\eta\pa{G}+\eta(G^*)}+\\
    &+\sqrt{\rho xt\pa{\eta(G)+\eta(G^*)}\sum_{a,j\in I^+}\underset{b,j\in I^-}{\sum_b}M_{bj}|B_{ab}-B^*_{ab}|X_{bj}^2}\\
    \lesssim& \rho \sum_{a,j\in I^+}\underset{b,j\in I^-}{\sum_b}M_{bj}|B_{ab}-B^*_{ab}|X_{bj}^2+xt\pa{\eta(G)+\eta(G^*)}\enspace.
\end{align*}

And so, with probability at least $1-\frac{1}{n^2}$, uniformly over all $\gamma$-balanced partitions, we have, conditionally over $\pa{M_{bj}}_{b,j\in I^-}$,

$$\mathbb{V}\cro{Z}\lesssim \rho \pa{\eta(G)+\eta(G^*)} \sum_{a,j\in I^+}\underset{b,j\in I^-}{\sum_b}M_{bj}|B_{ab}-B^*_{ab}|X_{bj}^2+t\pa{\eta(G)+\eta(G^*)}^2\delta_B\pa{\gamma+\log(K)+\log\pa{\frac{en}{\delta_B}}}\enspace.$$

Let us now control with high probability the term $\sum_{a,j\in I^+}\underset{b,j\in I^-}{\sum_b}M_{bj}|B_{ab}-B^*_{ab}|X_{bj}^2$. We shall again use Bernstein inequality and we get that, with probability at least $1-e^{-x}$, for a fixed $\gamma$-balanced partition $G$, \begin{align*}
    \sum_{a,j\in I^+}\underset{b,j\in I^-}{\sum_b}M_{bj}|B_{ab}-B^*_{ab}|X_{bj}^2\lesssim& \rho \sum_{a,j\in I^+}\underset{b,j\in I^-}{\sum_b}|B_{ab}-B^*_{ab}|X_{bj}^2+xt \enspace,
\end{align*}

and so, with probability at least $1-\frac{1}{n^2}$, uniformly over all $\gamma$-balanced partitions, we have

$$ \sum_{a,j\in I^+}\underset{b,j\in I^-}{\sum_b}M_{bj}|B_{ab}-B^*_{ab}|X_{bj}^2\lesssim \rho \sum_{a,j\in I^+}\underset{b,j\in I^-}{\sum_b}|B_{ab}-B^*_{ab}|X_{bj}^2+t\delta_B\pa{\gamma+\log(K)+\log\pa{\frac{en}{\delta_B}}}\enspace.$$
And, since for all $a\in [n]$, we have by Hypothesis \ref{ass:separation}, $\|X_{a}\|^2\lesssim \Delta^2$, we have
$ \sum_{a,j\in I^+}\underset{b,j\in I^-}{\sum_b}|B_{ab}-B^*_{ab}|X_{bj}^2\lesssim \Delta^2 |B-B^*|_1\lesssim \gamma\Delta^2\delta_B.$ Thus, we arrive at $$ \sum_{a,j\in I^+}\underset{b,j\in I^-}{\sum_b}M_{bj}|B_{ab}-B^*_{ab}|X_{bj}^2\lesssim \rho \Delta^2\delta_B\gamma+t\delta_B\pa{\gamma+\log(K)+\log\pa{\frac{en}{\delta_B}}}\enspace.$$
We conclude that, with probability at least $1-\frac{c}{n^2}$, for all $\gamma$-balanced partitions, we have

$$\mathbb{V}\cro{Z}\lesssim \pa{\eta(G)+\eta(G^*)}\delta_B\cro{\rho^2\Delta^2\gamma+\pa{\rho+\eta(G)+\eta(G^*)} t \pa{\gamma+\log(K)+\log\pa{\frac{en}{\delta_B}}}}\enspace.$$

This concludes the proof of the lemma.

\end{proof}

\subsection{Proof of Theorem \ref{thm:ITlowerseparation}}\label{prf:ITlowerseparation}

In this whole section, as well as in the next section for the proof of Theorem \ref{thm:ITlowerrho}, we will use the following lemma, which is a variant of Fano's lemma. We refer to \cite{HDS2} or to \cite{Even24} for a proof of this lemma.

\begin{lem}\label{lem:Fano}
    For any partition $G^{(0)}\in \mathcal{G}^\gamma_K$ and any subset $S\subset \mathcal{G}_K$, we have $$\inf_{\hat{G}:\R^{n\times p}\to \mathcal{G}_K}\frac{2}{|S|}\sum_{G\in S}\E_G\cro{err(G,\hat{G})}\geq \min_{G\neq G'\in S}err(G,G')\pa{1-\frac{1+\frac{1}{|S|}\sum_{G\in S}KL\pa{\P_G,\P_{G^{(O)}}}}{\log|S|}}\enspace.$$
\end{lem}

We consider $\bar{G}$ the partition of $[n]$ defined by: $i\in \bar{G}_k$ if and only if $i\equiv k\,[K]$. We now rewrite Lemma 21 of \cite{Even24}. We remark that, when $n\geq 2K$, we have $\bar{G}\in\mathcal{G}_K^{3/2}$.

\begin{lem}[\cite{Even24}]\label{lem:choicepartitions}
    We suppose that $n\geq 2K$ and $K\geq K_0$ with $K_0$ a large enough constant. Then, there exists a subset $S\in\mathcal{G}_{K}^{3/2}$ satisfying;\begin{enumerate}
        \item There exsists a numerical constant $c$ such that $\log|S|\geq cn\log(K)$;
        \item There exists a numerical constant $a>0$ such that, for all $G,G'\in S$, $err(G,G')\geq a$;
        \item For all $k\in [K]$ and $G\in S$, $|G_k|=|\bar{G}_k|$.
    \end{enumerate}
\end{lem}

We will apply Lemma \ref{lem:Fano} to the set of partitions specified in Lemma \ref{lem:choicepartitions}. 

\begin{lem}\label{lem:computeKL}
    There exists a numerical constant $c>0$ such that the following holds. For all $G\in S$, we have $$KL\cro{\P_G, \P_{\bar{G}}}\leq \min\pa{\frac{\rho\lambda^2 pn}{2}, \frac{\lambda^4\rho^2 p n^2}{K}}\enspace.$$
\end{lem}

\paragraph{Impossibitlity when $\rho p\lambda^2\lesssim \log(K)$.} Lemma \ref{lem:computeKL} implies that, for all $G\in S$, we have $KL\cro{\P_G, \P_{\hat{G}}}\leq \frac{\rho\lambda^2 pn}{2}$. Combining this with Lemma \ref{lem:Fano} and Lemma \ref{lem:computeKL}, we arrive at 
$$\inf_{\hat{G}:\R^{n\times p}\to \mathcal{G}_K}\frac{2}{|S|}\sum_{G\in S}\E_G\cro{err(G,\hat{G})}\geq a \pa{1-\frac{1+\frac{\rho\lambda^2 pn}{2}}{cn\log(K)}}\enspace,$$

If $\rho p\lambda^2\leq c' \log(K)$ with $c'$ a numerical constant taken sufficiently small, and if $K\geq K_0$ with $K_0$ large enough, we have 
$$\inf_{\hat{G}:\R^{n\times p}\to \mathcal{G}_K}\frac{2}{|S|}\sum_{G\in S}\E_G\cro{err(G,\hat{G})}\geq \frac{a}{2}\enspace. $$
Since $S\subset \mathcal{G}_K^{3/2}$ this concludes the proof of the theorem in the regime $\rho p\lambda^2\leq c'\log(K)$.

\paragraph{Impossibility when $\rho^2\lambda^4 p\frac{K}{n}\lesssim \log(K)$.} 

We know from Lemma \ref{lem:computeKL} that for all $G\in S$, $KL\cro{\P_G, \P_{\hat{G}}}\leq \frac{\lambda^4\rho^2 pn^2}{K}.$
Combining this with Lemma \ref{lem:Fano}, we arrive at 

$$\inf_{\hat{G}:\R^{n\times p}\to \mathcal{G}_K}\frac{2}{|S|}\sum_{G\in S}\E_G\cro{err(G,\hat{G})}\geq a \pa{1-\frac{1+\frac{\lambda^4 p\rho^2 n^2}{K}}{cn\log(K)}}\enspace,$$

with $c$ some numerical constant.

We recall that we suppose that $\rho^2\frac{pn}{K}\leq c'\log(K)$ for some numerical constant $c'$ chosen small enough and $K\geq K_0$ with $K_0$ chosen large enough. Then 

$$\inf_{\hat{G}:\R^{n\times p}\to \mathcal{G}_K}\frac{2}{|S|}\sum_{G\in S}\E_G\cro{err(G,\hat{G})}\geq \frac{a}{2}\enspace.$$
We conclude the proof of the theorem with $S\subset \mathcal{G}_K^{3/2}$.

\subsubsection{Proof of Lemma \ref{lem:computeKL}}\label{prf:computeKL}

In the following, we denote $\P_0$ the law of a matrix $Y\in \R^{n\times p}$ with i.i.d entries $Y_{ij}\sim \rho\mathcal{N}\pa{0,1}+\pa{1-\rho}\delta_0$. For $G\in S$, we shall compute 

\begin{equation}\label{def:KL}
KL\cro{\P_G,\P_{\bar{G}}}=\E_G\cro{\log\pa{\frac{d\P_G}{d\P_{\bar{G}}}}}\enspace.
\end{equation}

We shall first compute, for $Y\in\R^{n\times p}$, the term $$\frac{d\P_G}{d\P_{\bar{G}}}(Y)=\frac{d\P_G(Y)}{d\P_0(Y)} \pa{\frac{d\P_{\bar{G}}(Y)}{d\P_0(Y)}}^{-1}\enspace.$$

Let us compute the first term 

\begin{align*}
    \frac{d\P_G(Y)}{d\P_0(Y)}=&\E\cro{\prod_{k\in[K]}\prod_{i\in G_k}\pa{\sum_{j\in [p]}\1\ac{Y_{ij}\neq 0}\exp\pa{-\frac{1}{2}(Y_{ij}-\mu_{kj})^2+\frac{1}{2}Y_{ij}^2}+\1\ac{Y_{ij}=0}}}\\
    =&\E\cro{\prod_{k\in[K]}\prod_{i\in G_k}\prod_{j\in[p]}\pa{\1\ac{Y_{ij}\neq 0}\exp\pa{-\frac{1}{2}\mu_{kj}^2+Y_{ij}\mu_{kj}}+\1\ac{Y_{ij}=0}}}\\
    =&\prod_{k\in[K]}\prod_{j\in [p]}\E\cro{\exp\pa{-\frac{1}{2}|G_k\cap M_{:j}|\mu_{kj}^2+\sum_{i\in G_k}Y_{ij}\mu_{kj}}}\enspace,
\end{align*}
where we write $G_k\cap M_{:j}$ the set of $ij$'s such that $i\in G_k$ and $M_{ij}=1$. We recall that the $\mu_{kj}$'s are i.i.d and $\mathcal{N}\pa{0,\lambda^2}$. Thus, we end up with 

\begin{align*}
    \frac{d\P_G(Y)}{d\P_0(Y)}=\prod_{k\in [K]}\prod_{j\in [p]}&\frac{1}{\sqrt{2\pi}}\int_{\R}\exp\pa{-(1+\lambda^2|G_k\cap M_{:j}|)\frac{x^2}{2}+\lambda x \sum_{i\in G_k}Y_{ij}}dx\\
    =\prod_{k\in [K]}\prod_{j\in [p]}&\frac{1}{\sqrt{2\pi}}\int_{\R}\exp\pa{-\frac{1+\lambda^2|G_k\cap M_{:j}|}{2}\pa{x-\frac{\sum_{i\in G_k}Y_{ij}\lambda}{1+\lambda^2|G_k\cap M_{:j}|}}^2}\times \\
    &\times \exp\pa{\frac{\pa{\sum_{i\in G_k}Y_{ij}}^2\lambda^2}{2+2\lambda^2|G_k\cap M_{:j}|}}\\
    =\prod_{k\in [K]}\prod_{j\in [p]}&\sqrt{\frac{1}{1+\lambda^2|G_k\cap M_{:j}|}} \exp\pa{\frac{\pa{\sum_{i\in G_k}Y_{ij}}^2\lambda^2}{2+2\lambda^2|G_k\cap M_{:j}|}}\enspace.
\end{align*}

Similarly, 

$$\frac{d\P_{\bar{G}}(Y)}{d\P_0(Y)}=\prod_{k\in [K]}\prod_{j\in [p]}\sqrt{\frac{1}{1+\lambda^2|\bar{G}_k\cap M_{:j}|}} \exp\pa{\frac{\pa{\sum_{i\in \bar{G}_k}Y_{ij}}^2\lambda^2}{2+2\lambda^2|\bar{G}_k\cap M_{:j}|}}\enspace.$$

Plugging these two inequalities in \eqref{def:KL} leads to 

\begin{align*}
    KL\cro{\P_G,\P_{\bar{G}}}=&\sum_{k\in [K]}\sum_{j\in[p]}\frac{1}{2}\cro{\E_{G}\cro{\log\pa{1+\lambda^2|G_k\cap M_{:j}|}}-\E_{G}\cro{\log\pa{1+\lambda^2|\bar{G}_k\cap M_{:j}|}}}\\
    &+\sum_{k\in [K]}\sum_{j\in[p]}\E_G\cro{\frac{\pa{\sum_{i\in G_k}Y_{ij}}^2\lambda^2}{2+2\lambda^2|G_k\cap M_{:j}|}}-\E_G\cro{\frac{\pa{\sum_{i\in \bar{G}_k}Y_{ij}}^2\lambda^2}{2+2\lambda^2|\bar{G}_k\cap M_{:j}|}}\enspace.
\end{align*}
 First, we remark that, under $\P_{G}$, for all $k,j$, both $|G_k\cap M_{:j}|$ and $|\bar{G}_k\cap M_{:j}|$ have the same law (since $|G_k|=|\bar{G}_k|$). Hence, $\frac{1}{2}\cro{\log\pa{\E_{G}\cro{1+\lambda^2|G_k\cap M_{:j}|}}-\E_{G}\cro{\log\pa{1+\lambda^2|\bar{G}_k\cap M_{:j}|}}}=0$ and 
\begin{equation}\label{eq:KL}
    KL\cro{\P_G,\P_{\bar{G}}}=\sum_{k\in [K]}\sum_{j\in[p]}\E_G\cro{\frac{\pa{\sum_{i\in G_k}Y_{ij}}^2\lambda^2}{2+2\lambda^2|G_k\cap M_{:j}|}}-\E_G\cro{\frac{\pa{\sum_{i\in \bar{G}_k}Y_{ij}}^2\lambda^2}{2+2\lambda^2|\bar{G}_k\cap M_{:j}|}}\enspace.
\end{equation}

Let us fix $k,j\in [n]\times [p]$ and let us first compute $\E_G\cro{\frac{\pa{\sum_{i\in G_k}Y_{ij}}^2\lambda^2}{2+2\lambda^2|G_k\cap M_{:j}|}}$. We recall that, under $\P_{G}$, conditionally on $Y_{ij}\neq 0$, $Y_{ij}=\mu_{kj}+E_{ij}$, with the $E_{ij}'s$ being i.i.d. Hence, conditionally on $M$, $\sum_{i\in G_k}Y_{ij}$ is a Gaussian of mean $0$ and of variance $$|G_k\cap M_{:j}|\pa{1+\lambda^2}+|G_k\cap M_{:j}|\pa{|G_k\cap M_{:j}|-1}\lambda^2=|G_k\cap M_{:j}|^2\lambda^2+|G_k\cap M_{:j}|\enspace.$$ Thus, we have 

$$\E_G\cro{\frac{\pa{\sum_{i\in G_k}Y_{ij}}^2\lambda^2}{2+2\lambda^2|G_k\cap M_{:j}|}}=\frac{\lambda^2}{2}\E\cro{|G_k\cap M_{:j}|}=\frac{\lambda^2}{2}\rho|G_k|\enspace,$$

and 
\begin{equation}\label{eq:KLn1}
    \sum_{k}\sum_j E_G\cro{\frac{\pa{\sum_{i\in G_k}Y_{ij}}^2\lambda^2}{2+2\lambda^2|G_k\cap M_{:j}|}}=\frac{\rho \lambda^2 pn}{2}
\end{equation}

Now, let us lower-bound $\E_G\cro{\frac{\pa{\sum_{i\in \bar{G}_k}Y_{ij}}^2\lambda^2}{2+2\lambda^2|\bar{G}_k\cap M_{:j}|}}$. Conditionally on $M$, under the law $\P_G$, $\sum_{i\in \bar{G}_k}Y_{ij}$ is a Gaussian of variance $$|\bar{G}_k\cap M_{:j}|+\lambda^2\sum_{l\in[K]}|\bar{G}_k\cap G_l\cap M_{:j}|^2\enspace, $$ 

and so 
\begin{align*}
\E_G\cro{\frac{\pa{\sum_{i\in \bar{G}_k}Y_{ij}}^2\lambda^2}{2+2\lambda^2|\bar{G}_k\cap M_{:j}|}}=& \E\cro{\frac{\lambda^2|\bar{G}_k\cap M_{:j}|+\lambda^4\sum_{l\in[K]}|\bar{G}_k\cap G_l\cap M_{:j}|^2}{2+2\lambda^2|\bar{G}_k\cap M_{:j}|}}\\
\geq& \frac{\lambda^2}{2}\E\cro{|\bar{G}_k\cap M_{:j}|}-\frac{\lambda^4}{2}\E\cro{\frac{|\bar{G}_k\cap M_{:j}|^2-\sum_l |\bar{G}_k\cap G_l\cap M_{:j}|^2}{1+\lambda^2|\bar{G}_k\cap M_{:j}|}}\\
\geq& \frac{\lambda^2\rho |\bar{G}_k|}{2}-\frac{\lambda^4}{2}\E\cro{|\bar{G}_k\cap M_{:j}|^2-\sum_l |\bar{G}_k\cap G_l\cap M_{:j}|^2}\enspace. 
\end{align*}

We know that $|\bar{G}_k\cap M_{:j}|$ is a binomial of parameters $|\bar{G}_k|$ and $\rho$. Hence, its second moment is $$\E\cro{|\bar{G}_k\cap M_{:j}|^2}=|\bar{G}_k|\rho\pa{1-\rho}+|\bar{G}_k|^2\rho^2\enspace.$$
Moreover, for all $l\in[K]$, $|\bar{G}_k\cap G_l\cap M_{:j}|$ is a binomial of parameters $|\bar{G}_k\cap G_l|$. Thus, its second moment is $$\E\cro{|\bar{G}_k\cap G_l\cap M_{:j}|^2}=|\bar{G}_k\cap G_l|\rho(1-\rho)+|\bar{G}_k\cap G_l|^2\rho^2\geq |\bar{G}_k\cap G_l|\rho(1-\rho)\enspace.$$

We deduce $$\E\cro{|\bar{G}_k\cap M_{:j}|^2-\sum_l |\bar{G}_k\cap G_l\cap M_{:j}|^2}\leq |\bar{G}_k|^2 \rho^2\enspace,$$

and thus $$\E_G\cro{\frac{\pa{\sum_{i\in \bar{G}_k}Y_{ij}}^2\lambda^2}{2+2\lambda^2|\bar{G}_k\cap M_{:j}|}}\geq \frac{\lambda^2\rho|\bar{G}_k|}{2}-\frac{\lambda^4\rho^2 |\bar{G}_k|^2}{2}\enspace.$$

Then, coming back to \eqref{eq:KL} we arrive at

$$KL\cro{\P_G,\P_{\bar{G}}}\leq \frac{\lambda^4\rho^2p}{2}\sum_{k\in[K]}|\bar{G}_k|^2\leq \lambda^4\rho^2p\frac{n^2}{K}\enspace,$$
where the last inequlaity comes from the fact that $|\bar{G}_k|\leq \frac{2n}{K}\, ,\quad \forall k\in[K]$. \eqref{eq:KLn1} additionaly implies $KL\cro{\P_G,\P_{\bar{G}}}\leq \frac{\rho\lambda^2 pn}{2}$. This concludes the proof of the lemma.

\subsection{Proof of Theorem \ref{thm:ITlowerrho}}\label{prf:ITlowerrho}

We divide the analysis in two cases; (i) a lower-bound when $\rho p\lesssim \log(K)$ (ii) a lower-bound when $\frac{\rho^2pn}{K}\lesssim \log(K)$. In the second analysis, we can suppose without loss of generality that $\rho p\geq  \log(K)$. In both cases,we rely on the following lemma, stated for example in the second section of \cite{yu1997assouad}. We rephrase it for the particular instance of clustering. Suppose that $\bar{G}$ is the partition defined by $i\in\bar{G}_k$ if and only if $i\equiv k\,[K]$. We index a family of partition $S=\ac{G_\tau,\,\tau\in\ac{-1,+1}^m}$ with $m=\lfloor\frac{n}{3}\rfloor$ and where $G^{\tau}$ is defined as follows. For $i\in [m]\cap \bar{G}_k$, if $\tau_i=-1$ then we assign $i\in G^\tau_{k}$ and if $\tau_i=+1$ we assign $i\in G^\tau_{k+1}$ with the convention $K+1=1$. If $i>m$ we assign $i\in G^\tau_{k}$ whenever $i\in\bar{G}_k$. For $\tau,\tau'\in \ac{-1,+1}^m$ we write $\tau\sim\tau'$ if and only if $\tau$ and $\tau'$ only differ on one coordinate. We define a distance on $S$ by $$d\pa{G^\tau, G^{\tau'}}=\sum_{i\in[m]}\1\ac{\tau_i\neq \tau_{i'}}\enspace.$$

\begin{lem}\label{lem:assouad}
    For any estimator $\hat{\tau}\pa{Y}\in\ac{-1,+1}^m$, we have $$\sup_{\tau\in\ac{-1,+1}^m}\E_{G^\tau}\cro{d\pa{G^{\hat{\tau}}, G^{\tau}}}\geq \frac{m}{2}\min\ac{1-TV\pa{\P_{G^\tau}, \P_{G^{\tau'}}}\,:\, \tau\sim \tau'}\enspace.$$
\end{lem}

We suppose that $n\geq cK$ with $c$ large enough such that for all $$2\leq |\bar{G}_k\cap[m]|\leq |\bar{G}_k\cap[m]|/2\quad \forall k\in[K]\enspace.$$
In particular, this implies both $S\subseteq \mathcal{G}_K^{3/2}$ and $m\geq \frac{n}{4}$. We remark that the distance $err(G,G')$ satisfies the triangular inequality on $\mathcal{G}_K$. We deduce from this that, for any estimator $\hat{G}\in \mathcal{G}_K$ ,

\begin{equation}\label{eq:assouadclustering}
\sup_{G\in\mathcal{G}^{\frac{3}{2}}_K}\E_G\cro{err\pa{\hat{G}, G}}\geq \frac{1}{4n}\sup_{\tau\in\ac{-1,1}^m}\E_{G^\tau}\cro{d\pa{G^{\hat{\tau}}, G^{\tau}}}\geq \frac{1}{32}\min\ac{1-TV\pa{\P_{G^\tau}, \P_{G^{\tau'}}}\,:\, \tau\sim \tau'}\enspace.
\end{equation}

\subsubsection{Lower-bound when $\rho p\lesssim \log(K)$}

This section is devoted to proving the next proposition.

\begin{prop}
    There exists numerical constants $c,c',C$ such that the following holds for all $\eps\geq 0$ when $p\geq C\eps\log(K)$. Suppose that $n\geq c'K$ and $\rho p\leq c\eps \log(K)$, then $$\inf_{\hat{G}:\R^{n\times p}\to \mathcal{G}_K}\sup_{G\in \mathcal{G}_K^{4}}\E_G\cro{err(\hat{G},G)}\geq \frac{1}{16K^\eps}\enspace.$$
\end{prop}

\begin{lem}\label{lem:nullityrows}
    There exist numerical constants $c,C$ such that the following holds. Suppose $\rho p\leq c\eps\log(K)$ and $p\geq C\eps\log(K)$, then, for any $\tau\sim \tau'$, we have $$TV\pa{\P_{G^\tau},\P_{G^{\tau'}}}\leq 1-\frac{2}{K^\eps}\enspace.$$ 
\end{lem}

From \eqref{eq:assouadclustering} and Lemma \ref{lem:nullityrows}, we deduce, for any estimator $\hat{G}\in\mathcal{G}$, 
    
\[
\sup_{G\in\mathcal{G}_K^{3/2}}\E_G\cro{err\pa{\hat{G},G}}\geq \frac{1}{16K^\eps}.
\]

\begin{proof}[Proof of Lemma \ref{lem:nullityrows}]
    We consider $i\in [m]$ and we compute \begin{align*}
        \P\cro{M_{i:}=0}=&\pa{1-\rho}^{p}\\
        =&\exp\pa{p\log(1-\rho)}\\
        \geq&\exp\pa{-p2\rho}\geq \frac{2}{K^\eps}\enspace,
    \end{align*}
    where the we use the fact that $\rho\leq c/C$ with $C$ large enough so that the approxiation $\log(1-\rho)\geq -2\rho$.

    Let us consider $\tau\sim \tau'$ and let us suppose that $\tau$ and $\tau'$ only differ on the $i$-th coordinate. A natural way of coupling $\P_{G^\tau}$ and $\P_{G^{\tau'}}$ is by considering the same randomly generated mask $M$, the same randomly generated noise matrix $E$ and the same randomly generated centers $\mu_1,\ldots,\mu_K$. We write $Y^{\tau}$ the observed matrix under the partition $G^\tau$ and $Y^{\tau'}$ the observed matrix under the partition $G^{\tau'}$. It is clear that $Y^{\tau}\sim\P_{G^\tau}$ and $Y^{\tau'}\sim\P_{G^{\tau'}}$. We remark that when $M_{i:}=0$, we have $Y^{\tau}=Y^{\tau'}$. We deduce $\P\cro{Y^{\tau}\neq Y^{\tau'}}\leq 1-\frac{2}{K^\eps}$ and thus $$TV\pa{\P_{G^\tau}, \P_{G^{\tau'}}}\leq 1-\frac{2}{K^\eps}\enspace.$$
\end{proof}

\subsubsection{Lower-bound when $\rho^2\frac{pn}{K}\lesssim \log(K)$}

This section is devoted to proving the next proposition.

\begin{prop}
    There exists numerical constants $c,c',C>0$ such that the following holds for all $\eps>0$. Suppose $n\geq cK$ and $p\geq C\log(K)$. Then, if $\rho^2\frac{pn}{K}<c\eps\log(K)$, we get $$\inf_{\hat{G}:\R^{n\times p}\to \mathcal{G}}\sup_{G\in\mathcal{G}_K^4}\E_P\cro{err(G,\hat{G})}\geq \frac{1}{16 K^\eps}\enspace. $$
\end{prop}

Without loss of generality, we suppose that $\rho p\geq c''\eps \log(K)$ for some numerical constant $c''$ that can be taken arbitrarly large. 

Again, we consider $\bar{G}$ the partition of $[n]$ by: $i\in \bar{G}_k$ if and only if $i\equiv k\,[K]$. We suppose that $n\geq CK$, with $C$ a sufficiently large numerical constant, so that $\bar{G}_k\in [\frac{9n}{10 K}+2, \frac{11n}{10 K}]$. As in the previous section, we will condition over the mask $M$ and we prove that the mask $M$ is sparse enough with high probability. We write, with the convention $K+1=1$, $$I^M=\bigcup_{k\in[K]}\ac{i\in \bar{G}_k, \quad s.t\, \sum_{i'\neq i\in \bar{G}_k\cup \bar{G}_{k+1}}\sum_j M_{ij}M_{i' j}=0}\enspace.$$

\begin{lem}\label{lem:nullityrowsgroups}
    There exists a numerical constants $c, C>0$ such that the following holds for all $\eps\geq 0$. If $\rho^2\frac{pn}{K}\leq c\eps \log(K)$ and $p\geq C\log(K)$, then $$TV\pa{\P_{G^\tau},\P_{G^{\tau'}}}\leq 1-\frac{2}{K^\eps}\enspace.$$
\end{lem}

Combing Lemma \ref{lem:nullityrowsgroups} with \eqref{eq:assouadclustering}, we conclude, for all estimator $\hat{G}(Y)\in \mathcal{G}_K$,

\[
\sup_{G\in\mathcal{G}_K^{3/2}}\E_G\cro{err\pa{\hat{G},G}}\geq \frac{1}{16K^\eps}\enspace.
\]

\begin{proof}[Proof of Lemma \ref{lem:nullityrowsgroups}]
    Let us fix $i\in [m]\cap \bar{G}_k$. We take the convention $K+1=1$. We suppose that $\rho^2\frac{pn}{K}\leq c\eps \log(K)$, with $c$ sufficiently small. Conditionally on $M_{i:}$, \begin{align*}
        \P\cro{\sum_{i'\neq i\in \bar{G}_k\cup \bar{G}_{k+1}}\sum_j M_{ij}M_{i' j}=0}&=\prod_{j\, s.t\, M_{ij}\neq 0}\P\cro{\underset{i'\neq i}{\bigcap_{i'\in \bar{G}_k\cup\bar{G}_{k+1}}}\1\ac{M_{i'j}=0}}\\
        &=\prod_{j\, s.t\, M_{ij}\neq 0}\pa{1-\rho}^{|\bar{G}_k|+|\bar{G}_{k+1}|-1}\\
        &\geq \pa{1-\rho}^{|M_{i:}|\pa{2\lfloor n/K \rfloor-1}}\\
        &\geq n/K\enspace.
    \end{align*} 

    Thus, taking the expectation with respect to $|M_{i:}|$, we have
    \begin{align*}
        \P\cro{\sum_{i'\neq i\in \bar{G}_k\cup \bar{G}_{k+1}}\sum_j M_{ij}M_{i' j}=0}&\geq \cro{1-\rho+\rho \exp\pa{\frac{n}{K}\log(1-\rho)}}^p\\
        &\geq \exp\cro{p\log\pa{1-\rho+\rho \exp\pa{\frac{n}{K}\log(1-\rho)}}}\\
        &\geq \exp\cro{p\log\pa{1-\rho+\rho\exp\pa{\frac{-2n\rho}{K}}}}\\
        &\geq \exp\pa{p\log\pa{1-\frac{3 n\rho^2}{K}}}\\
        &\geq \exp\pa{-\frac{4np\rho^2}{10K}}\geq \frac{2}{K^\eps}\enspace,
    \end{align*}
   
    where the approximations of the logarithms and exponentials are valid since $\rho$ and $\rho\frac{n}{K}$ are arbitrarly small in taking $p\geq C\eps \log(K)$ for $C$ an arbitrarly large numerical constant.

    Let us now consider $\tau\sim\tau'$ and let us suppose that $\tau$ and $\tau'$ differ only on coordinate $i_0\in[m]\cap \bar{G}_{k_0}$. By symmetry, we can suppose $\tau_{i_0}=-1$ and $\tau'_{i_0}=+1$. A natural way of coupling $\P_{G^\tau}$ and $\P_{G^{\tau'}}$ is the following. We draw $M$ a randomly generated mask with i.i.d $\mathcal{B}\pa{\rho}$ entries, $E$ a gaussian noise matrix and  $\mu_1,\ldots,\mu_K$ with i.i.d $\mathcal{N}\pa{0,\lambda^2}$ entries. We consider $Y^{\tau}$ defined by $$Y^{\tau}_{ij}=M_{ij}\times \pa{\mu_{kj}+E_{ij}}\, ,\quad\forall i\in G^{\tau}_k\enspace.$$ Then, we consider $Y^{\tau'}$ defined by whenever $i\neq i_0$, $Y^{\tau'}_{ij}=Y^{\tau}$ and; \begin{enumerate}
        \item If $\sum_{i\neq i_O\in \bar{G}_{k_0}\cup \bar{G}_{k_0+1}}\sum_j M_{ij}M_{i_0 j}\neq 0$ we set $$Y^{\tau'}_{i_0j}=M_{ij}\times\pa{\mu_{k_0+1, j}+E_{i_0j}}\enspace,$$
        \item If $\sum_{i\neq i_O\in \bar{G}_{k_0}\cup \bar{G}_{k_0+1}}\sum_j M_{ij}M_{i_0 j}= 0$ we set $$Y^{\tau'}_{i_0j}=M_{ij}\times\pa{\mu_{k_0, j}+E_{i_0j}}\enspace.$$
    \end{enumerate}
  
    $(Y^\tau, Y^{\tau'})$ is a coupling of $\P_{G^\tau},\P_{G^{\tau'}}$. And whenever $\sum_{i\neq i_O\in \bar{G}_{k_0}\cup \bar{G}_{k_0+1}}\sum_j M_{ij}M_{i_0 j}= 0$, we have $Y^\tau= Y^{\tau'}$. We deduce $$\P\cro{Y^\tau\neq  Y^{\tau'}}\leq 1-\frac{2}{K^\eps}\enspace,$$ which leads to $$TV\pa{\P_{G^\tau},\P_{G^{\tau'}}}\leq 1-\frac{2}{K^\eps}\enspace.$$

\end{proof}

\end{document}